\documentclass[11pt,a4paper,fleqn,final]{article}

\usepackage{preprint-modern}

\Crefname{appsec}{Appendix}{Appendices}
\Crefname{appsec}{Appendix}{Appendices}

\usepackage[
backend=biber,
bibencoding=utf8,
giveninits=true,
style=alphabetic,
maxnames=4,
isbn=false,
doi=true,
eprint=false,
url=false,
date=year
]{biblatex}
\AtEveryBibitem{%
  \ifboolexpr{ test {\ifentrytype{online}} or test {\ifentrytype{software}} }
    {}
    {\clearfield{url}\clearfield{urldate}}%
}

\AtEveryBibitem{\clearfield{pubstate}}
\DeclareFieldFormat{doi}{%
  \href{https://doi.org/#1}{doi.org/#1}}

\DeclareFieldFormat{eprint:arxiv}{%
   \href{https://arxiv.org/abs/#1}{arXiv:#1}}

\DeclareFieldFormat{eprint:hal}{%
    \href{https://hal.science/#1}{#1}}

\DeclareFieldFormat{url}{\href{https://www.#1}{#1}}
\renewbibmacro*{doi+eprint+url}{%
  \ifentrytype{online}{%
    \iffieldundef{eprinttype}{%
      \usebibmacro{url+urldate}%
    }{%
      \usebibmacro{eprint}%
    }%
  }{%
    \ifentrytype{software}{%
      \printfield{howpublished}%
      \setunit{\addspace}%
      \usebibmacro{url+urldate}%
    }{%
      \iftoggle{bbx:eprint}{%
        \iffieldundef{eprint}{%
          \iftoggle{bbx:doi}{\printfield{doi}}{}%
        }{%
          \usebibmacro{eprint}%
        }%
      }{%
        \iftoggle{bbx:doi}{\printfield{doi}}{}%
      }%
    }%
  }%
}

\begin{document}

\title{Positivity of solutions to the thin-film equation for $n \geq \frac{87}{38}$}

\author[0000-0002-0329-9402]{Bastian Hilder}{Department of Mathematics, Technische Universität München, Boltzmannstraße 3, 85748 Garching b.\ München, Germany}{bastian.hilder@tum.de}
\author[0009-0008-0258-5459]{Jonas Jansen}{Institute of Applied Mathematics and Statistics, University of Hohenheim, Schloss Hohenheim 1, 70599 Stuttgart, Germany \\ Computational Science Hub, University of Hohenheim, Schloss Hohenheim 1 C, 70599 Stuttgart, Germany}{jonas.jansen@uni-hohenheim.de}

\msc{35K65; 76A20; 35K35; 35B09; 35B45; 35C07}
\keywords{thin-film equation, entropy methods, positive solutions, travelling-wave solutions, computer-assisted proofs}
	
\maketitle

\begin{abstract}
    We consider the thin-film equation $\partial_t h + \partial_x\bigl(h^n\partial_x^3 h\bigr) = 0$ on the torus. We prove that, for mobility exponents $n\geq\tfrac{87}{38}$, solutions to the thin-film equation with positive initial data stay positive for all times. Hence, they are global classical solutions. More precisely, for $\tfrac{87}{38} \leq n \leq \tfrac{7}{2}$, we find suitable higher-order entropies, which control $h^{\alpha/2m}(t) \in C^{0,1-\frac{1}{2m}}(\Tbb)$ for some $\alpha \leq (2m-1)\bigl(n-\tfrac{3}{2}\bigr)$. This complements the classical global existence results for $n \geq \frac{7}{2}$. We verify the admissibility of the higher-order entropies using rigorous computer-assisted methods. We conjecture that admissible higher-order entropies exist for $n > \tfrac{9}{4}$ and we prove that this is sharp in that no admissible higher-order entropies exist for $n \leq \tfrac{9}{4}$.
\end{abstract}

\setcounter{tocdepth}{1}
\tableofcontents

\section{Introduction}

We consider the classical thin-film equation
\begin{equation}\label{eq:thin-film-equation}
    \partial_t h + \partial_x \bigl(h^n\partial_x^3 h\bigr) = 0, \quad t > 0, \ x \in \Tbb = \R/2\pi\Z
\end{equation}
with mobility exponent $n>0$. Equation \Cref{eq:thin-film-equation} describes the evolution of the height $h=h(t,x)$ of a thin Newtonian viscous film on a solid substrate which is driven by surface tension. The exponent $n$ is determined by the interaction of the fluid particles and the substrate at the interface: $n=3$ describes no-slip conditions, $n=2$ Navier slip and $n=1$ the flow in a Hele-Shaw cell \cite{oron1997-07RevModPhys}. The equation is of fourth order and degenerate parabolic. In particular, there is no comparison principle and it is an important question whether a positive film can rupture, that is, whether its minimum can reach zero in finite time. The answer depends on $n$: positive initial data imply global positive solutions to \Cref{eq:thin-film-equation} if $n\geq \tfrac{7}{2}$ \cite{bernis1990-01JournalofDifferentialEquations,bertozzi1994TrendsandPerspectivesinAppliedMathematics,beretta1995-06ArchRationalMechAnal,bertozzi1996CommunicationsonPureandAppliedMathematics}, whereas recently the authors have shown that solutions can rupture in finite time if $0<n<1$ \cite{hilder2026-12preprint}. Formal asymptotics predict finite-time rupture only for $n < 2$ \cite{king2025-05PhilosophicalTransactionsoftheRoyalSocietyA:MathematicalPhysicalandEngineeringSciences}. For general positive initial data and $1\leq n < \tfrac{7}{2}$, the question remained open.

In this paper, we prove that positive initial data yield global positive solutions to \Cref{eq:thin-film-equation} for $n\geq \tfrac{87}{38}\approx 2.29$. The proof follows the classical approach via monotone integral quantities, but we replace the surface energy by entropies of higher order, that is, functionals which contain up to $m$ derivatives of $h$ and are non-increasing along positive solutions. This extends the algorithmic construction of entropies of Jüngel and Matthes \cite{jungel2006-01Nonlinearity}. We construct entropies with polynomial densities for $\tfrac{87}{38} \leq n \leq \tfrac{2999}{1000}$ and entropies with non-polynomial densities for $\tfrac{1874}{625} \leq n \leq \tfrac{7}{2}$ and verify that these entropies are non-increasing and control a sufficient Hölder norm of the solution using computer-assisted methods based on rational arithmetic. This approach is limited: such entropies can only exist for $n > \tfrac{9}{4}$ and their order tends to infinity as $n\searrow \tfrac{9}{4}$.

We work on the torus $\Tbb = \R/2\pi \Z$ to avoid discussing boundary effects. The results are not restricted to the torus: first, by rescaling, they hold on a periodic domain of any length. Second, solutions on a bounded interval with no-flux boundary conditions $\partial_x h = h^n\partial_x^3 h = 0$ extend by even reflection to periodic solutions, see \Cref{rem:all-domains}.

\subsection{Outline of the method}

The classical strategy to prove positivity for the thin-film equation for $n \geq \tfrac{7}{2}$ relies on two monotone quantities, see, for example, \cite{bertozzi1994TrendsandPerspectivesinAppliedMathematics}. The surface energy
\begin{equation*}
    \Ecal[h(t)] = \frac{1}{2} \int_{\Tbb} |\partial_x h(t,x)|^2 \dd x
\end{equation*}
is dissipated along a solution to \Cref{eq:thin-film-equation}, that is
\begin{equation*}
    \frac{d}{dt} \Ecal[h(t)] = - \int_{\Tbb} h^n|\partial_x^3h(t,x)|^2 \dd x \leq 0.
\end{equation*}
This implies that $h(t) \in C^{0,1/2}(\Tbb)$ and if $h$ attains its minimum $\eps$ at $x_0$, then
\begin{equation*}
    h(t,x) \leq \eps + C|x-x_0|^{\frac{1}{2}},
\end{equation*}
where $C$ does not depend on $t$. The second non-increasing functional is the entropy
\begin{equation*}
    Q_{\sigma}[h(t)] = \int_{\Tbb} h(t,x)^{-\sigma} \dd x, \quad \sigma = n -\tfrac{3}{2}.
\end{equation*}
Inserting the upper bound implies
\begin{equation*}
    Q_{\sigma}[h_0] \geq Q_{\sigma}[h(t)] \geq \int_{|x-x_0|\leq 1} \bigl(\eps + C|x-x_0|^{\frac{1}{2}}\bigr)^{-\sigma} \gtrsim \begin{cases}
        \eps^{2-\sigma} & \sigma \neq 2, \\
        \log \frac{1}{\eps} & \sigma = 2
    \end{cases} 
\end{equation*}
for small $\eps$. In particular, if $n \geq \frac{7}{2}$, the lower bound becomes unbounded as $\eps \to 0$, which yields a contradiction. Hence, the minimum stays bounded away from zero if $\sigma \geq 2$, that is $n\geq \tfrac{7}{2}$.

\subsubsection{Entropy functions of higher order}

The idea to generalise this strategy to mobility exponents $n < \frac{7}{2}$ is to consider more general classes of entropy functionals. For this, we fix an order $m \geq 0$ and set
\begin{equation*}
    \Scal[h] := \int_{\Tbb} h^\alpha \tilde{F}(h,\partial_xh, \dots, \partial_x^m h) \dd x
\end{equation*}
with exponent $\alpha > 0$. Here, $\tilde{F} \in C^1$ is homogeneous in the sense that there exists a $w > 0$ such that replacing $h(x)$ by $\lambda h(\lambda x)$ with $\lambda > 0$ sends $\tilde{F}$ to $\lambda^w \tilde{F}$. This homogeneity reflects the invariance of the thin-film equation \eqref{eq:thin-film-equation} under $h(t,x) \mapsto \lambda h(\lambda^{n+4}t, \lambda x)$. For $m = 0$, we recover the classical entropies of the form $\int_{\Tbb} h^\alpha \dd x$.

We call such a functional $n$-admissible for a mobility exponent $n$ if it dissipates along solutions to the thin-film equation, controls a suitable norm, and satisfies a condition on the exponent that allows this control to imply positivity. We refer to \cref{def:admisible-entropy} for the precise statements. The definition is set up such that the existence of an $n$-admissible entropy functional implies global existence of positive solutions to the thin-film equation \eqref{eq:thin-film-equation} with mobility exponent $n$ using a similar contradiction argument as in the classical global-existence results via control of sufficient Hölder regularity, see \cref{thm:global-existence}. 

The main open question that this paper addresses is the existence of such $n$-admissible entropies. For this, we extend the algorithmic approach introduced by Jüngel and Matthes \cite{jungel2006-01Nonlinearity}. The idea relies on the observation that adding a term of the form $\partial_x (\cdot)$ to the density of the entropy functional does not change the value of the integral due to integration by parts. Therefore, if the modified density is pointwise non-negative, then so is the entropy functional. We use this principle to establish the norm control required by admissibility. In addition, taking the time derivative of $\Scal$ along solutions yields an integral of the form $-\int_{\Tbb} h^{n+\alpha} \tilde{G} \dd x$ where $\tilde{G}$ is explicitly determined from $\tilde{F}$. Thus, a similar suitable modification of $\tilde{G}$ is used to prove that the entropy is non-increasing along solutions.

Jüngel and Matthes \cite{jungel2006-01Nonlinearity} present a systematic algorithmic approach to this idea for entropy densities that only depend on $h$. They show that finding such appropriate modifications of the density can be reduced to a finite algebraic decision problem, which is well-known in real algebraic geometry, see, for example, \cite{tarski1998QuantifierEliminationandCylindricalAlgebraicDecomposition,basu2006book}. They already point out that this approach can be generalised to higher-order entropies, see \cite[Section 5]{jungel2006-01Nonlinearity}. Therefore, this approach lends itself to construction and verification of $n$-admissible entropy functionals using computer-assisted methods.

In this paper, we use this framework to verify $n$-admissible entropies with polynomial densities, and generalise it to non-polynomial densities which appear necessary to obtain $n$-admissible entropies for mobility exponents $n \geq 3$, which in particular includes the physically relevant case $n = 3$. The verification framework described in \cref{sec:algorithmic} first verifies the entropies for fixed mobility exponent $n$ and then extends the verification to a finite interval using interpolation arguments. This reduces the verification to a finite number of algebraic conditions. The supplementary material \cite{PositivityCode} provides the Python implementation of the verification algorithm to check these conditions, as well as the data for finitely many entropies that cover the claimed range of mobility exponents. All calculations are performed using rational arithmetic, so that we indeed obtain a rigorous computer-assisted proof for the existence of $n$-admissible entropies.

\subsubsection{Necessary conditions}

Necessary conditions for the dissipation of a given functional are usually obtained by evaluating its production on regularised power laws $|x|^\tau$ \cite[Thm.~2.1(c)]{laugesen2005CPAA}, see also \cite[Thm.~19]{jungel2006-01Nonlinearity}. In this way, Laugesen showed that first-order functionals cannot give positivity below $n = \tfrac{13}{4}$. In this paper, we use that the entropy production is non-negative for every positive function and vanishes on steady states and travelling waves. These profiles are therefore minimisers of the production, and the corresponding Euler--Lagrange equation restricts all entropies of a given order simultaneously. Since the profiles are neither periodic nor always positive, we approximate them by positive periodic functions whose entropy production tends to zero, see \Cref{thm:necessary-condition-alpha}.

The parabola $q(x) = 1 - x^2$, which is a steady state touching the substrate, gives $\alpha \leq 2m + 3 - n$. A positive travelling wave which connects the flat film to a front $A\eta^{3/n}$ advancing into the dry region gives $\alpha > (2m-1)\tfrac{n}{3}$, which is compatible with \Cref{admissible-entropy-3} only if $n > \tfrac{9}{4}$. Moreover, small travelling waves on the flat film give $\alpha \geq \tfrac{2mn}{3}$ for entropies which satisfy $F(0,\ldots,0,\xi_m) = \beta \xi_m^2$, $\beta \neq 0$. Together with \Cref{admissible-entropy-3}, this implies $n \geq n_m := \tfrac{9}{4} + \tfrac{9}{4(4m-3)}$. Hence, the order of the entropies has to tend to infinity as $n \searrow \tfrac{9}{4}$, and our entropies of order $15$ reach $n_{15} = \tfrac{87}{38}$.

The threshold $\tfrac{9}{4}$ is not an artefact of our method. Consider the travelling wave $h(t,x) = A\eta_+^{3/n}$, $\eta = x+t$, of \cite{gnann2025-10JournalofFunctionalAnalysis}. Then $h^{-\sigma}$ with $\sigma = n - \tfrac{3}{2}$ is integrable there if and only if $\tfrac{3\sigma}{n} < 1$, that is, $n < \frac{9}{4}$. For $n < \frac{9}{4}$, the travelling wave thus touches the substrate while its wet part has finite entropy $Q_\sigma$. Formally, the contradiction argument behind global positivity therefore breaks down for $n < \tfrac{9}{4}$.

The range $2 \leq n \leq \tfrac{9}{4}$ is particularly interesting. King and Bowen \cite{king2025-05PhilosophicalTransactionsoftheRoyalSocietyA:MathematicalPhysicalandEngineeringSciences} describe touchdown scenarios up to $n = 2$. If this picture is correct, positive solutions stay positive for $2 \leq n \leq \tfrac{9}{4}$, but this cannot be proved by combining a monotone functional with $Q_\sigma$.

\subsection{Main results}

The main results of this paper are the following:
\begin{itemize}
    \item for all mobility exponents $n\geq \tfrac{87}{38}$ and all positive initial conditions $h_0 \in H^1(\Tbb)$, the thin-film equation \Cref{eq:thin-film-equation} has a unique global positive classical solution, see \Cref{thm:global-existence};
    \item an $n$-admissible entropy in the sense of \Cref{def:admisible-entropy} exists for all $n \in [\frac{87}{38}, \infty)$; for $\tfrac{87}{38} \leq n \leq \tfrac{2999}{1000}$ and $n\geq \tfrac{7}{2}$, the entropy has a polynomial density, and for $\tfrac{1874}{625} \leq n \leq \tfrac{7}{2}$ it has a non-polynomial density, see \Cref{sec:algorithmic};
    \item there is no $n$-admissible entropy for $n \leq \tfrac{9}{4}$, see \Cref{thm:necessary-condition-alpha} and \Cref{cor:necessary-conditions};
    \item a generic $n$-admissible entropy of order $m$ can exist only for $n \geq n_m := \tfrac{9}{4} + \tfrac{9}{4(4m-3)}$.
\end{itemize}

All the constructed polynomial higher-order entropies provided in the supplementary material \cite{PositivityCode} are generic and therefore can only exist for $n \geq n_m$. We provide seven entropy families of orders $m = 7,9,11,13,15$ that cover the range $\tfrac{87}{38} \leq n \leq \tfrac{2999}{1000}$, see \cref{table:entropies}. In particular, we find that the lower endpoints of the ranges of mobility exponents $n$ cover the case $n = n_m$, that is, we provide entropies of order $m = 7,9,11,15$ that are $n_m$-admissible. Specifically, we note that $\frac{87}{38} = n_{15}$.

Since the computational resources necessary for construction and verification grow sharply as the order $m$ increases, we did not continue the construction beyond order $m = 15$. However, our tests indicate that the lower bound $n_m$ seems to be reachable for polynomial entropies of order $m$. Therefore, we make the following conjecture.

\begin{conjecture}\label{conj:entropy-works}
    For every $n> \tfrac{9}{4}$ there exists an $n$-admissible entropy. In particular, the thin-film equation \Cref{eq:thin-film-equation} has a unique global positive classical solution for every $n>\tfrac{9}{4}$.
\end{conjecture}

We point out that the formal analysis of \cite{king2025-05PhilosophicalTransactionsoftheRoyalSocietyA:MathematicalPhysicalandEngineeringSciences} describes the touchdown scenarios for $n<2$. The regime $n\in [2,\tfrac{9}{4}]$ requires a new approach to prove the expected positivity.

Since the lower bound $n_m$ only holds for generic entropies, for $\tfrac{9}{4} < n < n_m$ there could in principle be a non-generic entropy that circumvents the computational limitations. We have not found a single non-generic entropy that is $n$-admissible during our tests. However, we cannot rule out their existence. 

\subsection{Related results}

\paragraph{Positive solutions}

In their seminal paper \cite{bernis1990-01JournalofDifferentialEquations}, Bernis and Friedman constructed non-negative weak solutions to \Cref{eq:thin-film-equation} and showed that positive initial data yield positive solutions if $n\geq 4$. The entropy, which we call $Q_{\sigma}$ in this paper, improved this to $n\geq \tfrac{7}{2}$, see \cite{bertozzi1994TrendsandPerspectivesinAppliedMathematics} for positive solutions and \cite{beretta1995-06ArchRationalMechAnal,bertozzi1996CommunicationsonPureandAppliedMathematics} for weak solutions, which exist for every $n>0$.  For $n<\tfrac{7}{2}$, positivity is known for profiles that are sufficiently flat compared with their energy for every $n>0$ \cite{giacomelli2006report,knupfer2008thesis}. To the authors' knowledge, the threshold $\frac{7}{2}$ has not been lowered for general positive initial data since.

Moreover, for $0<n<3$, weak solutions become positive after a finite time and converge to their mean \cite{beretta1995-06ArchRationalMechAnal,bertozzi1996CommunicationsonPureandAppliedMathematics}, and for $n\geq 2$ weak solutions are positive at every point for almost every time \cite{beretta1995-06ArchRationalMechAnal}. Even if a film touches down, weak solutions continue to exist and become positive again after a finite time \cite{bertozzi1996CommunicationsonPureandAppliedMathematics}. In higher space dimensions, the corresponding theory was developed in \cite{passo1998-03SIAMJMathAnal,bertsch1998-01AdvancesinDifferentialEquations}. Entropies also determine the long-time behaviour of solutions \cite{beretta1995-06ArchRationalMechAnal,bertozzi1996CommunicationsonPureandAppliedMathematics,tudorascu2007-08CommunicationsinPartialDifferentialEquations} and we refer to \cite{bertozzi1998document} for a survey. 

\paragraph{Film rupture} Rigorous proofs of film rupture have long required that the film is forced towards the substrate, for example through the boundary conditions \cite{beretta1995-06ArchRationalMechAnal}. In \cite{hilder2026-12preprint}, we proved finite-time rupture for the thin-film equation \Cref{eq:thin-film-equation} for $0<n<1$, and we refer to the introduction of \cite{hilder2026-12preprint} for a detailed account of numerical, formal and rigorous results on rupture. The formal analysis of King and Bowen \cite{king2025-05PhilosophicalTransactionsoftheRoyalSocietyA:MathematicalPhysicalandEngineeringSciences} mentioned above describes touchdown scenarios for $n<2$.

\paragraph{Dissipated functionals}

Entropies of the form $\int h^{\beta} \dd x$ are, suitably normalised, dissipated if and only if $\tfrac{3}{2} - n \leq \beta \leq 3-n$ \cite{jungel2006-01Nonlinearity}. $Q_{\sigma}$ is the endpoint $\beta = \tfrac{3}{2} - n$. Their production controls weighted integrals of higher derivatives through the Bernis inequalities, see \cite{bernis1996-01bookSection} and \cite{,grun2001-12ZeitschriftfurAnalysisundihreAnwendungen} for higher dimensions. Laugesen \cite{laugesen2005CPAA} found the new dissipated functionals $\int h^p(\partial_x h)^2 \dd x$, which are dissipated for suitable $p$ if $\tfrac{1}{2}<n<3$. They were used to obtain relaxation rates for $n=1$ \cite{carlen2005CommunicationsinMathematicalSciences} and extended to weak solutions and to long-wave unstable thin-film equations in \cite{chugunova2011CommunicationsonPureandAppliedAnalysis}. Jüngel and Matthes \cite{jungel2006-01Nonlinearity} reformulated the search for entropies of evolution equations of even order as a decision problem for polynomials. They recovered Laugesen's functional and applied the method to the porous medium equation and other higher-order parabolic equations. We refer to \cite[Sec.~3]{jungel2016book} for a detailed overview of the method, its applications and further references.

\subsection{Outline of the paper}

In \Cref{sec:higher-order-entropies}, we define admissible entropies and prove that their existence implies global positivity. We then construct $n$-admissible entropies in \Cref{sec:algorithmic} and describe the computer-assisted verification. In \Cref{sec:necessary-conditions}, we prove the necessary conditions for the existence of $n$-admissible entropies. Finally, \Cref{app:travelling-wave} contains the construction of the positive travelling wave used in \Cref{sec:necessary-conditions}, and \Cref{app:dont-read-this-appendix} gives the explicit coefficients of the order-three example in \cref{sec:entropy-polynomial} and the angular entropy in \cref{sec:explicit-angular-candidate}.

\section{Higher-order entropies and global positivity}\label{sec:higher-order-entropies}

In this section, we define admissible higher-order entropies and show that the existence of such an entropy guarantees global existence and positivity of solutions to the thin-film equation \Cref{eq:thin-film-equation} with positive initial data.

We first fix some notation. For a smooth positive function $h$ on $\Tbb$, we set
\begin{equation*}
    \xi_j[h] := \frac{\partial_x^j h}{h}, \quad \text{for } j\geq 1
\end{equation*}
and write $\xi[h]$ for the collection of all $\xi_j[h]$. We drop the dependence of $\xi$ on $h$ whenever it is clear from the context. For $m\in \N$ and a function $F\colon \R^m \to \R$, we write $F(\xi) := F(\xi_1,\ldots,\xi_m)$. We call $m$ the \emph{order} of $F$. Furthermore, we call $F$ \emph{homogeneous with weight} $w$ if
\begin{equation*}
    F(\lambda \xi_1,\lambda^2 \xi_2,\ldots, \lambda^{m}\xi_m) = \lambda^{w} F(\xi_1,\ldots,\xi_m) \quad \text{for all } \lambda >0 \text{ and } (\xi_1,\ldots,\xi_m)\in \R^m.
\end{equation*}
For example, the monomial $\xi_1^{a_1}\cdots \xi_m^{a_m}$ is homogeneous with weight $\sum_{j=1}^{m} ja_j$.

\begin{definition}\label{def:admisible-entropy}
    Let $m \geq 1$ be an integer, $\alpha > 0$, and let $F \in C^1(\R^m)$ be homogeneous with weight $2m$. Define the functionals
    \begin{equation*}
    \Scal_{\alpha,F}[h] := \int_{\Tbb} h^\alpha F(\xi) \dd x, \qquad \Jcal_{\alpha,m}[h] := \int_{\Tbb} h^{\alpha- 2m} (\partial_x h)^{2m} \dd x
    \end{equation*}
    on smooth positive functions $h$ on $\Tbb$. The functional $\Scal_{\alpha,F}$ is an $n$-admissible entropy of order $m$ if
    \begin{thmenum}
        \item\thmitemlabel{admissible-entropy-1} $\Scal_{\alpha,F}$ is non-increasing along positive solutions to \eqref{eq:thin-film-equation};
        \item\thmitemlabel{admissible-entropy-2} there exists $\kappa > 0$ such that $\Scal_{\alpha,F}[h] \geq \kappa \Jcal_{\alpha,m}[h]$ for every smooth positive function $h$ on $\Tbb$;
        \item\thmitemlabel{admissible-entropy-3} the exponent $\alpha$ satisfies
        \begin{equation}\label{eq:alpha-admissibility}
            \alpha \leq (2m -1) (n - \tfrac{3}{2}).
        \end{equation}
    \end{thmenum}
\end{definition}

Note that \Cref{admissible-entropy-3} and $\alpha >0$ imply that $n$-admissible entropies can only exist for $n>\tfrac{3}{2}$.

In the rest of the section, we show that the existence of an $n$-admissible entropy implies global existence of positive classical solutions to the thin-film equation starting from positive initial data. The proof follows the same strategy as the classical global existence result for $n \geq \frac{7}{2}$ in \cite{bertozzi1994TrendsandPerspectivesinAppliedMathematics}, see also \cite{bernis1990-01JournalofDifferentialEquations} for the case $n\geq 4$. The classical proof uses the surface energy
\begin{equation*}
    \Ecal[h] := \frac{1}{2}\int_{\Tbb} (\partial_x h)^2 \dd x
\end{equation*}
 which controls the solution in the Hölder space $C^{0,\frac{1}{2}}(\Tbb)$ by Sobolev embedding. This restricts how fast the solution can grow out of a minimum: if $h(t)$ attains its minimum $\eps$ at $x_0$, then $h(t,x) \leq \eps + C|x-x_0|^{1/2}$. For $n \geq \tfrac{7}{2}$, this shows that if the minimum would tend to zero, the entropy
\begin{equation*}
    Q_{\sigma}[h]:= \int_{\Tbb} h^{-\sigma} \dd x \quad \text{with} \quad \sigma = n - \dfrac{3}{2}
\end{equation*}
becomes unbounded, which is a contradiction.

\begin{remark}\label{rem:entropy}
    In the notation of this paper, for $n> \tfrac{3}{2}$ and $\sigma = n-\tfrac{3}{2}$ and a positive solution $h$ to \Cref{eq:thin-film-equation} on its maximal interval of existence $(0,T)$, it holds
    \begin{equation*}
        \frac{d}{dt} Q_{\sigma}[h(t)] = - \sigma(\sigma+1) \int_{\Tbb} h^{\frac{3}{2}} \bigl(\xi_2 - \tfrac{1}{2}\xi_1^2\bigr)^2 \dd x \leq 0
    \end{equation*}
    for all $t\in (0,T)$. In particular, $Q_{\sigma}$ is non-increasing.
\end{remark}

In the present case, the surface energy is replaced by the functional $\Jcal_{\alpha,m}$, which is controlled along solutions by the higher-order entropy $\Scal_{\alpha,F}$ due to \Cref{admissible-entropy-1,admissible-entropy-2}. Since
\begin{equation*}
    \Jcal_{\alpha,m} = \Big(\frac{2m}{\alpha}\Big)^{2m} \int_{\Tbb} \bigl(\partial_xh^{\frac{\alpha}{2m}}\bigr)^{2m} \dd x,
\end{equation*}
this yields a bound for $h^{\alpha/(2m)}$ in $W^{1,2m}(\Tbb)$ and thus in the Hölder space $C^{0,1-\frac{1}{2m}}(\Tbb)$. Hence, if $h$ attains its minimum $\eps$ at $x_0$, then
\begin{equation*}
    h(t,x) \leq \bigl( \eps^{\frac{\alpha}{2m}} + C|x-x_0|^{1-\frac{1}{2m}} \bigr)^{\frac{2m}{\alpha}}.
\end{equation*}

For $\eps = 0$, the right-hand side vanishes like $|x-x_0|^{\frac{2m-1}{\alpha}}$ at $x_0$ and so $h^{-\sigma}$ is not integrable if $\tfrac{(2m-1)\sigma}{\alpha} \geq 1$. This is precisely \Cref{admissible-entropy-3}. With this, we obtain the following result.

\begin{theorem}\label{thm:global-existence}
    Let $n > 3/2$ and suppose that an $n$-admissible entropy according to \cref{def:admisible-entropy} exists. Then, for every $h_0 \in H^1(\Tbb)$ with $\min_{x\in\Tbb} h_0(x) >0$, the thin-film equation \eqref{eq:thin-film-equation} with mobility exponent $n$ has a unique positive classical solution
    \begin{equation*}
        h \in C^0\bigl([0,\infty);H^1(\Tbb)\bigr) \cap C^\infty\bigl((0,\infty) \times \Tbb\bigr)
    \end{equation*}
    with $h(0) = h_0$. Moreover, there exists $h_{\mathrm{min}} > 0$ such that
    \begin{equation*}
        \min_{x \in \Tbb} h(t,x) \geq h_\mathrm{min} > 0
    \end{equation*}
    for all $t \in (0,\infty)$.
\end{theorem}

\begin{proof}
    Let $h$ be a solution to \Cref{eq:thin-film-equation} with initial value $h_0\in H^1(\Tbb)$ and $\min_{x\in \Tbb} h_0(x) > 0$. Using standard local well-posedness theory for the thin-film equation, see e.g. \cite{bernis1990-01JournalofDifferentialEquations,beretta1995-06ArchRationalMechAnal,bertozzi1996CommunicationsonPureandAppliedMathematics,amann1993FunctionSpacesDifferentialOperatorsandNonlinearAnalysis}, \Cref{eq:thin-film-equation} has unique local smooth solutions $h \in C^0([0,T);H^1(\Tbb)) \cap C^\infty((0,T) \times \Tbb)$ on a maximal interval of existence $[0,T)$. If $T<\infty$, then $\min_{x\in \Tbb}h(t,x) \to 0$ as $t\to T$. The thin-film equation is a gradient flow and along the solution, the surface energy is dissipated in the sense that
    \begin{equation*}
        \Ecal[h(t)] + \int_0^t \int_{\Tbb} h^n|\partial_x^3h|^2 \dd x \dd s = \Ecal[h_0]
    \end{equation*}
    for $0\leq t < T$. By Sobolev embedding, we therefore obtain $\|h(t)\|_{L^\infty(\Tbb)} \leq \fint_{\Tbb} h_0 \dd x+  C \Ecal[h(t)]^{1/2} \leq M_0 < \infty$ for all $t \in [0,T)$ with a constant $M_0$ depending on the mean value and initial energy.

    We now show that $h(t,x) \geq h_\mathrm{min} > 0$ for all $t \in [0,T)$ and $x \in \Tbb$. For this, fix a positive time $t_1 \in (0,T)$. At $t = t_1$, the solution is still uniformly positive and satisfies $h(t_1) \in C^\infty(\Tbb)$. Therefore, $\Scal_{\alpha,F}[h(t_1)] < \infty$ and, since $\Scal_{\alpha,F}$ is non-increasing along solutions and is admissible, we obtain from \cref{def:admisible-entropy} that
    \begin{equation*}
        \Jcal_{\alpha,m}[h(t)] \leq \kappa^{-1} \Scal_{\alpha,F}[h(t)] \leq \kappa^{-1} \Scal_{\alpha,F}[h(t_1)] \leq C_{t_1}
    \end{equation*}
    for all $t \in [t_1,T)$. Next, we define $u(t) := h(t)^{\tfrac{\alpha}{2m}}$. Since $\|h(t)\|_{L^\infty(\Tbb)} \leq M_0$ for $t \in [0,T)$, we find that
    \begin{equation*}
        \|u(t)\|_{L^{2m}(\Tbb)}^{2m} = \int_{\Tbb} h(t)^\alpha \dd x \leq 2\pi M_0^\alpha
    \end{equation*}
    for all $t \in [0,T)$. Additionally, we obtain that
    \begin{equation*}
        \|\partial_x u(t)\|_{L^{2m}(\Tbb)} = \dfrac{\alpha}{2m} \left(\int_{\Tbb} h^{\alpha - 2m} (\partial_x h)^{2m} \dd x\right)^{\tfrac{1}{2m}} = \dfrac{\alpha}{2m} \Jcal_{\alpha,m}[h(t)]^{\tfrac{1}{2m}}.
    \end{equation*}
    Therefore $u(t)$ is bounded in $W^{1,2m}(\Tbb)$ uniformly for all $t \in [t_1,T)$. By the Sobolev embedding, we hence obtain that $u(t)$ is also bounded in $C^{0,1-\frac{1}{2m}}(\Tbb)$ uniformly for all $t \in [t_1,T)$. After extending $u(t)$ periodically to $\R$, this yields
    \begin{equation}\label{eq:hölder}
        |u(t,x) - u(t,y)| \leq K |x-y|^{1-\frac{1}{2m}}
    \end{equation}
    for all $x,y\in \R$.

    Assume that the solution is not uniformly positive on $[0,T)$. Then there exists a sequence $(t_j)_{j \in \N}$ in $[0,T)$ such that $t_j \to T$ and $\eps_j := \min_{x \in \Tbb} h(t_j,x) \to 0$ as $j \to \infty$. Furthermore, let $x_j \in \Tbb$ be a minimal point at $t = t_j$. The Hölder estimate \eqref{eq:hölder} then yields that
    \begin{equation}\label{eq:hölder-2}
        h(t_j,x_j \pm r)^{\tfrac{\alpha}{2m}} = u(t_j,x_j \pm r) \leq \eps_j^{\tfrac{\alpha}{2m}}  + K r^{1-\tfrac{1}{2m}}
    \end{equation}
    for all $r \in [0,\pi]$. Since $n > \tfrac{3}{2}$ we have $\sigma = n - \frac{3}{2} > 0$. Therefore, the upper bound \eqref{eq:hölder-2} and Fatou's lemma imply that
    \begin{equation*}
        \liminf_{j \to \infty} Q_{\sigma}[h(t_j)] \geq 2 \liminf_{j \to \infty}  \int_0^{\pi} (\eps_j^{\tfrac{\alpha}{2m}} + K r^{1 - \tfrac{1}{2m}})^{-\tfrac{2m\sigma}{\alpha}} \dd r \geq 2 K^{-\tfrac{2m\sigma}{\alpha}} \int_0^{\pi} r^{-\tfrac{(2m-1)\sigma}{\alpha}} \dd r.
    \end{equation*}
    The admissibility condition \Cref{admissible-entropy-3} on $\alpha$ now implies that
    \begin{equation*}
        -\dfrac{(2m-1)\sigma}{\alpha} \leq -1
    \end{equation*}
    and thus, the final integral is unbounded. This contradicts the fact that $Q_{\sigma}[h(t)] \leq Q_\sigma[h_0] < \infty$ for all $0\leq t < T$, see \Cref{rem:entropy}, and $h_0$ is strictly positive. Hence, there exists an $h_\mathrm{min} > 0$ such that $h(t,x) \geq h_{\min}$ for all $t \in [0,T)$ and $x \in \Tbb$. Therefore, the thin-film equation is uniformly parabolic along the solution $h(t)$ and since $h(t)$ is also uniformly bounded in $L^\infty(\Tbb)$ throughout its maximal existence interval, we can continue $h$ as a classical solution beyond $T$ and thus find that $T = \infty$. This completes the proof.
\end{proof}

\begin{remark}\label{rem:all-domains}
    \Cref{thm:global-existence} holds for every period. Indeed, for $\lambda > 0$, both $\Scal_{\alpha,F}$ and $\Jcal_{\alpha,m}$ are multiplied by $\lambda^{2m-1}$ under $h \mapsto h(\lambda\,\cdot)$, by the weight homogeneity of $F$. The thin-film equation is invariant under $h(t,x) \mapsto h(\lambda^4 t, \lambda x)$. Hence conditions \Cref{admissible-entropy-1,admissible-entropy-2} for one period imply them for every period, with the same $\kappa$.

    The theorem also holds on a bounded interval $I = (0,L)$ with the no-flux boundary conditions $\partial_x h = h^n \partial_x^3 h = 0$ on $\partial I$. To see this, extend $h_0$ evenly to a $2L$-periodic function in $H^1$. The solution of the periodic problem is even by uniqueness and the reflection symmetry of the equation. Hence $\partial_x h$ and $\partial_x^3 h$ vanish at $x = 0$ and $x = L$, and the restriction to $I$ solves the boundary value problem. Conversely, all odd derivatives of a smooth positive solution of the boundary value problem vanish on $\partial I$.
\end{remark}

\begin{remark}
    The classical surface energy $\Ecal$ is an $n$-admissible entropy for $n \geq \frac{7}{2}$ with $m = 1$, $\alpha = 2$ and $F(\xi) = \frac{1}{2}\xi_1^2$. In particular, we find $\Scal_{2,F}[h] = \Ecal = \tfrac{1}{2} \Jcal_{2,1}[h]$ in this case. Therefore, the result in \Cref{thm:global-existence} includes the classical global existence result in \cite{bertozzi1994TrendsandPerspectivesinAppliedMathematics}. 
\end{remark}

\section{An algorithmic construction of admissible entropies}\label{sec:algorithmic}

\cref{thm:global-existence} guarantees that \emph{if} an $n$-admissible entropy exists, all positive solutions to the thin-film equation with mobility exponent $n$ exist globally. In particular, no positive solution exhibits finite-time rupture. Therefore, proving existence of such entropies becomes paramount. We present an algorithmic construction of such functionals based on the method introduced in \cite{jungel2006-01Nonlinearity}. Their framework presents a systematic approach to constructing entropy functionals by adding correction terms to the function $F$ that vanish after integration by parts, yet the corrected function has a sign. 

To make this precise, we note that $\partial_x \xi_j = \xi_{j+1} - \xi_1 \xi_{j}$. With this in mind, we define the shift operator $\delta_\beta : C^1(\R^\ell) \to C^0(\R^{\ell+1})$ with $\ell \in \mathbb{N}$ and $\beta \in \mathbb{R}$ as
\begin{equation}\label{def:shift-operator}
    (\delta_\beta R)(\xi) := \beta \xi_1 R(\xi) + \sum_{j = 1}^\ell (\xi_{j+1} - \xi_1 \xi_j) \partial_j R(\xi)
\end{equation}
for all $R \in C^1(\R^\ell)$ with $\ell \in \N$. A straightforward computation then shows $\partial_x [h^\beta R(\xi)] = h^\beta \delta_{\beta}R(\xi)$ and therefore $\int_{\Tbb} h^\beta \delta_{\beta} R(\xi) dx = 0$ using periodicity. Additionally, we note that if $R$ is homogeneous with weight $w$, then $\delta_\beta R$ is homogeneous with weight $w + 1$. Finally, the product rule
\begin{equation}\label{eq:shift-operator-product-rule}
    \delta_{\beta + \gamma} (R U) = (\delta_\beta R)U + R \delta_\gamma U
\end{equation}
holds, which follows directly from \eqref{def:shift-operator}.

The goal is to use this property to formulate a sufficient condition for a functional $\Scal_{\alpha, F}$ to satisfy the conditions to be an $n$-admissible entropy of order $m \geq 1$ according to \cref{def:admisible-entropy}. To check the first condition that the functional is non-increasing along positive solutions to \eqref{eq:thin-film-equation}, we differentiate $\Scal_{\alpha,F} $ with respect to time along a solution to obtain 
\begin{equation}\label{eq:entropy-dissipation}
    \dfrac{d}{dt} \Scal_{\alpha,F}[h(t)] = -\int_{\Tbb} h^{\alpha + n} G_{n,\alpha,F}(\xi) \dd x,
\end{equation}
where the function $G_{n,\alpha,F} \in C^0(\R^{m+4})$ is homogeneous with weight $2m+4$ and is explicitly given by
\begin{equation}\label{eq:production-densitiy}
    G_{n,\alpha,F} = \Big(\alpha F - \sum_{j = 1}^m \xi_j \partial_j F\Big) T_0 + \sum_{j = 1}^m T_j \partial_j F.   
\end{equation}
Here, the flux polynomials $T_j$ are defined by
\begin{equation}\label{eq:flux}
    T_0 = \xi_4 + n \xi_1 \xi_3, \qquad T_{j+1} = \delta_{n+1} T_j
\end{equation}
for $j \geq 0$. Note that a solution $h$ to the thin-film equation \eqref{eq:thin-film-equation} satisfies $\partial_t h + h^{n+1} T_0 = 0$ and $\partial_x^j \partial_t h + h^{n+1} T_j = 0$. Therefore, we find that $\partial_t \xi_j = - h^{n} (T_j - \xi_j T_0)$ and thus, differentiating $h^{\alpha} F(\xi)$ yields \eqref{eq:production-densitiy}. 

With this notation, we can state a sufficient condition for a functional to be an admissible entropy in the sense of \cref{def:admisible-entropy}.

\begin{proposition}\label{prop:sufficient-condition}
    Let $m \geq 1$, $\alpha > 0$ and $F \in C^1(\R^m)$ be as in \cref{def:admisible-entropy} such that $\alpha$ satisfies \eqref{eq:alpha-admissibility}. Assuming that there exist $\kappa > 0$, $R \in C^1(\R^{m-1})$ and $S \in C^1(\R^{m+3})$ such that $R$ and $S$ are homogeneous with weight $2m-1$ and $2m+3$, respectively, and satisfy the inequalities
    \begin{equation}\label{eq:sufficient-conditions-entropy}
        \begin{split}
            F(\xi) - \kappa \xi_1^{2m} + \delta_\alpha R(\xi) \geq 0, \\
            G_{n,\alpha,F}(\xi) + \delta_{n+\alpha} S(\xi) \geq 0.
        \end{split}
    \end{equation}
    Then the functional $\Scal_{\alpha,F}$ is $n$-admissible in the sense of \cref{def:admisible-entropy}.
\end{proposition}
\begin{proof}
    Multiplying the first inequality in \eqref{eq:sufficient-conditions-entropy} by $h^\alpha$ and integrating over the torus, we find that
    \begin{equation*}
        0 \leq \int_{\Tbb} h^\alpha \bigl(F(\xi) - \kappa \xi_1^{2m} + \delta_\alpha R(\xi)\bigr) \dd x = \int_{\Tbb} h^\alpha F(\xi) \dd x - \kappa \int_{\Tbb} h^\alpha \xi_1^{2m} \dd x = \Scal_{\alpha,F}[h] - \kappa \Jcal_{\alpha,m}[h],
    \end{equation*}
    where the integral over $h^\alpha \delta_{\alpha}R$ vanishes by construction of the shift function. This proves \cref{admissible-entropy-2}. Similarly, multiplying the second equation in \eqref{eq:sufficient-conditions-entropy} by $h^{\alpha + n}$ and integrating over the torus yields \cref{admissible-entropy-1} due to \eqref{eq:entropy-dissipation}. Finally, $\alpha$ satisfies \cref{admissible-entropy-3} by assumption, which completes the proof.
\end{proof}

Using the sufficient condition provided by \cref{prop:sufficient-condition}, we are able to find and rigorously verify, using computer-assisted methods described below, families of admissible entropies such that the following result holds true. 

\begin{theorem}\label{thm:existence-entropy}
    For all mobility exponents $n \in [\frac{87}{38},\frac{7}{2}] \approx [2.2895,3.5]$ there exists an $n$-admissible entropy.
\end{theorem}

The remainder of this section describes the construction and verification of the admissible entropies from \cref{thm:existence-entropy}. The discussion separates two cases. For mobility exponents $n < 3$, we can construct admissible entropies using polynomial functions $F$; see \cref{sec:entropy-polynomial}. For mobility exponents $n \gtrsim 3$, we have to use more general functions as described in \cref{sec:entropy-wild}. Using polynomial functions $F$, we can construct admissible entropies in the interval $n \in [\frac{87}{38},\frac{2999}{1000}]$, while the more general functions yield an admissible entropy in the interval $n \in [\frac{1874}{625},\frac{7}{2}] = [2.9984,3.5]$. These two intervals overlap, thereby validating the family of entropies that yield \cref{thm:existence-entropy}.

The general theme is the same in both cases. We start by describing sufficient conditions which guarantee that a functional is admissible for fixed values of $n$ and $\alpha$. Then we describe how this can be extended to intervals in the mobility exponent $n$ using interpolation. This reduces the existence proof of admissible entropies to finitely many algebraic conditions that can be verified using computer-assisted methods. We provide full details of the admissible entropies in the supplementary material \cite{PositivityCode} together with an implementation of the verification algorithm in Python. The implementation uses rational arithmetic, thereby providing a complete computer-assisted proof of \cref{thm:existence-entropy}. 

\subsection{Polynomial entropies for $n < 3$}\label{sec:entropy-polynomial}

We first restrict to the case that the function $F$ is a polynomial. For this, let $w \in \N$ and let $V_w$ be the space of polynomials spanned by monomials of weight $w$. The list of these monomials is collected in the vector $v_w$, which are ordered by their exponents starting with the highest derivative. 

\subsubsection{Construction of admissible polynomial entropies at fixed parameters}

For a fixed order $m$ and parameters $\alpha$ and $n$, the verification of the inequalities in \cref{prop:sufficient-condition} then becomes a finite decision problem from real algebraic geometry. This is exactly the setting described in \cite{jungel2006-01Nonlinearity}. The main difference here is that not only the correction polynomials, $R$ and $S$, but also the function $F$ is unknown and has to be determined as part of the solution. More precisely, to verify \cref{prop:sufficient-condition}, we need to show that there exists a $\kappa > 0$ and coefficients of $F \in V_{2m}$, $R \in V_{2m-1}$, and $S \in V_{2m+3}$ such that the inequality \eqref{eq:sufficient-conditions-entropy} holds. These are finitely many coefficients, and whether such coefficients exist can be determined algorithmically; see \cite{basu2006book}. However, the full decision algorithm via direct elimination by cylindrical algebraic decomposition becomes intractable already at very small orders $m$, since the cost grows doubly exponentially in the total number of coefficients and derivative variables; see \cite{basu2006book}.

For the computation, we therefore require the stronger condition that the polynomial expression on the left-hand side in \eqref{eq:sufficient-conditions-entropy} can be written as sums of squares of polynomials. That is, we aim to construct functions $F$, $R$ and $S$ together with symmetric positive semidefinite matrices $A$ and $B$ such that
\begin{equation}\label{eq:SOS-polynomial}
    \begin{split}
        F - \kappa \xi_1^{2m} + \delta_\alpha R &= v_m(\xi)^T A v_m(\xi) \\
        G_{n,\alpha,F} + \delta_{n + \alpha} S &= v_{m+2}(\xi)^T B v_{m+2}(\xi)
    \end{split}
\end{equation}
holds. This clearly implies \eqref{eq:sufficient-conditions-entropy}. However, in general, this condition is in fact strictly stronger than just requiring pointwise non-negativity as in \eqref{eq:sufficient-conditions-entropy} \cite{parrilo2003-05MathProgramSerB}.

We point out that by Artin's solution to Hilbert's 17th problem every non-negative polynomial is a sum of squares of rational functions \cite{artin1927-12AbhMathSeminUnivHambg}. By a classical theorem of Hilbert \cite{hilbert1888-09MathematischeAnnalen}, every non-negative polynomial in $N$ variables of degree $2d$ is a sum of squares of polynomials if and only if $N = 1$, $2d = 2$, or $N = 2$ and $2d = 4$. In our case of weight-homogeneous polynomials, this means that \eqref{eq:SOS-polynomial} is equivalent to \eqref{eq:sufficient-conditions-entropy} for the first condition if $m \leq 4$ and for the second condition if $m \leq 2$. For larger $m$, this is no longer guaranteed, and \eqref{eq:SOS-polynomial} is a genuine restriction of the search.

For given $\kappa$, $\alpha$, and $n$, the unknown coefficients appear linearly in \eqref{eq:SOS-polynomial}. In particular, the production $G_{n,\alpha, F}$ depends linearly on the unknown function $F$. Comparing monomial coefficients therefore gives a system of linear equations in all the unknowns. Finding a solution to these affine equations with positive semi-definite matrices $A$ and $B$ is therefore a semidefinite feasibility problem from semidefinite programming \cite{vandenberghe1996-03SIAMReview,parrilo2003-05MathProgramSerB,peyrl2008-12TheoreticalComputerScience}. 

\paragraph{A numerical example for an admissible entropy candidate of order $m = 3$ for $n \in [2.5,2.7]$} As an example, we provide an $n$-admissible entropy of order $m = 3$ for $n \in [2.5,2.7]$. Note here that $2.5$ is the optimal lower value for $n$-admissibility of polynomial entropies of order three, see \cref{cor:necessary-conditions}. The functional is given by
\begin{equation*}
    \int_{\Tbb} h^{\alpha(n)} F(\xi) \dd x, \qquad F(\xi) = \xi_3^2 + \frac25 \xi_1^6 + 11\xi_1^2\xi_2^2 + \frac{17}{6}\xi_1^3\xi_3 + \frac94\xi_1\xi_2\xi_3
\end{equation*}
with $\alpha(n) = \frac{10n - 5}{4}$. This entropy indeed satisfies the matrix equations \eqref{eq:SOS-polynomial}. To verify the first identity, we set
\begin{equation*}
    \kappa = \frac18, \qquad R(\xi) = \frac35\xi_1^5 - 2\xi_1^3\xi_2. 
\end{equation*}
A direct computation yields
\begin{equation*}
    F-\frac18\xi_1^6+\delta_\alpha R = v_3(\xi)^T A(\alpha)v_3(\xi),
\end{equation*}
where $v_3(\xi)=(\xi_1^3,\xi_1\xi_2,\xi_3)^T$ and
\begin{equation*}
    A(\alpha) =
    \begin{pmatrix}
        \frac{11}{40}+\frac35(\alpha(n)-5)
        & \frac{11-2\alpha}{2} & \frac5{12} \\
        \frac{11-2\alpha}{2} & 5 & \frac98 \\
        \frac5{12} & \frac98 & 1
    \end{pmatrix}.
\end{equation*}
Positive definiteness of $A$ can be checked directly numerically. For the second identity in \eqref{eq:SOS-polynomial}, the corrector function $S$ and the matrix $B$ are given in \cref{app:m3-example}. In the supplementary material, we provide a short Python code that checks the identities and positive definiteness numerically using floating point arithmetic. This does not verify the admissibility rigorously, but gives a good indication. In the verified entropies, the interval $[2.5,2.7]$ is covered by entropies with order $m > 3$, see \cref{table:entropies}.

\subsubsection{Restriction to the travelling wave line}

To construct the admissible entropies of \cref{thm:existence-entropy}, we restrict to $n \in (\frac{3}{2},3)$ and set
\begin{equation*}
    \alpha = \frac{2m n}{3}.
\end{equation*}
This line in the $(n,\alpha)$-plane has a specific interpretation in the context of the thin-film equation \eqref{eq:thin-film-equation}. For this, we note that $h(x) = x_+^{\frac{3}{n}}$ with $x_+ = \max(x,0)$ is a travelling wave solution to \eqref{eq:thin-film-equation} with speed $c = -r(r-1)(r-2)$. Calculating the corresponding $\xi[h]$ yields $\xi_1 = \dfrac{3}{n x}$ with $r = \frac{3}{n}$ and $\xi_j = \check{\xi}_j \xi_1^j$ with
\begin{equation*}
    \check{\xi}_1 = 1, \quad \check{\xi}_{j+1} = \big(1- \frac{jn}{3}\big) \check{\xi}_j.
\end{equation*}
As shown in \cite[Section 5.5]{jungel2006-01Nonlinearity}, it holds that $\delta_{n+\alpha} S(\check{\xi}) = 0$ for any correction polynomial $S \in V_{2m+3}$ and $\alpha = \frac{2mn}{3}$. To see this directly, evaluate $S$ at $\xi = (\check{\xi}_j \xi_1^j)_j$ with $\xi_1 = \frac{3}{nx}$ to find that $S(\xi) = \xi_1^{2m+3} S(\check{\xi})$ since $S$ is homogeneous with weight $2m + 3$. Next, we calculate using $h = x^{\frac{3}{n}}$
\begin{equation*}
    h^{\alpha + n} S(\xi) = x^{\frac{3}{n} (n+\alpha)} \big(\frac{3}{n}\big)^{2m+3} x^{-(2m+3)} S(\check{\xi}).
\end{equation*}
Differentiating this with respect to $x$ and noting that $\check{\xi}$ is independent of $x$, we find $\partial_x h^{\alpha + n} S(\xi) = 0$ if $\frac{3}{n}(n+\alpha) = 2m + 3$, which is equivalent to $\alpha = \frac{2mn}{3}$. Recalling that $\partial_x (h^{n+\alpha} S) = h^{n+\alpha} \delta_{n+\alpha} S$ gives the claim. We discuss the connection between families of waves of the form $x^s$ and admissible entropies in more detail in \cref{sec:necessary-conditions}.

Formally, we therefore find that since the corresponding profile $h$ is a travelling-wave solution to \eqref{eq:thin-film-equation}, any admissible entropy must be constant and thus, $G_{n,\alpha,F}(\check{\xi}) = 0$ and any positive semidefinite matrix $B$ that satisfies \eqref{eq:SOS-polynomial} must have a non-trivial kernel for $\alpha = \frac{2mn}{3}$. To exploit this, we introduce the following change of coordinates. Set $r = \frac{3}{n}$ and define
\begin{equation}\label{def:Z}
    Z_1 := \frac{\xi_1}{r}, \qquad Z_{j+1} := \partial_x Z_j + j Z_1 Z_j
\end{equation}
for $j \in \N$. Induction then yields that
\begin{equation*}
    Z_j = \dfrac{\xi_j}{r} + P_{j,r}(\xi_1,\dots,\xi_{j-1})
\end{equation*}
for a polynomial $P_{j,r}$ with weight $j$. Since $r > 0$, this defines an invertible change of coordinates $\xi \mapsto Z$.

This set of coordinates is convenient for describing the necessary kernel direction of any matrix $B$ in \eqref{eq:SOS-polynomial} on the line $(n,\alpha)$ with $\alpha = \frac{2mn}{3}$. To see this, we find that $h = x^r$ yields $Z_1 = \frac{1}{x}$ and $Z_j = 0$ for all $j \geq 2$. Therefore, $Z_1^{m+2}$ is the only monomial of weight $m+2$ that is non-zero on the travelling wave. It must therefore lie in the kernel of any positive semidefinite matrix $B$ satisfying \eqref{eq:SOS-polynomial}. We can therefore neglect this monomial throughout the following computations and denote the remaining monomial vector by $u_{m+2}(Z)$.

We now express the shift operator $\delta_\beta$ in the $Z$ coordinates. Take a polynomial $R = R(Z(\xi))$ of order $m$ and weight $w$ and calculate
\begin{equation*}
    \begin{split}
        \partial_x(h^\beta R) &= h^\beta \Big(\beta \xi_1 R + \sum_{j=1}^m (\partial_j R) (\partial_x Z_j)\Big) = h^\beta \Big((\beta r - w) Z_1 R + \sum_{j = 1}^m Z_{j+1} \partial_j R\Big) =: h^\beta D_{\beta r - w} R,
    \end{split}
\end{equation*}
where we used the recursive definition of $Z_j$, see \eqref{def:Z}, and that $\sum_{j = 1}^m j Z_j \partial_j R = w R$ since $R$ has weight $w$. This defines the transformed shift operator $D_b$ in the $Z$ coordinates. In particular, on the travelling-wave line $\alpha = \frac{2mn}{3}$ and for $\beta = n + \alpha$, we find that the integral of $h^{n+\alpha} D_0 S$ over the torus vanishes for all $S \in V_{2m+3}$.

We can now formulate sufficient conditions similar to \eqref{eq:SOS-polynomial} in the $Z$ coordinates that yield the admissible entropies used in the computer-assisted proof of \cref{thm:existence-entropy}. Fix $r = \frac{3}{n}$ and write $F_n(\xi) = f(Z(\xi))$. Furthermore, let $g_{r,\alpha,f}(Z)$ be the production $G_{n,\alpha,F_n}(\xi)$ in $Z$ variables. We then construct an admissible entropy by finding $k > 0$, symmetric positive semidefinite matrices $A_Z$ and $B_Z$ and a corrector function $U_r \in V_{2m+3}$ such that
\begin{equation}\label{eq:search-problem-Z}
    \begin{split}
        f(Z) - k Z_1^{2m} &= v_m(Z)^T A_Z v_m(Z), \\
        g_{r,\alpha,f}(Z) + D_0 U(Z;r) &= u_{m+2}(Z)^T B_Z u_{m+2}(Z).
    \end{split}
\end{equation}
Specifically, compared to \eqref{eq:SOS-polynomial}, we \emph{choose} a vanishing corrector function $R$ in the equation for $f$. If the exponent $\alpha$ satisfies the admissibility condition \eqref{eq:alpha-admissibility}, the resulting entropy $\Scal_{\alpha,F_n}$ is indeed admissible in the sense of \cref{def:admisible-entropy} and satisfies \iref{admissible-entropy-2} with $\kappa = \frac{k}{r^{2m}}$ due to $Z_1 = \frac{\xi_1}{r}$.

Since the $Z$-production $g_{r,\alpha,f}$ again depends linearly on $f$, the problem \eqref{eq:search-problem-Z} is again a semidefinite feasibility problem after matching polynomial coefficients. Compared to \eqref{eq:SOS-polynomial}, the transformed problem \eqref{eq:search-problem-Z} is convenient on the travelling-wave line since it allows us to factor out a kernel direction in the production equation $\eqref{eq:search-problem-Z}_2$ explicitly. However, the main advantage of the transformed problem is the improved dependence on $r$ in that while the production $g_{r,\alpha,f}$ and $U(\cdot;r)$ still depend on $r$, the transformed shift operator does not. This is in contrast to \eqref{eq:SOS-polynomial} where the shift operator $\delta_{n + \alpha}$ varies with $n$. This simplified structure is convenient for transferring admissible entropies from single points in the $(r,\alpha)$-plane (which plays the role of the $(n,\alpha)$-plane in the transformed problem) to intervals in $r$.

\begin{remark}
    For this coordinate transform to work, it is not strictly necessary to set $\alpha = \frac{2mn}{3}$. It would also be sufficient to restrict to a line $(n,\alpha)$ parallel to the travelling-wave line. However, by performing the construction on the travelling-wave line, we are able to obtain an optimal lower value of admissible mobility exponents $n$ in the class of generic functionals of order $m \leq 15$, see \cref{cor:necessary-conditions}. In addition, on a shifted line, the transformed shift operator depends on $r$.
\end{remark}

\subsubsection{Interpolation to intervals of mobility exponents}

We now describe the interpolation method that is used to transfer admissible entropies at fixed parameter values $r$ with corresponding exponents $\alpha = \frac{2m}{r} = \frac{2mn}{3}$ to intervals for $r$. Assume that we have a solution to \eqref{eq:search-problem-Z} at two values $r_1 < r_2$ with the same coefficient $k > 0$ and positive semidefinite matrix $A_Z$. The resulting polynomial $f$ defined by $\eqref{eq:search-problem-Z}_1$ is then also independent of $r$ and therefore $\eqref{eq:search-problem-Z}_1$ holds true for all $r \in [r_1,r_2]$. It therefore remains to extend $\eqref{eq:search-problem-Z}_2$ to the interval. As noted above, for a given $f$, the production $g_{r,\alpha,f}$ and the correction $U(\cdot;r)$ still depend explicitly on $r$.

\begin{lemma}\label{lem:polynomial-degree-production}
    For a fixed polynomial $f$, the production $g_{r,\alpha,f}$ with $\alpha = \frac{2m}{r}$ is a polynomial in $r$ of degree at most three.
\end{lemma}
\begin{proof}
    Let $T_j$ be the fluxes in \eqref{eq:flux}, and define $H_r:=T_0/r$ and $Y_j:=-h^{-n}\partial_tZ_j$, expressed in the $Z$ coordinates. Using $\partial_t\xi_j=-h^n(T_j-\xi_jT_0)$, the chain rule in the formula for $G_{n,\alpha,F}$, see \eqref{eq:production-densitiy}, gives
    \begin{equation*}
        g_{r,\alpha,f}=2mfH_r+\sum_{j=1}^m(\partial_jf)Y_j,
    \end{equation*}
    where we used that $\alpha = \frac{2m}{r}$. To compute $H_r$, we use that $\delta_1\xi_j=\xi_{j+1}$ and $\xi_1=rZ_1$ to find
    \begin{equation*}
        \begin{split}
             \xi_2&=rD_{r-1}Z_1,\qquad
             \xi_3=rD_{r-2}D_{r-1}Z_1,\\
             T_0&=\delta_{n+1}\xi_3
                 =rD_{r(n+1)-3}D_{r-2}D_{r-1}Z_1
                 =rD_rD_{r-2}D_{r-1}Z_1,
        \end{split}
    \end{equation*}
    where we also recall that $D_{\beta r - w} R = \delta_\beta R$ for $R$ with weight $w$. Thus $H_r = D_r D_{r-2} D_{r-1} Z_1$ has weight four and degree at most three in $r$.

    It remains to determine the maximal degree of the $Y_j$. Since $\partial_t h = - h^{n+1} T_0 = -rh^{n+1}H_r$ and $Z_1=r^{-1}\partial_x\log h$, we obtain that
    \begin{equation*}
        Y_1=h^{-n}\partial_x(h^nH_r)=D_{-1}H_r.
    \end{equation*}
    Since the $Z_j$ are defined recursively by $Z_{j+1}=\partial_xZ_j+jZ_1Z_j$, we find that
    \begin{equation*}
         Y_{j+1}=D_{-j-1}Y_j+jZ_1Y_j+jZ_jY_1=D_{-1}Y_j+jZ_jY_1.
    \end{equation*}
    As $D_{-1}$ is independent of $r$, the maximal degree of $Y_j$ does not increase with $j$. Since $Y_1$ has maximal degree three, this completes the proof.
\end{proof}

\begin{remark}
    For comparison, we estimate the degree of $G_{n,\alpha,F}$ in $n$. Let $F$ be fixed and $\alpha$ be fixed or affine in $n$. The definition of the shift operator \eqref{def:shift-operator} gives $\delta_\beta P=\delta_0P+\beta\xi_1P$. Therefore, applying the shift operator increases the maximal degree by one. The flux recursion \eqref{eq:flux} then implies that the maximal degree of $T_j$ is $j+1$. Thus, \eqref{eq:production-densitiy} yields that $G_{n,\alpha,F}$ has degree at most $m+1$.
\end{remark}

In preparation for the interpolation, we parameterise the interval $[r_1,r_2]$ by $r(s) = (1-s) r_2 + s r_1$ with $s \in [0,1]$. In addition, we introduce the short-hand notation $g(Z;s) := g_{r(s),\frac{2m}{r(s)}, f}(Z)$. By the preceding \cref{lem:polynomial-degree-production}, the function $s \mapsto g(Z;s)$ is a polynomial with degree at most three. Therefore, we aim to construct polynomials $s \mapsto U(\cdot;r(s)) \in V_{2m+3}$ and $s \mapsto B_Z(s)$ of degree at most three such that $B_Z(s)$ is positive semidefinite and the triple $(g(\cdot,s), U(\cdot;r(s)), B_Z(t))$ satisfies $\eqref{eq:search-problem-Z}_2$ for every $s \in [0,1]$.

Using polynomial interpolation, the polynomials $U(\cdot;r(s))$ and $B_Z(s)$ can be fully recovered from their values at the interpolation points $s_j := \tfrac{j}{3}$ for $j = 0,1,2,3$. However, in general, positive definiteness of $B_Z(s_j)$ is not preserved in the interpolation. Instead, we write $B_Z(s)$ as
\begin{equation}\label{eq:Bernstein-basis}
    B_Z(s) = \sum_{j=0}^3 b_{j,3}(s) B_j, \qquad b_{j,d}(s) = \binom{d}{j}s^j(1-s)^{d-j}.
\end{equation}
Here, $b_{j,d}$ are the Bernstein polynomial basis functions. They are non-negative on $[0,1]$ and form a partition of unity; see, for example, \cite{cargo1966-01JournalofResearchoftheNationalBureauofStandardsSectionBMathematicsandMathematicalPhysics,munoz2012-07JournalofAutomatedReasoning}. In particular, this shows that if the $B_j$ are positive semidefinite, then so is the interpolation $B_Z(s)$. We summarise this in the following lemma.

\begin{lemma}\label{lem:bernstein-interpolation}
Let $f$ satisfy $\eqref{eq:search-problem-Z}_1$ with $k>0$ and a symmetric and positive semidefinite matrix $A_Z$, and suppose that $\alpha(s)$ satisfies \eqref{eq:alpha-admissibility} for every $s \in [0,1]$. For symmetric, positive semidefinite matrices $B_0,\ldots,B_3$, set
\begin{equation*}
    B(s) = \sum_{j=0}^3 b_{j,3}(s) B_j.
\end{equation*}
Suppose that the corrections $U_0,\ldots,U_3 \in V_{2m+3}$ satisfy
\begin{equation*}
    g(s_j,Z) + D_0 U_j(Z)= u_{m+2}(Z)^{\mathsf T} B(s_j) u_{m+2}(Z)
\end{equation*}
for all $j = 0,1,2,3$. Then, $B(s)$ is positive semidefinite for all $s \in [0,1]$, and the cubic interpolation $U(s,\cdot)$ of the four polynomials $U_j$ satisfies
\begin{equation*}
    g(s,Z) + D_0 U(s,\cdot)(Z) = u_{m+2}(Z)^{\mathsf T} B(s) u_{m+2}(Z)
\end{equation*}
for every $s \in [0,1]$. Consequently, $\mathcal S_{\alpha(s),F_{n(s)}}$ with $\alpha(s) = \frac{2m}{r(s)}$ and $F_{n(s)}(\xi) = f(Z(\xi))$ is $n(s)$-admissible according to \cref{def:admisible-entropy} for every $s \in [0,1]$.
\end{lemma}
\begin{proof}
Let $(\ell_j)_{j=0,1,2,3}$ be the Lagrange basis associated with the equidistant discretisation $(s_j)_{j=0,1,2,3}$ and let $U(s,Z)=\sum_{j=0}^3 \ell_j(s)U_j(Z)$. By assumption, the polynomial
\begin{equation*}
    g(s,Z) + D_0 U(s,\cdot)(Z) - u(Z)^{\mathsf T}B(s)u(Z)
\end{equation*}
vanishes at $s_0,\ldots,s_3$, so it vanishes identically. Since the $B_j$ are positive semidefinite, $B(s)$ is positive semidefinite as a convex combination of positive semidefinite matrices due to the properties of the Bernstein basis polynomials $b_{j,3}$. Therefore, both conditions in \eqref{eq:search-problem-Z} are satisfied. After reverting back to $\xi$-variables, we therefore find that the conditions of \cref{prop:sufficient-condition} are satisfied and hence, $\Scal_{\alpha,F_n(s)}$ is an admissible entropy for all $s \in [0,1]$.
\end{proof}

We now describe how the verification method uses \cref{lem:bernstein-interpolation} to rigorously check the entropies that are supplied in the supplementary material \cite{PositivityCode} on an interval of mobility exponents. We find that there are seven families of entropies with order at most $m = 15$ and at every $n \in [\frac{87}{38},\frac{2999}{1000}]$ at least one of these entropies is $n$-admissible. Each family is supplied in $Z$ variables and has a constant density $f$ throughout its interval and exponents $\alpha = \frac{2m}{r} = \frac{2mn}{3}$ on the travelling-wave line. The following table summarises the families together with their order, interval of mobility exponents, and values of $\alpha$.

\begin{table}[H]
\centering
\begin{tabular}{ccc}
\hline
Order $m$ & Mobility interval & Entropy exponent $\alpha(n)$\\
\hline
15 & $[\frac{87}{38},\,2.31]$    & $10n$\\
11 & $[\frac{189}{82},\,2.35]$   & $\frac{22n}{3}$\\
 7 & $[\frac{117}{50},\,2.545]$  & $\frac{14n}{3}$\\
 9 & $[\frac{51}{22},\,2.8275]$  & $6n$\\
11 & $[2.8275,\,2.98]$          & $\frac{22n}{3}$\\
13 & $[2.88775,\,2.99025]$       & $\frac{26n}{3}$\\
15 & $[2.99025,\,2.999]$         & $10n$\\
\hline
\end{tabular}
\caption{Each line of the table represents an entropy family which is $n$-admissible on the given interval. The families are provided in the supplementary material \cite{PositivityCode}.}
\label{table:entropies}
\end{table}

More specifically, for each of the seven families, the supplementary material \cite{PositivityCode} supplies the order $m$, the endpoints $a < b$ of the interval of mobility exponents, the coefficient $k > 0$ in $\eqref{eq:search-problem-Z}_1$, and the four nodal correction polynomials $U_j$ with $j = 0,1,2,3$. The matrices $A_Z$ and the Bernstein matrices $B_j$ are supplied in factorised form $L D L^T$ with a diagonal matrix $D$ and lower triangular matrix $L$. Such a factorisation with rational entries is possible for all rational, symmetric and positive semidefinite matrices and is, in fact, a standard technique for sum-of-squares decompositions; see, for example, \cite{peyrl2008-12TheoreticalComputerScience}. All coefficients and numbers are given as exact rationals. These families are then verified using exact rational arithmetic by checking the three conditions below.
\begin{enumerate}
    \item Verify that $0 < \alpha(n) = \frac{2mn}{3} \leq (2m-1)(n-\frac{3}{2})$ at $n = a,b$. Since $n \mapsto \alpha(n)$ is linear, this proves \eqref{eq:alpha-admissibility} for all $n \in [a,b]$.
    \item Verify that $k > 0$, and that $A_Z = L_A D_A L_A^T$ is symmetric and positive semidefinite by checking that the signs of the diagonal entries in $D_A$ are non-negative. This gives the density
    \begin{equation*}
        f(Z) = k Z_1^{2m} + v_m(Z)^T A_Z v_m(Z)
    \end{equation*}
    and verifies that $\kappa = \frac{k}{r^{2m}} > 0$.
    \item Let $s_j = \frac{j}{3}$ and $r_j = (1-s_j) \frac{3}{a} + s_j \frac{3}{b}$ with $j = 0,1,2,3$. Verify that $B_j = L_j D_j L_j^T$ is symmetric and positive semidefinite by checking that the diagonal entries of $D_j$ are non-negative. Compute the production $g_{r_j,\frac{2m}{r_j},f}$ as in the proof of \cref{lem:polynomial-degree-production} and apply the $Z$-shift operator $D_0$ to the supplied $U_j$ for $j = 0,1,2,3$. Then, verify that every coefficient of the polynomial
    \begin{equation*}
        g_{r_j,\frac{2m}{r_j},f}(Z) + D_0 U_j - u_{m+2}(Z)^T\Big(\sum_{i=0}^3 b_{i}(s_j) B_i\Big) u_{m+2}(Z)
    \end{equation*}
    vanishes.
\end{enumerate}
Once these conditions are verified for a family, we have that the conditions \eqref{eq:search-problem-Z} are satisfied for all $n \in [a,b]$, where we use the interpolation result \cref{lem:bernstein-interpolation} for the second condition. Therefore, the family indeed gives $n$-admissible entropies for $n \in [a,b]$. Combining the seven families and verifying that the union of the corresponding intervals for the mobility exponents is $[\frac{87}{38},\frac{2999}{1000}]$, we obtain the following lemma as a result of the computer-assisted verification.

\begin{lemma}\label{lem:admissible-entropy-polynomial}
    For each $n \in [\frac{87}{38},\frac{2999}{1000}]$ there exists an $n$-admissible entropy according to \cref{def:admisible-entropy} of order at most $m = 15$ with a polynomial density $F$.
\end{lemma}

\subsection{An admissible entropy for $n \gtrsim 3$}\label{sec:entropy-wild}

We now consider the case that $n \gtrsim 3$ with the goal of finding an admissible entropy that closes the gap in the covered mobility exponents between the classical result for $n \geq \frac{7}{2}$, see \cite{bertozzi1994TrendsandPerspectivesinAppliedMathematics,beretta1995-06ArchRationalMechAnal}, and the range that is verified in \cref{lem:admissible-entropy-polynomial}. While it is not rigorously excluded, we were not able to find a polynomial functional that is admissible for $n \in [3,\frac{7}{2})$. Therefore, we consider a generalised class of functionals that turn out to be sufficient, but can still be verified using similar methods as in the polynomial case treated in \cref{sec:entropy-polynomial}.

In the following, we set $m = 4$, which is the lowest order that yielded an admissible entropy covering the full range of missing mobility exponents. As we will see in \cref{sec:necessary-conditions}, in the limit $n \nearrow 3$, any generic $n$-admissible entropy functional of order $m$, see \cref{def:generic} for a precise definition, must have exponent $\alpha = 2m$. Therefore, we fix $m = 4$ and $\alpha = 8$ and consider densities of the form
\begin{equation}\label{eq:generalised densities}
    F(\xi) = \xi_4^2 + a(\z) \xi_4 + b(\z), \qquad \z = (\xi_1,\xi_2,\xi_3)
\end{equation}
where $a, b \in C^1(\mathbb{R}^3)$ are homogeneous with weight four and eight, respectively, and therefore, $F$ is homogeneous with weight eight. In particular, we do not assume that the functions $a$ and $b$ are polynomial in their arguments. In the verification process below, we will place additional restrictions on $a$ and $b$, see \cref{ass:regularity-coefficients}. As we will see below in \cref{sec:explicit-angular-candidate}, this family of densities indeed contains a density that yields an admissible entropy for the mobility exponents $n \in [\frac{1874}{625},\frac{7}{2}] = [2.9984,3.5]$, which closes the gap in the range of mobility exponents between the polynomial families in \cref{lem:admissible-entropy-polynomial} and the classical results.

The verification process detailed below will follow a procedure similar to the polynomial verification in the previous \cref{sec:entropy-polynomial}. That is, we first introduce sufficient conditions for an entropy to be admissible at a single point $n$ and then extend it to an interval of mobility exponents through polynomial interpolation. The new step in the procedure below is the treatment of the coefficients $a$ and $b$. The idea is to use homogeneity to replace an argument $\z \neq \zerob$ by an angular parameter $\boldsymbol{\theta}$ on a compact surface. We then assume that the restricted coefficient functions on this compact surface are piecewise polynomial. As we will see, this does not imply that the coefficient functions are piecewise polynomial for all $\z$. However, this assumption allows us to use the polynomial verification method on a finite set of angles and extend the verification to the full compact surface via polynomial interpolation. 

\subsubsection{Angular reformulation}

We start by reformulating the function $F$ introduced in \eqref{eq:generalised densities} as a parameterised polynomial in $\xi_4$. For this, we introduce the radius $\rho$ and the angles $\theta_j$ as 
\begin{equation*}
    \rho(z) = (\xi_1^{12} + \xi_2^6 + \xi_3^4)^\frac{1}{12}, \qquad \theta_j = \frac{\xi_j}{\rho^j}, \qquad \eta_k = \frac{\xi_k}{\rho^k}
\end{equation*}
for $j = 1,2,3$ and $k \geq 4$. The different notation of $\theta_j$ and $\eta_k$ makes it transparent that $\theta_j$ will be treated as coefficients on a compact surface in the argument below, while the $\eta_k$ are polynomial variables. In particular, with the choice of $\rho$, the vector $\boldsymbol{\theta} = (\theta_1, \theta_2, \theta_3)$ belongs to the compact surface $\Sigma = \{\boldsymbol{\theta} \in \mathbb{R}^3 : \theta_1^{12} + \theta_2^6 + \theta_3^4 = 1 \}$. The exponents in the radius row are chosen such that all monomials have the same weight. In particular, these are the smallest exponents such that all three monomials have the same weight and all powers are even. 

The goal of the following section is to write the function $F(\xi)$ as well as its corresponding production $G_{n,8,F}(\xi) \in C^0(\R^8)$ as
\begin{equation}\label{eq:angular-form}
    F(\xi) = \rho^8 f_{\boldsymbol{\theta}}(\eta_4), \quad G_{n,8,F}(\xi) = \rho^{12} g_{n,\boldsymbol{\theta}}(\eta_4, \eta_5, \eta_6, \eta_7, \eta_8),
\end{equation}
where $f_{\boldsymbol{\theta}}$ and $g_{n,\boldsymbol{\theta}}$ are polynomials in $\eta$ with coefficients depending on $n$ and $\boldsymbol{\theta} \in \Sigma$. Given that $\rho$ is non-negative, it is then sufficient to show that $f_{\boldsymbol{\theta}} - \kappa \theta_1^8$ and $g_{n,\boldsymbol{\theta}}$ are non-negative after appropriate shift correction to establish the conditions of \cref{prop:sufficient-condition}, see \cref{lem:sufficient-angular-inqualities}. The reformulation for $F$ relies on the following observation: since $(\xi_1,\xi_2,\xi_3) = (\rho \theta_1, \rho^2 \theta_2, \rho^3\theta_3)$ we can write any homogeneous coefficient function $c = c(\z) = \rho^w \hat{c}(\boldsymbol{\theta})$ where $w$ is the weight and $\hat{c}$ is the restriction of $c$ to the surface $\Sigma$. Defining $\hat{a}$ and $\hat{b}$ as the respective restrictions of $a$ and $b$ to $\Sigma$, we therefore find that
\begin{equation*}
    F(\xi) = \rho^8 (\eta_4^2 + \hat{a}(\boldsymbol{\theta}) \eta_4 + \hat{b}(\boldsymbol{\theta})) := \rho^8 f_{\boldsymbol{\theta}}(\eta_4).
\end{equation*}
It remains to show that also the production density $G_{n,8,F}$ can be written in the form \eqref{eq:angular-form}. For this, we need to make appropriate assumptions on the coefficients $\hat{a}$ and $\hat{b}$, which are sufficient for the admissible entropy family introduced later. 

\begin{assumption}\label{ass:regularity-coefficients}
    Let $(\Sigma_j)$ be a family of finitely many open, disjoint subsets of $\Sigma$ such that $\Sigma = \bigcup_{j=1}^N \overline{\Sigma}_j$. We assume $\hat{a},\hat{b} \in C^2(\Sigma)$ and that on each piece $\Sigma_j$, the coefficients $\hat{a},\hat{b}$ are polynomials.
\end{assumption}

These regularity assumptions imply the following regularity for the coefficients $a$ and $b$. Let $\hat{c} \in C^2(\Sigma)$ and $w > 3$, then $c(\z) = \rho^w \hat{c}(\boldsymbol{\theta})$ with $c(\zerob) = 0$ is $C^1(\R^3)$, see, for example, \cite{bhat2005-05MathematicsofControlSignalsandSystems}. Away from $\zerob$, we find that $c \in C^2$. Furthermore, on the cones $\Kcal_j := \{\Lambda_{\rho} \boldsymbol{\theta} \,:\, \boldsymbol{\theta} \in \Sigma_j, \rho > 0\}$ the homogeneous extensions of $\hat{a}, \hat{b}$ are smooth functions. Note, however, that the extensions are not necessarily polynomial. As we will see in \cref{sec:explicit-angular-candidate}, there exists an admissible entropy satisfying \cref{ass:regularity-coefficients}.

Under \cref{ass:regularity-coefficients}, we can now show that the production density $G_{n,8,F}$ can also be written in the form \eqref{eq:angular-form}. For this, we first need the following lemma, which states that the form of $F$ is preserved under partial differentiation and shift applications. 

\begin{lemma}\label{lem:differentiation-preserves-wild-structure}
    Let $P$ be a polynomial in $\xi_4,\dots, \xi_\ell$, $\ell \geq 4$ with coefficients depending on $\z$. Whenever it exists, any partial differentiation preserves the polynomial structure. In addition, the shift operator $\delta_\beta$ maps $P$ to a polynomial in $\xi_4, \dots, \xi_{\ell+1}$ with coefficients depending on $\z$.
\end{lemma}
\begin{proof}
    It suffices to establish this lemma for a term $c(\z) M$ with a monomial $M = \prod_{j=4}^\ell \xi_j^{\nu_j}$ with $\nu_j \in \N_0$. Differentiation with respect to $\xi_j$ for $j > 0$ acts either on the coefficient $c$ or only on the monomial $M$. Therefore, the structure is preserved. For the shift operator, the chain rule gives $\delta_\beta(cM) = (\delta_\beta c)M + c\delta_0 M$, see \eqref{eq:shift-operator-product-rule}. Using the definition of the shift operator, we find that $\delta_0 M$ is a polynomial in $\xi_4, \dots, \xi_{\ell+1}$ and that
    \begin{equation*}
        \delta_\beta c = \beta \xi_1 c + (\xi_2 - \xi_1^2) \partial_1 c + (\xi_3 - \xi_1 \xi_2) \partial_2 c - \xi_1 \xi_3 \partial_3 c + \xi_4 \partial_3 c.
    \end{equation*}
    The first four terms depend only on $\z$, and the last term is linear in $\xi_4$. Therefore, $\delta_{\beta} c$ is a polynomial in $\xi_4$ with coefficients depending on $\z$. 
\end{proof}

Recalling that the production density $G_{n,8,F}$ is given by \eqref{eq:production-densitiy}, we obtain the following lemma.

\begin{lemma}
    $G_{n,8,F}$ has the representation \eqref{eq:angular-form} where $g_{n,\boldsymbol{\theta}}$ is a polynomial in $(\eta_4, \dots, \eta_8)$ with continuous coefficients on $\Sigma$ that are polynomial on each $\Sigma_j$.
\end{lemma}
\begin{proof}
    By \cref{lem:differentiation-preserves-wild-structure} and \eqref{eq:production-densitiy}, we obtain that $G_{n,8,F}$ is homogeneous with weight twelve and that it is polynomial in $\xi_4, \dots, \xi_8$ with coefficients depending on $\z$. Hence, we find
    \begin{equation*}
        G_{n,8,F}(\xi) = \rho^{12} g_{n,\boldsymbol{\theta}}(\eta_4, \dots, \eta_8),
    \end{equation*}
    where $g_{n,\boldsymbol{\theta}}$ is a polynomial in $\eta$ with coefficients depending continuously on $\boldsymbol{\theta}$.

    It remains to show that the coefficients are polynomial on each $\Sigma_j$. For this, set $c$ either equal to $a$ or equal to $b$, and let $p_j$ be the polynomial formula for $\hat{c}$ on $\Sigma_j$. We then compute first derivatives of $c$ by differentiating $\rho^w p_j(\boldsymbol{\theta})$, where $w$ is the weight of $c$. For this, we calculate
    \begin{equation*}
        \partial_j \rho = \rho^{1-j} r_j, \qquad \mathbf{r} = \bigl(\theta_1^{11}, \tfrac{1}{2}\theta_2^5, \tfrac{1}{3} \theta_3^3\bigr),
    \end{equation*}
    and
    \begin{equation*}
        \partial_j \theta_k = \rho^{-j} (\delta_{jk} - k \theta_k r_j)
    \end{equation*}
    where $\delta_{jk} = 1$ if $j = k$ and vanishes otherwise. Applying the chain rule therefore yields
    \begin{equation}\label{eq:derivative-coefficient}
        \partial_j c(\z) = \rho^{w-j} \Lcal_{w,j} p(\boldsymbol{\theta}), \qquad \Lcal_{w,j} p := \partial_{\theta_j} p + r_j \Big(w p - \sum_{k=1}^3 k \theta_k \partial_{\theta_k} p\Big).
    \end{equation}
    In particular, since $p$ is a polynomial in $\boldsymbol{\theta}$, we find that $\Lcal_{w,j} p$ is also a polynomial.

    This shows that the normalised coefficients of every $\partial_j F$ are polynomial on each piece $\Sigma_k$. Since the fluxes $T_j$ defined in \eqref{eq:flux} are also polynomial in $\xi$, we find that the normalised coefficients of $G_{n,8,F}$ are polynomials on $\Sigma_k$ by \eqref{eq:production-densitiy}. Finally, the continuity over $\Sigma$ follows from \cref{ass:regularity-coefficients}.
\end{proof}

Before proceeding to the verification algorithm, we still have to define appropriate shift correctors to add to the densities. For this, we show that the shift operator $\delta_\beta$, defined in \eqref{def:shift-operator}, translates to a shift operator on the angular families. 

\begin{lemma}\label{lem:angular-shift-operator}
    Let $p_{\boldsymbol{\theta}}$ be a polynomial in $\eta_4,\dots, \eta_\ell$ with $\ell \geq 3$ and coefficients in $C^1(\Sigma)$ that are polynomial on the pieces of \cref{ass:regularity-coefficients}. Let $P(\xi) = \rho^w p_{\boldsymbol{\theta}}(\eta)$ be the homogeneous extension with weight $w$ and assume that $P \in C^1(\R^\ell)$. Then, there exists a unique polynomial family $(\Dcal_{\beta,w} p)_{\boldsymbol{\theta}}$ in $\eta_4, \dots, \eta_{\ell + 1}$ such that, for all $\z \neq 0$,
    \begin{equation*}
        \delta_{\beta} P(\xi) = \rho^{w+1} (\Dcal_{\beta,w} p)_{\boldsymbol{\theta}}(\eta).
    \end{equation*}
    The coefficients of $(\Dcal_{\beta,w} p)_{\boldsymbol{\theta}}$ are continuous on $\Sigma$ and are polynomials on each $\Sigma_j$.
\end{lemma}
\begin{proof}
    Recalling the definition of the shift operator $\delta_\beta$, we find that $\delta_\beta P$ has weight $w + 1$. In addition, the shift operator preserves the angular structure due to \cref{lem:differentiation-preserves-wild-structure} and the piecewise polynomial structure of the coefficients by \eqref{eq:derivative-coefficient}.
\end{proof}

With this, we now show that the angular density production $g_{n,\boldsymbol{\theta}}$ can be replaced by a reduced density $g^{\mathrm{red}}_{n,\boldsymbol{\theta}}$ which is a polynomial in $(\eta_4,\eta_5,\eta_6)$ instead of $(\eta_4, \dots, \eta_8)$. This is similar to the reduction to the normal-form representation in \cite[Definition 8]{jungel2006-01Nonlinearity}. In addition, in preparation for the interpolation step of the verification, we also characterise the dependence of $g^{\mathrm{red}}_{n,\boldsymbol{\theta}}$ on $n$ and, in particular, specify the maximal degree similar to \cref{lem:polynomial-degree-production}. For this, we first need a notion for admissible angular correctors. 

\begin{definition}\label{ass:admissible-correctors}
    Fix a weight $w$ and let $p_{\boldsymbol{\theta}}(\eta_4,\dots,\eta_\ell)$ with $\ell \geq 3$ be a polynomial with coefficients in $C^1(\Sigma)$. Additionally, assume that the coefficients are polynomial on each open set $\Sigma_j$ from \cref{ass:regularity-coefficients}. The function $p_{\boldsymbol{\theta}}(\eta_4,\dots,\eta_\ell)$ is called an \emph{admissible angular corrector of weight $w$} if the homogeneous extension 
    \begin{equation*}
        P(\xi) = \rho^w p_{\boldsymbol\theta} (\eta_4, \dots, \eta_\ell),
    \end{equation*}
    for $\z \neq 0$ extends to a function in $C^1(\R^{\ell})$. For $\ell = 3$, the family $p_{\boldsymbol{\theta}}$ only depends on $\boldsymbol{\theta}$.
\end{definition}

\begin{lemma}\label{lem:reduced-angular-density}
    Let $F$ be independent of the mobility exponent $n$ and assume that its coefficients satisfy \cref{ass:regularity-coefficients}. Then, there exists an admissible angular corrector $s_{n,\boldsymbol{\theta}}(\eta_4,\dots,\eta_7)$ with weight eleven such that
    \begin{equation}\label{eq:reduced-angular-shift}
        g^{\mathrm{red}}_{n,\boldsymbol{\theta}} := g_{n,\boldsymbol{\theta}} + (\Dcal_{n+8,11} s_{n})_{\boldsymbol{\theta}}
    \end{equation}
    is a polynomial in $(\eta_4,\eta_5,\eta_6)$ and $n$ with degree at most two in $\eta$ and at most three in $n$. The coefficient of $\eta_6^2$ is two. Its angular coefficients are continuous on $\Sigma$ and polynomial on each piece $\Sigma_j$. Its homogeneous extension is continuous on $\R^6$ and has the same production integral as $G_{n,8,F}$.
\end{lemma}
\begin{proof}
    We carry out the reduction for the full density $F$ in the original variables. With the flux polynomials $T_j$ from \eqref{eq:flux} define 
    \begin{equation*}
    \begin{split}
        \chi(\z)&=(\delta_7a)(\z,0)-\partial_3b(\z),\\
        H&=\delta_7\partial_4 F- \partial_3 F=2\xi_5+12\xi_1\xi_4+\chi(\z).
    \end{split}
    \end{equation*}
    Here $(\delta_7a)(\z,0)$ means that we set $\xi_4=0$ after applying the shift. Observe that the terms $\xi_4\partial_3a$ cancel in $\delta_7 \partial_4 F- \partial_3 F$, which yields the final expression for $H$.

    We check the regularity needed for these shifts. The function $\chi$ has weight five. By \cref{ass:regularity-coefficients} and \eqref{eq:derivative-coefficient}, its restriction to $\Sigma$ is $C^1$ and polynomial on each piece. Compactness of $\Sigma$ and homogeneity give
    \begin{equation*}
        |\chi(\z)|\leq C\rho^5,\qquad
        |\partial_j\chi(\z)|\leq C\rho^{5-j}
    \end{equation*}
    for $\z\neq\zerob$ and $j = 1,2,3$. Thus $\chi$ extends to a $C^1$ function on $\R^3$ with value and first derivatives zero at $\zerob$. This extension agrees with its definition there, since $a$ and $b$ have weights four and eight. Consequently, $\partial_4 F =2\xi_4+a$ and $H$ are globally $C^1$.

    The product rule for the shift operator \eqref{eq:shift-operator-product-rule} and the flux recursion \eqref{eq:flux} yield
    \begin{equation*}
    \begin{split}
        (\partial_4 F) T_4=\delta_{n+8}((\partial_4 F)T_3)-(\delta_7\partial_4 F)T_3, \qquad -HT_3=-\delta_{n+8}(HT_2)+(\delta_7H)T_2.
    \end{split}
    \end{equation*}
    Applying these identities to the expression \eqref{eq:production-densitiy} for $G_{n,8,F}$ gives
    \begin{equation}\label{eq:angular-grouped-production}
    \begin{split}
        \mathcal R_n[F] :=G_{n,8,F}+\delta_{n+8}(-(\partial_4 F)T_3+HT_2) =\Big(8F-\sum_{j=1}^4\xi_j(\partial_j F)\Big)T_0
             +(\partial_1 F)T_1+(\partial_2 F + \delta_7H)T_2.
    \end{split}
    \end{equation}
    The polynomials $T_0,T_1,T_2$ are affine in the higher variables $(\xi_4,\xi_5,\xi_6)$, with highest terms $\xi_4,\xi_5,\xi_6$, respectively. The same affine dependence holds for $\partial_1 F$, $\partial_2 F$ and $\delta_7H$. The remaining coefficient $8F-\sum_j\xi_j\partial_j F$ has leading term $6\xi_4^2$. Therefore, the only cubic term in \eqref{eq:angular-grouped-production} is $6\xi_4^3$. Since
    \begin{equation*}
        \delta_{n+8}(6\xi_3\xi_4^2) =6\xi_4^3+12\xi_3\xi_4\xi_5 +6(n+5)\xi_1\xi_3\xi_4^2,
    \end{equation*}
    subtracting this shift removes the cubic term. The coefficient of $\xi_6^2$ is two, from the product of $2\xi_6$ in $\delta_7H$ and $\xi_6$ in $T_2$.

    We therefore choose
    \begin{equation}\label{eq:angular-reduction-choice}
    \begin{split}
        S_n=-(\partial_4 F )T_3+HT_2-6\xi_3\xi_4^2, \qquad G_n^{\mathrm{red}} :=G_{n,8,F}+\delta_{n+8}S_n =\mathcal R_n[F]-\delta_{n+8}(6\xi_3\xi_4^2).
    \end{split}
    \end{equation}
    This fixes the representative for the entire density $F$. The corrector $S_n$ is globally $C^1$, has weight eleven and depends at most on $\xi_1,\dots,\xi_7$. The reduced production is continuous and has the asserted degree in the higher variables. The flux recursion gives $\deg_nT_j\leq j+1$. Thus \eqref{eq:angular-grouped-production} has degree at most three in $n$, while the cubic-removing shift is affine in $n$. This proves that the degree in $n$ is at most three.

    Finally, write $S_n=\rho^{11}s_{n,\boldsymbol{\theta}}$ and $G_n^{\mathrm{red}}=\rho^{12}g^{\mathrm{red}}_{n,\boldsymbol{\theta}}$. The coefficient formulas above and \eqref{eq:derivative-coefficient} show that $s_{n,\boldsymbol{\theta}}$ has $C^1$ angular coefficients that are polynomial on each $\Sigma_j$. Since its extension is globally $C^1$, it is admissible according to \cref{ass:admissible-correctors}. The angular shift identity in \cref{lem:angular-shift-operator} gives \eqref{eq:reduced-angular-shift}. Factoring out the radius $\rho^w$ with the corresponding weight $w$ preserves both polynomial degrees and the coefficient of $\eta_6^2$. Continuity gives the stated extension to $\z=\zerob$, and periodicity yields
    \begin{equation*}
        \int_{\Tbb}h^{n+8}(G_n^{\mathrm{red}}-G_{n,8,F})\dd x =\int_{\Tbb}\partial_x(h^{n+8}S_n)\dd x=0.
    \end{equation*}
    This completes the proof.
\end{proof}

With this, we can now state a sufficient condition for the inequalities in \cref{prop:sufficient-condition} in the angular representation.

\begin{lemma}\label{lem:sufficient-angular-inqualities}
    Fix the angular density $f_{\boldsymbol{\theta}}$ and mobility exponent $n$ with $8 \leq 7(n-\frac{3}{2})$ and let $g^{\mathrm{red}}_{n,\boldsymbol{\theta}}$ be the corresponding reduced angular production density according to \cref{lem:reduced-angular-density}. Suppose that there are $\kappa > 0$ and admissible angular correctors $r_{\boldsymbol{\theta}}$ and $q_{n,\boldsymbol{\theta}}$ of weights seven and eleven, respectively. Assume that $r_{\boldsymbol{\theta}}$ is independent of $\eta$ and $q_{n,\boldsymbol{\theta}}$ is a polynomial in $(\eta_4,\eta_5)$ only. If
    \begin{equation}\label{eq:sufficient-angular-inequalities}
        \begin{split}
            f_{\boldsymbol{\theta}}(\eta) + (\Dcal_{8,7} r)_{\theta}(\eta) - \kappa \theta_1^8 &\geq 0, \\
            g^{\mathrm{red}}_{n,\boldsymbol{\theta}} + (\Dcal_{n+8,11} q_n)_{\boldsymbol{\theta}} &\geq 0.
        \end{split}
    \end{equation}
    for every $\boldsymbol{\theta} \in \Sigma$ and $(\eta_4,\eta_5,\eta_6) \in \R^3$, then the homogeneous extensions $F(\xi) = \rho^8 f_{\boldsymbol{\theta}}(\eta)$ and $G_{n,8,F}(\xi) = \rho^{12} g_{n,\boldsymbol{\theta}}(\eta)$ satisfy \cref{prop:sufficient-condition} and therefore, $\Scal_{8,F}$ is an $n$-admissible entropy.
\end{lemma}
\begin{proof}
    Let $R = \rho^7 r_{\boldsymbol\theta}$ and $Q_n = \rho^{11} q_{n,\boldsymbol\theta}$ be the homogeneous extensions of $r_{\boldsymbol\theta}$ and $q_{n,\boldsymbol{\theta}}$. Additionally, let $S_n$ be the weight eleven corrector from \cref{lem:reduced-angular-density}. By admissibility $R \in C^1(\mathbb{R}^3)$, $Q_n \in C^1(\mathbb{R}^5)$, and $S_n \in C^1(\mathbb{R}^7)$. 

    For $\z \neq \zerob$, we multiply the inequalities \eqref{eq:sufficient-angular-inequalities} by $\rho^8$ and $\rho^{12}$ respectively to obtain 
    \begin{equation*} 
        F - \kappa \xi_1^8 + \delta_8 R \geq 0, \quad G_{n,8,F} + \delta_{n+8} (Q_n + S_n) \geq 0,
    \end{equation*}
    which is \eqref{eq:sufficient-conditions-entropy}. These inequalities extend to $\z = \zerob$ by continuity. Since $\alpha = 8$ satisfies \eqref{eq:alpha-admissibility} by assumption on the mobility exponent $n$, we find that $\Scal_{8,F}$ is indeed $n$-admissible by \cref{prop:sufficient-condition}.
\end{proof}

\subsubsection{Pointwise verification of angular polynomials}

We now explain the verification of angular polynomials, in particular to verify the inequalities in \cref{lem:sufficient-angular-inqualities}. As in the polynomial case, the explanation is split into two parts. First, the point-wise verification, and then the interpolation argument to extend the verification over compact intervals in the parameters. The main difference is that in the polynomial case, the only parameter was the mobility exponent $n$, whereas here the angle variables $\boldsymbol{\theta}$ also function as parameters that are varied over a compact set. We discuss the first step here, while the second step is handled in the next section. 

For the first step, we fix the angle $\boldsymbol\theta \in \Sigma$ and the mobility exponent $n$ such that $8 \leq 7(n-\frac{3}{2})$. Then the verification problem \eqref{eq:sufficient-angular-inequalities} for the angular densities becomes a purely polynomial verification problem. Similar to \eqref{eq:SOS-polynomial}, we reformulate as a sum-of-squares condition.

Since both $f_{\boldsymbol{\theta}}$ and $g_{n,\boldsymbol{\theta}}^\mathrm{red}$ are of degree at most two in all $\eta_j$, the relevant polynomial bases for the sum-of-squares conditions are $v_E = (1, \eta_4)^T$ and $v_P = (1, \eta_4, \eta_5, \eta_6)^T$. Then, the inequalities \eqref{eq:sufficient-angular-inequalities} are satisfied if there exist admissible correctors $r_{\boldsymbol{\theta}}$, $q_{n,\boldsymbol{\theta}}$ and symmetric, positive semidefinite matrices $A_{\boldsymbol{\theta}} \in \R^{2\times 2}$ and $B_{n,\boldsymbol{\theta}} \in \R^{4\times 4}$ such that
\begin{equation}\label{eq:SOS-angle}
\begin{split}
    f_{\boldsymbol{\theta}} + (\Dcal_{8,7} r)_{\boldsymbol{\theta}} - \kappa \theta_1^8 &= v_E^T A_{\boldsymbol{\theta}} v_E \\
    g_{n,\boldsymbol{\theta}}^\mathrm{red} + (\Dcal_{n+8,11} q_n)_{\boldsymbol{\theta}} &= v_P^T B_{n,\boldsymbol{\theta}} v_P
\end{split}
\end{equation}
for all $\boldsymbol{\theta} \in \Sigma$ and $(\eta_4,\eta_5,\eta_6) \in \R^3$.

\begin{remark}
    The matrix identities \eqref{eq:SOS-angle} can also be used to construct a candidate for an entropy functional. For this, we recall that by assumption, the coefficients of the density $f_{\boldsymbol{\theta}}$ are polynomial on every piece $\Sigma_j$ from \Cref{ass:regularity-coefficients}. Therefore, we choose finite polynomial bases for the angular coefficients of the density and angular correctors on every $\Sigma_j$. Moreover, we only require that the identities \eqref{eq:SOS-angle} hold for $\theta \in \Sigma$. For this, we use that the surface $\Sigma$ is determined by the polynomial equation $J(\boldsymbol{\theta}) = \theta_1^{12} + \theta_2^6 + \theta_3^4 - 1 = 0$. It is therefore sufficient that every coefficient in $\eta$ has a vanishing remainder after reduction modulo $J(\boldsymbol{\theta})$. We discuss this in more detail in the lead-up to \cref{lem:mobility-interpolation-angles}. We therefore obtain a system of linear equations by first comparing coefficients in $\eta$, followed by comparing angular coefficients after reduction modulo $J(\boldsymbol{\theta})$. As in the polynomial case, the remaining conditions then arise from the positive semidefiniteness of the matrices $A_{\boldsymbol{\theta}}$ and $B_{n,\boldsymbol{\theta}}$ for every $\boldsymbol{\theta} \in \Sigma$.
\end{remark}

\subsubsection{Interpolation in angles and mobility exponents}

We now turn to the second step of lifting a pointwise verification in a discrete and finite set of angles and mobility exponents onto the full set of angles $\Sigma$ and a finite interval of mobility exponents. As with the polynomial entropies in \cref{sec:entropy-polynomial}, the main difficulty is to guarantee that the matrices $A_{\boldsymbol{\theta}}$ and $B_{n, \boldsymbol{\theta}}$ are positive semidefinite for all angles and mobility exponents. Again, we use polynomial interpolation with Bernstein polynomials for this step. It is possible to treat both the angles and the mobility exponents in one interpolation step. However, to improve the exposition, we will treat them as two interpolation steps. This is also how the implementation of the verification process supplied in the supplementary materials is built. 

Interpolation in the angular variables faces two new challenges compared to the polynomial case. First, the coefficients of both the densities $f_{\boldsymbol{\theta}}, g_{n,\boldsymbol{\theta}}^\mathrm{red}$ and the angular correctors $r_{\boldsymbol{\theta}}, q_{n,\boldsymbol{\theta}}$ are only piecewise polynomial. To address this, we perform a separate interpolation argument for each piece $\Sigma_j$ in \cref{ass:regularity-coefficients}. On each piece, the coefficients are, by assumption, polynomials in the variables $(\theta_1,\theta_2,\theta_3)$. Second, the compact verification set is not a simple interval, but rather a smooth surface defined by the roots of the polynomial function $J(\boldsymbol{\theta}) = \theta_1^{12} + \theta_2^6 + \theta_3^4 - 1$. Moreover, using a two-coordinate parameterisation of this surface would generally remove the polynomial structure from the problem. 

Instead, we proceed as follows. Fix one piece $\Sigma_\ell$ and one mobility exponent $n$ and write $M(\boldsymbol{\theta})$ for the polynomial matrix obtained from either $A_{\boldsymbol{\theta}}$ or $B_{n,\boldsymbol{\theta}}$ on this piece. In what follows, we treat $M(\boldsymbol{\theta})$ as a polynomial on $\mathbb{R}^3$ instead of restricting it to $\Sigma_j$. In addition, we denote the degree of $M(\boldsymbol{\theta})$ in the variable $\theta_k$ by $d_k$.

\begin{figure}[H]
    \centering
    \includegraphics[width=0.5\linewidth]{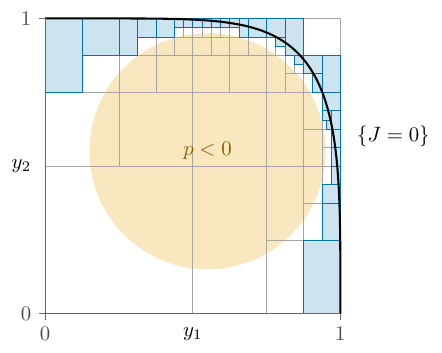}
    \caption{Schematic depiction of the box-decomposition algorithm for a polynomial $p$ used in \cref{lem:box-algorithm}. The relevant piece $\Sigma_k$ given as $\{J = 0\}$ is depicted as a solid line, and the selected boxes are highlighted in light blue. In particular, this illustrates that $p$ need not be non-negative everywhere to be admissible.}
    \label{fig:subdivision}
\end{figure}

We then generate a finite cover of $\Sigma_\ell$ in $\mathbb{R}^3$ using boxes obtained from a subdivision algorithm, see \cref{fig:subdivision} for illustration. Let $Q = \prod_{k=1}^{3} [a_k,b_k] \subset \R^3$ be one such box with $a_k < b_k$ and define $s_k := \frac{\theta_k - a_k}{b_k - a_k} \in [0,1]$ for all $\boldsymbol{\theta} \in Q$. Then, there exist unique matrices $M_{ijk}^Q$ such that $M(\boldsymbol{\theta})$ is given as
\begin{equation}\label{eq:Bernstein-interpolation-angles}
    M(\boldsymbol{\theta}) = \sum_{i = 0}^{d_1} \sum_{j = 0}^{d_2} \sum_{k = 0}^{d_3} b_{i,d_1}(s_1) b_{j,d_2}(s_2) b_{k,d_3}(s_3) M_{ijk}^Q
\end{equation}
where $b_{\ell,d}$ are the Bernstein polynomials given in \eqref{eq:Bernstein-basis}. This is the multivariable version of the Bernstein interpolation used in the polynomial case, see \cref{lem:bernstein-interpolation}.

Similar to the polynomial case, the verification now imposes a definiteness condition on the Bernstein coefficients $M_{ijk}^Q$ instead of any point evaluation of the matrix $M(\boldsymbol{\theta})$. This implies that $M(\boldsymbol{\theta})$ is positive semidefinite on the box $Q$. Since we are only interested in the definiteness of $M$ on $\Sigma_\ell$, it suffices to check the definiteness of $M_{ijk}^Q$ for boxes $Q$ that contain a part of $\Sigma_\ell$. The following lemma makes this precise.

\begin{lemma}\label{lem:box-algorithm}
    Let $Q_0 \subset \R^3$ be a closed box such that $\overline{\Sigma}_\ell \subset Q_0$. Let $M = M(\boldsymbol{\theta})$ be a symmetric polynomial matrix on $Q_0$. Suppose that there exists a finite subdivision of $Q_0$ such that the following condition holds for every box $Q$ in the subdivision. Either $Q \cap \overline{\Sigma}_\ell = \emptyset$ or all Bernstein matrices $M^{Q}_{ijk}$ are positive semidefinite. Then $M(\boldsymbol{\theta})$ is positive semidefinite for all $\boldsymbol{\theta} \in \Sigma_\ell$.
\end{lemma}
\begin{proof}
    Every point on $\overline{\Sigma}_\ell$ lies in one box $Q$ since $\overline{\Sigma}_\ell \subset Q_0$. By assumption, all Bernstein coefficients $M_{ijk}^Q$ for this box are positive semidefinite. Hence, $M(\boldsymbol{\theta})$ can be written as a convex combination of positive semidefinite matrices by \eqref{eq:Bernstein-interpolation-angles} and is therefore positive semidefinite on $Q$ and specifically at every point in $\overline{\Sigma}_\ell$.
\end{proof}

\begin{remark}
    We highlight that the current algorithm actually supplies a stronger statement. It guarantees that the matrix $M(\boldsymbol{\theta})$ is positive semidefinite on each box $Q$ that contains a part of $\Sigma_k$. Therefore, if $\det(M(\boldsymbol{\theta}))$ has a root on $\Sigma_k$, this condition may be too strong. Indeed, we will see in the practical verification of the concrete entropy \eqref{eq:ansatz-angular-entropy} that we need to factor out known roots before applying the verification algorithm, see \cref{sec:verification}.
\end{remark}

To verify rigorously which boxes contain parts of $\Sigma_\ell$, we exploit that points on $\Sigma_\ell$ are roots of the polynomial $J(\boldsymbol{\theta}) = \theta_1^{12} + \theta_2^6 + \theta_3^4 -1$. Given a box $Q = \prod_{k = 1}^3 [a_k,b_k]$ with $a_k < b_k$, the minimum and maximum of $J(\boldsymbol{\theta})$ on $Q$ are given by
\begin{equation*}
    \min_{\boldsymbol{\theta} \in Q} J(\boldsymbol{\theta}) = m_1^{12} + m_2^{6} + m_3^4 - 1, \qquad \max_{\boldsymbol{\theta}} J(\boldsymbol{\theta}) = M_1^{12} + M_2^{6} + M_3^4 - 1
\end{equation*}
with $m_k = \min_{s \in [a_k,b_k]} |s|$ and $M_k = \max(|a_k|, |b_k|)$. If the minimum is strictly positive or the maximum is strictly negative, we exclude the box $Q$. Otherwise, it contains a zero of $J(\boldsymbol{\theta})$ and thus a part of $\Sigma$, and we retain it.

Finally, we discuss the verification across an interval of mobility exponents. In $\eqref{eq:SOS-angle}_1$ we take $f_{\boldsymbol{\theta}}$, $r_{\boldsymbol{\theta}}$ and $A_{\boldsymbol{\theta}}$ independent of $n$. Therefore, the first condition only needs to be verified at one mobility exponent. 

For $\eqref{eq:SOS-angle}_2$, we recall that by \cref{lem:reduced-angular-density}, the reduced angular production density $g_{n,\boldsymbol{\theta}}^\mathrm{red}$ has degree at most three in $n$. The main difference to the polynomial case is that we choose admissible angular correctors $q_{n,\boldsymbol{\theta}}$ which are polynomials in $n$ with degree at most two to compensate for the $n$-dependence of the applied shift operator. Indeed, the resulting polynomial after applying the angular shift $\Dcal_{n+8,11}$ has degree at most three. To see this, let $Q_n=\rho^{11}q_{n,\boldsymbol\theta}$ be the homogeneous extension. Recalling the definition of $\delta_\beta$, see \eqref{def:shift-operator}, we find $\delta_{n+8}Q_n=\delta_8Q_n+n\xi_1Q_n$. Using the implicit definition of the angular shift operator in \cref{lem:angular-shift-operator} and $\xi_1=\rho\theta_1$, we obtain, after dividing by $\rho^{12}$,
\begin{equation*}
    (\Dcal_{n+8,11}q_n)_{\boldsymbol\theta} = (\Dcal_{8,11}q_n)_{\boldsymbol\theta} + n\theta_1q_{n,\boldsymbol\theta}.
\end{equation*}
The shift operator $\Dcal_{8,11}$ does not change the dependence on $n$, and therefore, if $q_{n,\boldsymbol{\theta}}$ is a polynomial with degree at most two in $n$, then the shift $\Dcal_{n+8,11} q_n$ is a polynomial with degree at most three. 

To verify positive semidefiniteness of $B_{n,\boldsymbol{\theta}}$, we again use a representation with four unique Bernstein coefficients $B_{j,\boldsymbol{\theta}}$, $j = 0,1,2,3$, which are now functions of $\boldsymbol{\theta} \in \Sigma$. Nevertheless, the verification is still the same: positive semidefiniteness of the Bernstein coefficients implies positive semidefiniteness of $B_{n,\boldsymbol{\theta}}$ throughout the interval of mobility exponents. Semidefiniteness of the Bernstein coefficients for all angles $\boldsymbol{\theta} \in \Sigma$ is then supplied by the previous \cref{lem:box-algorithm}.

Since both sides in $\eqref{eq:SOS-angle}_2$ are polynomials in $n$ with degree at most three, it suffices to verify equality at four points in the interval of mobility exponents. These points are again chosen equidistantly. It remains to verify on each piece $\Sigma_\ell$ of $\Sigma$ that the resulting polynomial in $\boldsymbol{\theta}$ vanishes. For this, we use again that $\Sigma$ is given by the roots of the polynomial $J(\boldsymbol{\theta})$ and show that at each node $n(s_j)$ all coefficients of polynomial $g_{n(s_j),\boldsymbol{\theta}}^{\mathrm{red}} + (\Dcal_{n(s_j)+8,11} q_{n(s_j)})_{\theta} - v_P^T \Big(\sum_{\ell = 0}^3 b_{\ell,3}(s_j) B_{\ell,\boldsymbol{\theta}}\Big) v_P$ in $(\eta_4,\eta_5,\eta_6)$ vanish modulo $J(\boldsymbol{\theta})$ using polynomial division. That is, we repeatedly substitute $\theta_1^{12} = 1- \theta_2^6 - \theta_3^4$ and check if the remainder vanishes. Since $J(\theta)$ vanishes on $\Sigma$, this establishes $\eqref{eq:SOS-angle}_2$ holds on $\Sigma$.

Summarising, we have the following result, cf.~\cref{lem:bernstein-interpolation}.

\begin{lemma}\label{lem:mobility-interpolation-angles}
    Let $[n_0,n_1]$ with $n_0 < n_1$ and $8 \leq 7 (n_0 - \frac{3}{2})$. Fix $f_{\boldsymbol{\theta}}$, an admissible corrector $r_{\boldsymbol{\theta}}$ with weight seven and $\kappa > 0$ independently of $n \in [n_0,n_1]$ such that $\eqref{eq:SOS-angle}_1$ holds with a symmetric, positive semidefinite matrix $A_{\boldsymbol{\theta}}$ for every $\boldsymbol{\theta} \in \Sigma$. 
    
    Additionally, let $q_{n,\boldsymbol\theta} = q_{n,\boldsymbol{\theta}}(\eta_4,\eta_5)$ be an admissible corrector with weight eleven of degree at most two in $n$, and let $B_{0,\boldsymbol\theta},\dots,B_{3,\boldsymbol\theta}$ be symmetric matrices. Let $n(s) = (1-s) n_0 + s n_1$ and suppose that these four matrices are positive semidefinite for every $\boldsymbol\theta\in\Sigma$ and that
    \begin{equation*}
        g_{n(s_j),\boldsymbol{\theta}}^{\mathrm{red}} + (\Dcal_{n(s_j)+8,11} q_{n(s_j)})_{\theta} = v_P^T \Big(\sum_{\ell = 0}^3 b_{\ell,3}(s_j) B_{\ell,\boldsymbol{\theta}}\Big) v_P
    \end{equation*}
    for $s_j=j/3$, $j=0,\dots,3$, every $\boldsymbol\theta\in\Sigma$ and every $(\eta_4,\eta_5,\eta_6)\in\mathbb R^3$. Then $\Scal_{8,F}$ is $n$-admissible for every $n\in[n_0,n_1]$.
\end{lemma}

\subsubsection{Explicit entropy functional}\label{sec:explicit-angular-candidate}

We now provide an explicit entropy of the form \eqref{eq:angular-form} that turns out to be $n$-admissible for $n \in [2.9984,3.5]$ and thus closes the gap between the mobility exponents covered by polynomial entropies and those covered by classical theory. For this, we set the linear coefficient $a(z) = 0$ and thus, we consider
\begin{equation}\label{eq:ansatz-angular-entropy}
    f_{\boldsymbol{\theta}}(\eta_4) = \eta_4^2 + \hat{b}(\boldsymbol{\theta}), \qquad \hat{b}(\boldsymbol{\theta}) = c (\theta_2 - \frac{1}{2} \theta_1^2)^4 + \theta_3^2 p(\boldsymbol{\theta}), \quad c = \frac{100029612563}{12000000000},
\end{equation}
where $p(\boldsymbol{\theta})$ is a polynomial of total degree at most five on $\Sigma$. More specifically, we consider polynomials $p$ of the form
\begin{equation*}
    p(\boldsymbol{\theta}) = \sum_{i,j,k} c_{i,j,k} m_{i,j,k}^8, \qquad m_{i,j,k}^d = \theta_1^i \theta_2^j \theta_3^k
\end{equation*}
with $i + k$ even. The coefficients $c_{i,j,k}$ are explicitly given in \cref{app:angular-coefficients}. In particular, the homogeneous extension of \eqref{eq:ansatz-angular-entropy} is of the form \eqref{eq:angular-form} and satisfies \cref{ass:regularity-coefficients} with $\Sigma$ as the only piece since $\hat{b}$ is a polynomial on all of $\Sigma$.

To motivate this specific choice, we consider the quadratic cap $q(x) = 1 - x^2$ for $x \in (-1,1)$. This is a stationary solution to the thin-film equation \eqref{eq:thin-film-equation}. Since it will be part of the rigorous treatment in \cref{sec:necessary-conditions}, specifically \cref{sec:proof-necessary-1}, we restrict ourselves here to a formal discussion and refer the reader to that section for the detailed calculations. As shown in Step 2 of \cref{sec:proof-necessary-1}, an admissible entropy $\Scal$ satisfies $D\Scal[q] = \mathrm{const}$. We now build a candidate for an angular density such that the corresponding entropy candidate has this property.

First, we note that the corresponding entropy candidate to $(\theta_2 - \frac{1}{2} \theta_1^2)^4$ is given by $\int_\Tbb K[h]^4 \dd x$ with $K[h] := h \partial_x^2 h - \frac{1}{2} (\partial_x h)^2$. This is an entropy candidate with weight eight. In addition, $\partial_x K[h] = h \partial_x^3 h$ and thus, $K[q]$ is constant. Moreover, the variational derivative of $\int_\Tbb K[h]^4 \dd x$ along solutions to \eqref{eq:thin-film-equation} at the profile $q$ is given by $12 q'' K[q]^3$, which is constant.

In addition, we obtain that the estimate
\begin{equation*}
    \int_\Tbb K[h]^4 \dd x \geq \Big(\frac{9}{14}\Big)^4 \int_\Tbb (\partial_x h)^8 \dd x
\end{equation*}
holds. This follows from applying Hölder's inequality to the identity
\begin{equation*}
    \int_{\Tbb} K[h] (\partial_x h)^6 \dd x = - \frac{9}{14} \int_{\Tbb} (\partial_x h)^8 \dd x 
\end{equation*}
which we obtain by integration by parts of $\int_\Tbb (\partial_x h)^8 \dd x$. Therefore, $(\theta_2 - \frac{1}{2} \theta_1^2)^4$ is a good candidate for an angular density, as the corresponding entropy candidate is compatible with the necessary conditions at the quadratic profile $q$ and, in fact, already satisfies the condition \cref{admissible-entropy-2}. However, it does not satisfy \cref{admissible-entropy-1} and is therefore not an actual entropy. Hence, we extend the ansatz by adding $\eta_4^2$ and $\theta_3^2 p(\boldsymbol{\theta})$. Neither term contributes to the entropy production at the quadratic profile, and thus, the ansatz \eqref{eq:ansatz-angular-entropy} is indeed compatible with the necessary condition at the quadratic profile $q$.

\subsubsection{Verification of the entropy family \eqref{eq:ansatz-angular-entropy}}\label{sec:verification}

We now explain how the general verification framework is used to obtain computer-assisted verification that \eqref{eq:ansatz-angular-entropy} with coefficients $c_{i,j,k}$ supplied in \cref{app:angular-coefficients} indeed defines an $n$-admissible entropy for $n \in [n_0,n_1]$ with $n_0 = \frac{1874}{625}$ and $n_1 = \frac{7}{2}$. Although the coefficients in the ansatz \eqref{eq:ansatz-angular-entropy} are polynomials on the whole surface $\Sigma$, we still need to define a decomposition of $\Sigma$ into $\Sigma_+$ and $\Sigma_-$ defined by
\begin{equation}
    \Sigma_- := \{\boldsymbol{\theta} \in \Sigma \,:\, \theta_2 < 0\}, \qquad \Sigma_+ := \{\boldsymbol{\theta} \in \Sigma \,:\, \theta_2 > 0\}.
\end{equation}
This seems necessary to obtain admissible angular correctors in the production matrix equation $\eqref{eq:SOS-angle}_2$. This is formally motivated by the different behaviour of the variational derivative of $\int_\Tbb K[h]^4 \dd x$ on concave and convex profiles. More specifically, we find that the variational derivative is always non-negative on the concave parts of quadratic profiles, but may be negative on the convex parts. Recalling that $\theta_2 = \frac{\partial_x^2 h}{h \rho^2}$ the pieces $\Sigma_{\pm}$ indeed encode the curvature.

Recalling the discussion before \cref{lem:mobility-interpolation-angles}, we choose the corrector $r_{\boldsymbol{\theta}}$ as a polynomial in $\boldsymbol{\theta}$ independent of $n$. For the corrector $q_{n,\boldsymbol{\theta}}$ we choose the general form
\begin{equation*}
    q_{n,\boldsymbol{\theta}} = \sum_{i+j \leq 2} c_{ij,n}(\boldsymbol{\theta}) \eta_4^i \eta_5^j + \max(\theta_2,0)^2 \sum_{i+j \leq 1} c^+_{ij,n}(\boldsymbol{\theta}) \eta_4^i \eta_5^j,
\end{equation*}
where $c_{ij,n}$ and $c_{ij,n}^+$ are polynomials in $\boldsymbol{\theta}$ and have degree at most two in $n$. The second term is only supported in $\Sigma_+$, and it vanishes quadratically for $\theta_2 = 0$. Therefore, the coefficients are in $C^1(\Sigma)$ and are polynomial on each piece $\Sigma_\pm$. In addition, the correctors are admissible by a similar extension argument as the one following \cref{ass:regularity-coefficients}.

We choose a density $f_{\boldsymbol{\theta}}$ that is even under spatial reflection $x \mapsto -x$ and correctors that are odd under spatial reflection. In addition, we note that the shift operator maps an odd function to an even one, which follows directly from $\delta_\beta R = h^{-\beta} \partial_x(h^\beta R)$. Therefore, using that $\xi_j \mapsto (-1)^j \xi_j$ under reflection, we find that the matrix equations \eqref{eq:SOS-angle} are invariant under
\begin{equation*}
    (\theta_1,\theta_2,\theta_3,\eta_4,\eta_5,\eta_6) \mapsto (-\theta_1,\theta_2,-\theta_3,\eta_4,-\eta_5,\eta_6).
\end{equation*}
Hence, we may restrict the verification to $\theta_1 \geq 0$. Given the decomposition of the surface $\Sigma$ into $\Sigma_\pm$, we therefore define the root boxes for the subdivision algorithm to be
\begin{equation}\label{eq:base-boxes}
    Q_- = [0,1] \times [-1,0] \times [-1,1], \qquad Q_+ = [0,1] \times [0,1] \times [-1,1].
\end{equation}
The subdivisions are supplied to the verifier as finite binary subdivision trees, each rooted in one of the two boxes.

To verify the entropy family, we need to verify the matrix equations
\begin{equation}\label{eq:matrix-equations-verifications}
\begin{split}
    f_{\boldsymbol{\theta}} - \kappa \theta_1^8 + \Dcal_{8,7} r_{\boldsymbol{\theta}} &= v_{E}^T A_{\pm}(\boldsymbol{\theta}) v_E, \\
    g_{n(s),\boldsymbol{\theta}}^{\mathrm{red}} + \Dcal_{n(s)+8,11} q_{n(s),\boldsymbol{\theta}} &= v_P^T \Big(\sum_{j = 0}^3 b_{j,3}(s) B_{\pm,j}(\boldsymbol{\theta})\Big) v_P
\end{split}
\end{equation}
on each piece $\Sigma_\pm$ with positive semidefinite matrices $A_{\pm}(\boldsymbol{\theta})$ and $B_{\pm,j}(\boldsymbol{\theta})$ with $j = 0,1,2,3$. Here the reduced production density is determined from a supplied density by \cref{lem:reduced-angular-density}.

In addition to the matrices $A_{\pm}(\boldsymbol{\theta})$ and $B_{\pm,j}(\boldsymbol{\theta})$ themselves, they are supplied in a factorised form $L D L^T$ with a diagonal matrix $D$ and upper triangular matrices $L$. In contrast to the polynomial case, these matrices are now polynomials in $\boldsymbol{\theta}$ with rational components. More precisely, the verifier receives the matrices
\begin{equation}\label{eq:matrix-factorisation}
    \begin{split}
        A_{\pm}(\boldsymbol{\theta})
        &= V_\pm(\boldsymbol{\theta})
           \begin{pmatrix}
               E_{\pm}(\boldsymbol{\theta}) & 0 \\
               0                             & 1
           \end{pmatrix}
           V_\pm(\boldsymbol{\theta})^{T}, \\
        d_{\pm,j}(\boldsymbol{\theta})\,B_{\pm,j}(\boldsymbol{\theta})
        &= U_{\pm,j}(\boldsymbol{\theta})
           \begin{pmatrix}
               D_{\pm,j}(\boldsymbol{\theta}) & 0 & 0 & 0 \\
               0 & 1 & 0 & 0 \\
               0 & 0 & d_{\pm,j}(\boldsymbol{\theta})\lambda_{\pm,j} & 0 \\
               0 & 0 & 0 & 2d_{\pm,j}(\boldsymbol{\theta})
           \end{pmatrix}
           U_{\pm,j}(\boldsymbol{\theta})^{T}
    \end{split}
\end{equation}
The multiplier $d_{\pm,j}$ removes the denominators in the factorisation and ensures that all terms are polynomials in $\boldsymbol{\theta}$. In addition, the $\lambda_{\pm,j} > 0$ are rational constants. We briefly comment on the explicit constants one and two in the bottom right entries of both diagonal matrices: these correspond to the $\eta_4^2$- and $\eta_6^2$-term respectively. Since the corrector $r_{\boldsymbol{\theta}}$ does not contain any $\eta_4$, its shift is at most linear in $\eta_4$ and hence the only $\eta_4^2$-term in the left-hand side of $\eqref{eq:SOS-angle}_1$ comes from $f_{\boldsymbol{\theta}}$ and has coefficient one. Similarly, the only $\eta_6^2$-term in $\eqref{eq:SOS-angle}_2$ is given by $g_{n,\boldsymbol{\theta}}^\mathrm{red}$ since the corrector $q_{n,\boldsymbol{\theta}}$ contains no $\eta_6$. By \cref{lem:reduced-angular-density}, this coefficient equals two.

The verifier checks the factorisation by computing the matrix-vector products. It then remains to verify that
\begin{equation}
    E_{\pm}(\boldsymbol{\theta}) \geq 0, \quad d_{\pm,j}(\boldsymbol{\theta}) > 0, \quad D_{\pm,j}(\boldsymbol{\theta}) \geq 0.
\end{equation}
for all $j = 0,1,2,3$ and $\theta \in \Sigma_\pm$. As in the polynomial case, these conditions guarantee that the matrices $A_{\pm}(\boldsymbol{\theta})$ and $B_{\pm,j}(\boldsymbol{\theta})$ are positive-semidefinite. \Cref{lem:bernstein-interpolation} then yields positive semidefiniteness on $[n_0,n_1]$. 

The first two conditions are verified using the box-decomposition result \cref{lem:box-algorithm}. This is possible, since the first inequality is, in fact, strict. Therefore, we find a decomposition such that all relevant (scalar) Bernstein coefficients are strictly positive.

The factors $D_{\pm,j}(\boldsymbol{\theta})$ require extra steps to handle known roots. These arguments differ between the two pieces $\Sigma_\pm$: on $\Sigma_-$, the verifier checks the factorisation
\begin{equation*}
    D_{-,j}(\boldsymbol{\theta}) = \theta_3^2 H_j(\boldsymbol{\theta})
\end{equation*}
and then verifies that $H_j(\boldsymbol{\theta}) > 0$ on $\Sigma_-$ again using the box-decomposition algorithm \cref{lem:box-algorithm}. 

On the piece $\Sigma_+$, the supplied $D_{+,j}$ have known roots at $(\theta_1,\theta_2,\theta_3) = (1,0,0)$ that are treated through local expansion. Every monomial of the supplied $D_{+,j}$ has total degree at least two in $(\theta_2,\theta_3)$. Therefore, it admits the representation
\begin{equation}\label{eq:D-decomposition}
    D_{+,j}(\boldsymbol{\theta}) = \alpha_j\theta_2^2 + 2\beta_j \theta_2 \theta_3 + \gamma_j \theta_3^2
\end{equation}
with polynomial coefficients. To show that this quadratic form is non-negative locally around $(\theta_2,\theta_3) =(0,0)$ it is sufficient to verify that $\begin{pmatrix}
    \alpha_j & \beta_j \\ \beta_j & \gamma_j
\end{pmatrix}$ is positive definite in a neighbourhood of $(1,0,0)$. For the verification, we use the following lemma.

\begin{lemma}\label{lem:trivial-matrix-lemma}
    Let $\delta = \frac{1}{256}$ and define the set
    \begin{equation*}
        N_\delta := \{\boldsymbol{\theta} \in \overline{\Sigma}_+ \,:\, \theta_1 \geq 0, 0 \leq \theta_2 \leq \delta, |\theta_3| \leq \delta\}.
    \end{equation*}
    Assume that $D_{+,j}(\boldsymbol{\theta})$ is given by \eqref{eq:D-decomposition} such that there are rational bounds such that $\alpha_j \geq \underline{\alpha} > 0$, $\gamma_j \geq \underline{\gamma} > 0$ and $|\beta_j| \leq \overline{\beta}$ on
    \begin{equation}\label{eq:box-lemma}
        [1-\delta^6 - \delta^4,1] \times [0,\delta] \times [-\delta,\delta]
    \end{equation}
    with $\underline{\alpha} \underline{\gamma} > \overline{\beta}^2$. Then $D_{+,j} \geq 0$ on $N_\delta$.
\end{lemma}
\begin{proof}
    The stated coefficient bounds imply that the matrix $\begin{pmatrix}
    \alpha_j & \beta_j \\ \beta_j & \gamma_j
\end{pmatrix}$ is positive definite. In addition, $N_{\delta}$ is fully contained within this set since for $\boldsymbol{\theta} \in N_{\delta}$ we have
    \begin{equation*}
        0 \leq 1 - \theta_1 \leq 1 - \theta_1^{12} = \theta_2^6 + \theta_3^4 \leq \delta^6 + \delta^4.
    \end{equation*}
    Evaluating the corresponding quadratic form at $(\theta_2,\theta_3)$ then completes the proof.
\end{proof}

For this family, the verifier establishes the coefficient bounds in \cref{lem:trivial-matrix-lemma} by expanding each of $\alpha_j,\beta_j,\gamma_j$ in $(1-\theta_1,\theta_2,\theta_3)$. More precisely, let $P$ denote any of the coefficients. If
\begin{equation*}
    P(1-t,u,v)=\sum_{j,k,\ell}a_{jk\ell}t^j u^k v^\ell,
\end{equation*}
then throughout the box \eqref{eq:box-lemma} the estimate
\begin{equation*}
    |P(\boldsymbol{\theta})-a_{000}|
        \leq\sum_{j+k+\ell>0}|a_{jk\ell}|(\delta^6+\delta^4)^j\delta^{k+\ell}
\end{equation*}
holds. All quantities in this estimate are rational. Applying it to the three coefficients gives the required bounds, which are checked separately for the four production matrices. On the remaining part of $\Sigma_+$, the signs of $D_{+,j}$ are verified by the box-decomposition algorithm of \cref{lem:box-algorithm}. This concludes the sign-verification of $D_{+,j}$ on $\Sigma_+$.

To summarise, the verification data supplied in the supplementary material are the matrices $A_\pm(\boldsymbol{\theta})$ and $B_{\pm,j}(\boldsymbol{\theta})$, $j = 0,1,2,3$ as well as their factorisation \eqref{eq:matrix-factorisation}. It also supplies the corrector $r_{\boldsymbol{\theta}}$ and the evaluations of $q_{n,\boldsymbol{\theta}}$ at $n = n_0,n_m,n_1$. Furthermore, it supplies the eighteen finite binary subdivision trees, each rooted in one of the boxes \eqref{eq:base-boxes}. The four trees for the factors $D_{+,j}$ additionally provide the local coefficient bounds used in \cref{lem:trivial-matrix-lemma}. All coefficients and numbers are given as exact rationals. The verifier checks the following conditions.
\begin{enumerate}
    \item Verify that the three tables give the same full angular coefficient $\hat b$ and corrector $r_{\boldsymbol{\theta}}$, that $\kappa>0$, and that the coefficient formulas have the stated homogeneities, reflection properties and matching factors. Verify $8\leq7(n_0-\frac32)$, which implies the exponent condition for every $n\in[n_0,n_1]$.
    \item Verify $\eqref{eq:matrix-equations-verifications}_1$: On each piece, subtract $v_E^T A_\pm v_E$ and verify that every coefficient in $\eta_4$ has zero remainder after polynomial division by $J(\boldsymbol{\theta})$.
    \item For $s_j=j/3$, $j=0,1,2,3$, compute the corrected production from $f_{\boldsymbol{\theta}}$, the representative in \cref{lem:reduced-angular-density} and the interpolated corrector from the supplied point evaluations. On each piece, verify that every coefficient in $(\eta_4,\eta_5,\eta_6)$ of
    \begin{equation*}
        g^{\mathrm{red}}_{n(s_j),\boldsymbol{\theta}} +(\Dcal_{n(s_j)+8,11}q_{n(s_j)})_{\boldsymbol{\theta}} -v_P^T\Big(\sum_{i=0}^3 b_{i,3}(s_j)B_{\sigma,i}\Big)v_P
    \end{equation*}
    has zero remainder after division by $J(\boldsymbol{\theta})$.
    \item Verify symmetry of the supplied matrices and verify the polynomial factorisation identities \eqref{eq:matrix-factorisation} by multiplication and coefficient comparison. Check $\lambda_{\pm,j}>0$. Verify $D_{-,j}=\theta_3^2H_j$, and verify \eqref{eq:D-decomposition} and its rational coefficient bounds for all $j = 0,1,2,3$.
    \item Check the eighteen subdivision trees for the two energy factors $E_\sigma$, the eight positive multipliers $d_{\sigma,j}$, the four quotients $H_j$ and the four convex factors $D_{+,j}$. At each internal node, bisect the specified coordinate at its midpoint and verify that both children are present. At every leaf, verify its declared exclusion, Bernstein sign or local positivity condition. Verify that the supplied trees describe complete finite subdivisions of their root boxes.
\end{enumerate}
Since it would be computationally prohibitive to supply the Bernstein matrices with the data, the verifier computes the Bernstein coefficients from the supplied subdivisions: it changes polynomial basis on each root box and uses exact midpoint subdivision on its children. All identity and sign checks therefore use rational arithmetic. Reflection extends non-negativity of the corrected densities to all of $\Sigma$, and mobility interpolation gives the following result by a direct application of \cref{prop:sufficient-condition}.

\begin{lemma}\label{lem:admissible-entropy-angular}
    The functional $\Scal_{8,F}$ determined by \eqref{eq:ansatz-angular-entropy}, with the coefficients supplied in the supplementary material, is an $n$-admissible entropy of order $m = 4$ for every $n\in[\frac{1874}{625},\frac{7}{2}]$. The same density $F$ is used throughout this interval, and \eqref{eq:sufficient-angular-inequalities} holds with $\kappa=\frac{1}{100}$.
\end{lemma}

\section{Necessary conditions for the existence of admissible entropies}\label{sec:necessary-conditions}

In \Cref{thm:existence-entropy} we have shown that there is an $n$-admissible entropy for $n\geq \tfrac{87}{38}$ whose construction required finding a weight-homogeneous polynomial of order $m=15$. This section addresses the converse question: for which mobility exponents $n$ can an $n$-admissible entropy exist at all? We will prove that an $n$-admissible entropy in the sense of \Cref{def:admisible-entropy} can only exist for $n> \tfrac{9}{4}$. This threshold is therefore a limitation of the method. We point out that the formal asymptotics in \cite{king2025-05PhilosophicalTransactionsoftheRoyalSocietyA:MathematicalPhysicalandEngineeringSciences} suggest that film rupture solutions are only possible for $n<2$. Furthermore, we prove that $n$-admissible entropies with weight $2m$ so that $F$ is non-degenerate in its highest variable $\xi_m$, only exist if $n\geq n_m := \tfrac{9}{4} + \tfrac{9}{4(4m-3)}$. This is the reason for the high orders in the construction of polynomial entropies in \Cref{sec:entropy-polynomial}. Moreover, since, for $m = 15$, we are able to construct polynomial entropies which are $n$-admissible right up to $n_m$, this also gives rise to \Cref{conj:entropy-works}.

We will assume throughout this section that $m\geq 1$ and $\alpha >0$ are fixed, $F\in C^1(\R^m)$ is homogeneous with weight $2m$ and $\Scal_{\alpha,F}$ satisfies \Cref{admissible-entropy-1,admissible-entropy-2}. We point out that we do not assume $F$ to be polynomial.

\begin{definition}\label{def:generic}
    We call $F$ \emph{generic} of order $m$ if
    \begin{equation*}
        F(0,\ldots,0,\xi_m) = \beta \xi_m^2, \quad \text{for all }\xi_m \in \R
    \end{equation*}
    for some $\beta \neq 0$.
\end{definition}

\begin{theorem}\label{thm:necessary-condition-alpha}
    Let $\tfrac{3}{2} < n < 3$, $F\in C^1(\R^m)$ be homogeneous with weight $2m$, and let $\Scal_{\alpha,F}$ satisfy \Cref{admissible-entropy-1,admissible-entropy-2}.
    \begin{thmenum}
        \item\thmitemlabel{it:necessary-condition-alpha-1} It holds $\alpha \leq 2m + 3 - n$.
        \item\thmitemlabel{it:necessary-condition-alpha-2} It holds $\alpha > (2m-1) \tfrac{n}{3}$.
        \item\thmitemlabel{it:necessary-condition-alpha-3} If $F$ is generic, then $\alpha \geq \tfrac{2mn}{3}$.
    \end{thmenum}
\end{theorem}

\begin{figure}[H]
    \centering
    \includegraphics[width=0.99\linewidth]{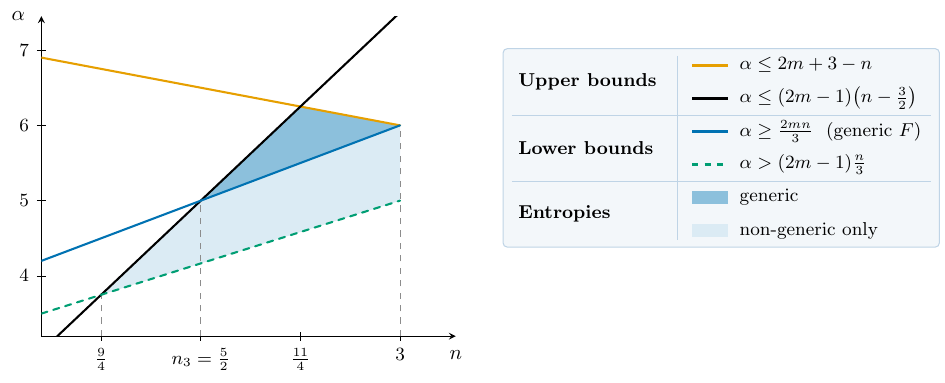}
    \caption{The restrictions on the exponent $\alpha$ for $m=3$. An $n$-admissible entropy of order $m$ can only exist in the shaded region and a generic one only in the dark triangle, whose left corner lies at $n=n_m$.}
    \label{fig:parameter-triangle}
\end{figure}

The proof of this theorem is found below in \Cref{sec:proof-necessary-1,sec:proof-necessary-2,sec:proof-necessary-3}. \Cref{thm:necessary-condition-alpha} directly implies the two necessary conditions for the existence of $n$-admissible entropies. The resulting restrictions on the exponents $\alpha$ are shown in \Cref{fig:parameter-triangle}.

\medskip

\begin{corollary}\label{cor:necessary-conditions}
    Let $\Scal_{\alpha,F}$ be an $n$-admissible entropy.
    \begin{thmenum}
        \item\thmitemlabel{it:necessary-condition-1} Then $n > \tfrac{9}{4}$.
        \item\thmitemlabel{it:necessary-condition-2} If $\tfrac{3}{2}<n< 3$ and $F$ is generic of order $m$, then
        \begin{equation}\label{eq:alpha-triangle}
            \frac{2mn}{3} \leq \alpha \leq \min\bigg\{2m + 3 -n, (2m-1)\bigl(n-\frac{3}{2}\bigr)\bigg\}.
        \end{equation}
        In particular, it holds
        \begin{equation*}
            n \geq n_m := \frac{9}{4} + \frac{9}{4(4m-3)}.
        \end{equation*}
    \end{thmenum}
\end{corollary}

\begin{proof}
    \iref{it:necessary-condition-1}: If $n\geq 3$, there is nothing to prove, and if $n\leq \tfrac{3}{2}$, then \Cref{admissible-entropy-3} gives $\alpha \leq 0$. Let therefore $\tfrac{3}{2}<n<3$. Combining \Cref{admissible-entropy-3} and \Cref{it:necessary-condition-alpha-2}, we obtain
    \begin{equation*}
         (2m-1) \frac{n}{3} < \alpha \leq (2m-1) \bigl(n-\frac{3}{2}\bigr),
    \end{equation*}
    which implies that $n>\tfrac{9}{4}$.

    \noindent\iref{it:necessary-condition-2}: Combining \Cref{it:necessary-condition-alpha-1} and \Cref{admissible-entropy-3} with \Cref{it:necessary-condition-alpha-3} implies \Cref{eq:alpha-triangle}. In particular, we obtain
    \begin{equation*}
        \frac{2mn}{3} \leq \alpha \leq  (2m-1) \bigl(n-\frac{3}{2}\bigr),
    \end{equation*}
    which implies $n \geq \tfrac{9}{4} + \tfrac{9}{4(4m-3)}$.
\end{proof}

The proof of \Cref{thm:necessary-condition-alpha} relies on determining the entropy production on explicit solutions to the thin-film equation \Cref{eq:thin-film-equation}. Before we give the technical rigorous arguments below, we first describe the heuristics.

Let $\Scal = \Scal_{\alpha, F}$. We will write
\begin{equation*}
    \Scal[h] = \int_{\Tbb} \Psi[h] \dd x, \qquad \Psi[h] = h^{\alpha}F(\xi).
\end{equation*}
More precisely, it is
\begin{equation*}
    \Psi[h] = \Psi(h,\partial_xh, \ldots,\partial_x^mh), \qquad \Psi(u_0,\ldots,u_m) = u_0^{\alpha} F\bigl(\tfrac{u_1}{u_0},\ldots,\tfrac{u_m}{u_0}\bigr).
\end{equation*}
We denote $\Psi_j = \tfrac{\partial \Psi}{\partial u_j}$. Then the variational derivative $D\Scal[h]$ of $\Scal$ at $h$ is given by
\begin{equation}\label{eq:variational-derivative}
    \int_{\Tbb} D\Scal[h]\phi \dd x = \frac{d}{d\eps}\Scal[h+\eps \phi]\bigg|_{\eps = 0} = \int_{\Tbb} \sum_{j=0}^m \Psi_j[h]\partial_x^j \phi \dd x
\end{equation}
for all smooth and periodic functions $\phi$. Along a solution $h=h(t)$ of \Cref{eq:thin-film-equation} with initial condition $h_0$ it holds
\begin{equation*}
    -\frac{d}{dt} \Scal[h(t)] = \int_{\Tbb} D\Scal[h]\partial_x\bigl(h^n\partial_x^3 h\bigr) \dd x =: \Pcal[h(t)],
\end{equation*}
where we call $\Pcal$ the entropy production. Since this holds at $t=0$ and we may use every smooth positive periodic function as the initial condition, \Cref{admissible-entropy-1} is equivalent to
\begin{equation*}
    \Pcal[u] \geq 0 \quad \text{for all smooth, positive and periodic functions }u.
\end{equation*}

We now argue formally. The proofs below will make the technicalities rigorous. Let $U$ be the profile of a travelling wave $h(t,x) = U(x+ct)$ with speed $c \in \R$. Note that $c=0$ corresponds to steady states of \Cref{eq:thin-film-equation}. Since the entropy is invariant under translations, we obtain
\begin{equation*}
    \int_{\Tbb} D\Scal[u] \partial_xu \dd x = 0
\end{equation*}
for every smooth positive periodic function $u$. We thus obtain for the travelling wave $h(t,x) = U(x+ct)$ that
\begin{equation*}
    \Pcal[U] = \int_{\Tbb} D\Scal[U]\bigl((U^nU''')' + cU'\bigr) \dd x = 0.
\end{equation*}
Since $\Pcal\geq 0$, the travelling wave is a minimiser and hence a critical point of the entropy production. By translation invariance, we may write $\Pcal[u] = \int_{\Tbb} D\Scal[u]\bigl((u^nu''')' + cu'\bigr) \dd x$ for every u. This implies that
\begin{equation*}
    0 = \frac{d}{d\eps} \Pcal[U+\eps\phi]\bigg|_{\eps = 0} = \int_{\Tbb} D\Scal[U]\bigl( U^n \phi''' + nU^{n-1} U''' \phi + c\phi \bigr)' \dd x.
\end{equation*}
With $\zeta = U^n(D\Scal[U])'$, we obtain by integration by parts that
\begin{equation*}
    \int_{\Tbb} \bigl(\zeta''' -(nU^{n-1}U''' +c)U^{-n}\zeta\bigr) \phi \dd x = 0 \quad \text{for all smooth and periodic functions }\phi.
\end{equation*}
So, we arrive at the ODE
\begin{equation}\label{eq:zeta-ODE}
    \zeta''' = (nU^{n-1}U''' +c)U^{-n}\zeta.
\end{equation}
For explicit profiles $U$, we can try solving for $\zeta$. In the particular cases below, this then implies that $D\Scal[U]$ must be a constant or zero, which is incompatible with \Cref{admissible-entropy-2}: differentiating $\Scal[\lambda u] = \lambda^{\alpha}\Scal[u]$ with respect to $\lambda$ and evaluating at $\lambda = 1$ gives
\begin{equation*}
    \alpha \Scal[u] = \int_{\Tbb} D\Scal[u]u\dd x.
\end{equation*}
If $D\Scal[U] = 0$, then $\Scal[U] = 0$, which may only happen for constant profiles.

We now explain which choices of $U$ imply which results. We will for the moment ignore that we need to require that $U$ is strictly positive and periodic. This is one of the main technical parts of the proofs below.

\paragraph{Parabolic profiles} The profile $U(x) = 1-x^2$ for $x\in (-1,1)$ and $U\equiv 0$ otherwise is a steady state. Then \Cref{eq:zeta-ODE} is given by
\begin{equation*}
    \zeta''' = 0,
\end{equation*}
from which we will deduce that $D\Scal[U]$ is constant. We will use this to prove \Cref{it:necessary-condition-alpha-1}.

\begin{figure}[H]
    \centering
    \begin{subfigure}{0.45\textwidth}
        \centering
        \includegraphics[width=\linewidth]{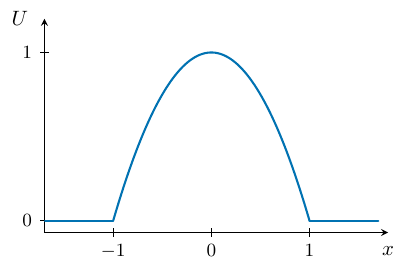}
        \caption{Parabolic steady state $U(x) = 1-x^2$, $x\in (-1,1)$.}
        \label{fig:heuristic-cap}
    \end{subfigure}
    \hfill
    \begin{subfigure}{0.45\textwidth}
        \centering
        \includegraphics[width=\linewidth]{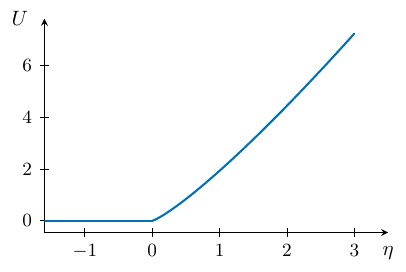}
        \caption{Travelling-wave profile $U(\eta) = A\eta_+^r$.}
        \label{fig:heuristic-travelling}
    \end{subfigure}
    \caption{The profiles of the heuristics.}
    \label{fig:heuristic-profiles}
\end{figure}

\paragraph{Travelling-wave profiles} Let $U(\eta) = A\eta^r$ for $\eta = x+t >0$, $r=\tfrac{3}{n}$, $A^{-n} = r(r-1)(2-r)$, and $U\equiv 0$ for $\eta <0$ a travelling wave advancing into the dry region, cf.~\cite{gnann2025-10JournalofFunctionalAnalysis}. Then \Cref{eq:zeta-ODE} reads
\begin{equation}\label{eq:asymptotic-ODE-travelling-wave}
    \eta^3\zeta''' + (3-r)(r-1)(2-r)\zeta = 0,
\end{equation}
whose solutions are linear combinations of $\eta^{3-r}$ and $\eta^{\lambda_{\pm}}$ with $\lambda_{\pm} = \tfrac{1}{2}\bigl(r \pm \sqrt{4-3(2-r)^2}\bigr)$ (and of $\eta^{3-r}\log \eta$ if $\lambda_+ = 3-r$). In particular, we have $1-r < \lambda_- < 0 < \min\{\lambda_+,3-r\}$. On the other hand, by homogeneity of the entropy, we have $U^{\alpha}F(\xi[U]) \sim \eta^{\nu}$ for $\nu = r\alpha - 2m$, $D\Scal[U] \sim \eta^{\nu-r}$ and $\zeta \sim \eta^{\nu+2-r}$. If $\nu \leq -1$, then none of these exponents match and $\zeta \equiv 0$ and hence $D\Scal[U] = 0$, which contradicts \Cref{admissible-entropy-2}. Therefore $\nu > -1$ which is \Cref{it:necessary-condition-alpha-2}. The two profiles are shown in \Cref{fig:heuristic-profiles}.

\paragraph{A perturbation of the flat film} Consider $U = 1 + v$ with a small solution to $v'''=-v$ and $c=1$. This is a travelling-wave perturbation of the flat film. At $U=1$, \Cref{eq:zeta-ODE} is given by
\begin{equation*}
    \zeta''' = \zeta.
\end{equation*}
If $F$ is generic, we have $\Scal[1+v] = \beta \int_{\Tbb} (\partial_x^mv)^2 \dd x$ to leading order, which implies that $D\Scal[U] = 2\beta(-1)^m\partial_x^{2m}v$ and $\zeta = 2\beta(-1)^m\partial_x^{2m+1}v$ to leading order. But then $\zeta''' = -\zeta$, which is a contradiction. We can then prove \Cref{it:necessary-condition-alpha-3} once we show under which conditions on $m$, $n$, and $\alpha$ such a travelling wave can be suitably approximated.

\subsection{Approximation results for profiles}

We want to make these formal arguments rigorous. Therefore, we prove that \Cref{eq:zeta-ODE} still holds for  a travelling-wave profile $U$ which is neither positive nor periodic, provided the profile can be approximated by positive periodic functions whose entropy production tends to zero. We allow the travelling wave to live on $\R$ and allow the approximations to live on periodic domains of arbitrary length which does not restrict us since the entropy problem is scaling invariant.

We collect the scaling properties of the profiles.

\begin{lemma}\label{lem:homogeneity}
    Let $u$ be a smooth positive function on an open interval.
    \begin{thmenum}
        \item\thmitemlabel{it:homogeneity-1} It holds
        \begin{equation}\label{eq:Psi-identities}
        \begin{split}
            \sum_{j=0}^m\Psi_j[u] \partial_x^{j+1}u & = (\Psi[u])', \qquad \sum_{j=0}^m\Psi_j[u]  \partial_x^{j}u = \alpha\Psi[u], \\
            \sum_{j=0}^m \Psi_j[u]  \partial_x^{j}(xu') &= x(\Psi[u])' + 2m\Psi[u].
        \end{split}
        \end{equation}
        \item\thmitemlabel{it:homogeneity-2} If $u(x) = a v(\tfrac{x}{R})$ with $a,R>0$, then, for $j=0,\ldots,m$,
        \begin{equation}\label{eq:Psi-scaling}
        \begin{split}
            \Psi[u](Ry) &= a^{\alpha}R^{-2m} \Psi[v](y), \\
            \Psi_j[u](Ry) &= a^{\alpha-1}R^{j-2m} \Psi_j[v](y), \\
            D\Scal[u](R \cdot) &= a^{\alpha-1}R^{-2m} D\Scal[v],\\
            \bigl(\partial_x^{j+1}(u^nu''')\bigr)(Ry) &= a^{n+1}R^{-4-j} \partial_y^{j+1}(v^nv''')(y).
        \end{split}
        \end{equation}
        In particular, if $v$ is periodic, then
        \begin{equation*}
            \Scal[u] = a^{\alpha}R^{1-2m}\Scal[v], \quad \Jcal[u] = a^{\alpha}R^{1-2m}\Jcal[v], \quad \text{and} \quad \Pcal[u] = a^{\alpha+n}R^{-2m-3}\Pcal[v].
        \end{equation*}
    \end{thmenum}
\end{lemma}

\begin{proof}
    \iref{it:homogeneity-1}: The first identity follows immediately from the chain rule
    \begin{equation*}
        (\Psi[u])' = \sum_{j=0}^m \frac{\partial\Psi}{\partial u_j}\bigl(u,u',\ldots,\partial_x^mu\bigr) \bigl(\partial_x^ju\bigr)' = \sum_{j=0}^m\Psi_j[u]\partial_x^{j+1}u.
    \end{equation*}
    For the second and third identity, note that, since $F$ is homogeneous with weight $2m$, we obtain for $\lambda >0$
    \begin{equation}\label{eq:two-homogeneities}
    \begin{split}
        \Psi(\lambda u_0,\lambda u_1,\ldots,\lambda u_m) & = \lambda^{\alpha} \Psi(u_0,\ldots,u_m), \\
        \Psi(u_0,\lambda u_1,\ldots,\lambda^mu_m) &= \lambda^{2m} \Psi(u_0,\ldots,u_m).
    \end{split}
    \end{equation}
    We differentiate both identities with respect to $\lambda$ at $\lambda=1$ and obtain
    \begin{equation*}
        \sum_{j=0}^m u_j\Psi_j = \alpha\Psi \qquad\text{and}\qquad \sum_{j=1}^m j u_j\Psi_j = 2m\Psi.
    \end{equation*}
    Inserting $u_j = \partial_x^ju$ into the first one gives the second identity. For the third identity, we use $\partial_x^j(xu') = x \partial_x^{j+1}u + j\partial_x^ju$. This gives
    \begin{equation*}
        \sum_{j=0}^m\Psi_j[u] \partial_x^j(xu') = x\sum_{j=0}^m\Psi_j[u] \partial_x^{j+1}u + \sum_{j=1}^m j \Psi_j[u] \partial_x^ju = x(\Psi[u])' + 2m\Psi[u].
    \end{equation*}

    \noindent\iref{it:homogeneity-2}: Let $u(x) = a v(\tfrac{x}{R})$ with $a,R>0$. Since $(\partial_x^ju)(Ry) = aR^{-j}\partial_y^jv(y)$, we have to evaluate $\Psi$ and $\Psi_j$ at the point $(av_0,aR^{-1}v_1,\ldots,aR^{-m}v_m)$. Combining the two identities in \Cref{eq:two-homogeneities}, with $\lambda=a$ and $\lambda=R^{-1}$, yields
    \begin{equation*}
        \Psi(av_0,aR^{-1}v_1,\ldots,aR^{-m}v_m) = a^{\alpha}R^{-2m} \Psi(v_0,\ldots,v_m).
    \end{equation*}
    This gives the first identity. Differentiating with respect to $v_j$ gives
    \begin{equation*}
        aR^{-j} \Psi_j(av_0,aR^{-1}v_1,\ldots,aR^{-m}v_m) = a^{\alpha}R^{-2m} \Psi_j(v_0,\ldots,v_m),
    \end{equation*}
    which is the second identity. For the third identity, take the test functions $\phi$ and $\tilde\phi := \phi(R \cdot)$. Then we need to prove
    \begin{equation*}
        \int D\Scal[u] \phi\dd x = a^{\alpha-1}R^{1-2m}\int D\Scal[v] \tilde\phi\dd y.
    \end{equation*}
    To prove this, we substitute $x=Ry$ in \Cref{eq:variational-derivative} and use $(\partial_x^j\phi)(Ry) = R^{-j}\partial_y^j\tilde\phi(y)$ together with the second identity. This gives
    \begin{align*}
        \int \sum_{j=0}^m\Psi_j[u](x) \partial_x^j\phi(x)\dd x &= R\int\sum_{j=0}^m a^{\alpha-1}R^{j-2m} \Psi_j[v](y) R^{-j}\partial_y^j\tilde\phi(y)\dd y \\
        &= a^{\alpha-1}R^{1-2m}\int\sum_{j=0}^m\Psi_j[v] \partial_y^j\tilde\phi\dd y.
    \end{align*}
    For the last identity, we note that the function $u^nu'''$ at the point $Ry$ equals $a^{n+1}R^{-3} v^nv'''$ at the point $y$, and every further derivative contributes a factor $R^{-1}$.

    Finally, if $v$ has period $\ell$, then $u$ has period $R\ell$. Substituting $x=Ry$ and using the scaling identities, we obtain
    \begin{align*}
        \Scal[u] &= \int_0^{R\ell}\Psi[u]\dd x = R\int_0^{\ell}a^{\alpha}R^{-2m} \Psi[v]\dd y = a^{\alpha}R^{1-2m} \Scal[v], \\
        \Jcal[u] &= \int_0^{R\ell}u^{\alpha-2m}(u')^{2m}\dd x = R\int_0^{\ell}a^{\alpha-2m}v^{\alpha-2m} a^{2m}R^{-2m}(v')^{2m}\dd y = a^{\alpha}R^{1-2m} \Jcal[v], \\
        \Pcal[u] &= \int_0^{R\ell}\sum_{j=0}^m\Psi_j[u] \partial_x^{j+1}(u^nu''')\dd x = R\int_0^{\ell}\sum_{j=0}^m a^{\alpha-1}R^{j-2m} \Psi_j[v]\;a^{n+1}R^{-4-j} \partial_y^{j+1}(v^nv''')\dd y \\
        &= a^{\alpha+n}R^{-2m-3} \Pcal[v].
    \end{align*}
    This concludes the proof.
\end{proof}

We need to work with arbitrary periodic domains. We briefly prove now that \Cref{def:admisible-entropy} is scaling invariant and that $F$ may, without loss of generality, be reflection symmetric.

\begin{lemma}\label{lem:normalisation}
    Assume that \Cref{admissible-entropy-1,admissible-entropy-2} hold on $\Tbb$.
    \begin{thmenum}
        \item\thmitemlabel{it:normalisation-1} For every $\ell>0$ and every smooth positive $\ell$-periodic function $u$, it holds $\Pcal[u]\geq0$ and $\Scal[u]\geq\kappa\Jcal[u]$.
        \item\thmitemlabel{it:normalisation-2} Let $\iota(\xi) := (-\xi_1,\xi_2,\ldots,(-1)^m\xi_m)$. Then $\Scal_{\alpha,\tilde F}$ with $\tilde F := \tfrac12(F+F\circ\iota)$ satisfies \Cref{admissible-entropy-1,admissible-entropy-2} with the same $\kappa$. If $F$ is generic, then so is $\tilde F$, with the same $\beta$.
    \end{thmenum}
\end{lemma}

\begin{proof}
    \iref{it:normalisation-1}: This follows immediately since $\Scal$ and $\Jcal$ have the same scaling properties.

    \noindent\iref{it:normalisation-2}: Note that \Cref{eq:thin-film-equation} is invariant under reflections $\check{u}(x) = u(-x)$. Furthermore,
    \begin{equation*}
        \Scal_{\alpha,F}[\check{u}] = \int_{\Tbb} u(-x)^{\alpha} (F\circ \iota)(\xi[u](-x)) \dd x = \Scal_{\alpha,F\circ \iota}[u] \quad \text{and} \quad \Jcal[\check{u}] = \Jcal[u].
    \end{equation*}
    So, for any solution $h(t)$ of \Cref{eq:thin-film-equation}, also $\check{h}(t)$ solves \Cref{eq:thin-film-equation} and we have $\Scal_{\alpha,F\circ\iota}[h(t)] = \Scal_{\alpha,F}[\check{h}(t)]$ and $\Jcal[\check{h}(t)] = \Jcal[h(t)]$. In particular, if $\Scal_{\alpha,F}$ satisfies \Cref{admissible-entropy-1,admissible-entropy-2}, then so does $\Scal_{\alpha,\tilde{F}}$ and $\tilde{F}$ is homogeneous with weight $2m$.
\end{proof}
By \Cref{lem:normalisation}, we may and will assume from now on that $F=F\circ \iota$.

We now state and prove the main workhorse for the constructions which allows us to work with \Cref{eq:zeta-ODE} for travelling-wave profiles which can be approximated by profiles whose entropy production tends to zero.

\begin{proposition}\label{prop:approximation}
    Let $I\subset \R$ be an open interval, $c\in \R$ and let $U\in C^{\infty}(I)$ be a positive solution to the travelling-wave ODE
    \begin{equation*}
        \bigl(U^nU'''\bigr)' + cU' = 0.
    \end{equation*}
    Suppose that there are smooth positive periodic functions $u_k$ and compact intervals $I_k\subset I$ exhausting $I$ such that $u_k = U$ on $I_k$, the period of $u_k$ is larger than $|I_k|$, and $\lim_{k\to \infty}\Pcal[u_k] = 0$. Then
    \begin{equation*}
        \int_I D\Scal[U]\bigl(U^n\phi''' + (nU^{n-1}U''' + c)\phi\bigr)' \dd x = 0 \quad \text{for all } \phi \in C^{\infty}_c(I).
    \end{equation*}
    In particular, $\zeta := U^n(D\Scal[U])'$ is a smooth function on $I$ and satisfies
    \begin{equation*}
        \zeta''' = \bigl(nU^{n-1}U''' + c\bigr)U^{-n}\zeta.
    \end{equation*}
\end{proposition}

\begin{proof}
    Let $\phi \in C^{\infty}_c(I)$ and $J$ a compact interval such that $\supp \phi \subset J \subset I$. Let $\eps_0 >0$ such that $U+\eps \phi > \tfrac{1}{2} \min_{x\in J} U(x) > 0$ for all $|\eps|\leq \eps_0$. Finally, let $k$ be so large that $J\subset I_k$ and extend $\phi$ periodically to the period of $u_k$. Then $u_k+\eps\phi$ is smooth positive and periodic. Since $u_k = U$ on $J$, we have
    \begin{equation*}
        \Pcal[u_k + \eps\phi] - \Pcal[u_k] = \int_J \sum_{j=0}^{m}\bigl(\Psi_j[U + \eps\phi] \partial_x^{j+1}\bigl((U+\eps\phi)^n(U''' + \eps \phi''')\bigr) - \Psi_j[U]\partial_x^{j+1}(U^nU''') \bigr) \dd x.
    \end{equation*}
    Since $\Pcal[u_k+\eps\phi] \geq 0$, we have $\Pcal[u_k + \eps\phi] - \Pcal[u_k] \geq -\Pcal[u_k] \to 0$ as $k\to \infty$, which implies that for all $|\eps|\leq \eps_0$, it holds
    \begin{equation*}
        \int_J \sum_{j=0}^{m}\bigl(\Psi_j[U + \eps\phi] \partial_x^{j+1}\bigl((U+\eps\phi)^n(U''' + \eps \phi''')\bigr) - \Psi_j[U]\partial_x^{j+1}(U^nU''') \bigr) \dd x \geq 0
    \end{equation*}
    and it is zero for $\eps = 0$. In order to take the derivative in $\eps$, we expand the left-hand side to first order in $\eps$. Then
    \begin{equation*}
        (U+\eps\phi)^n(U''' + \eps \phi''') = U^nU''' + \eps(U^n\phi''' + nU^{n-1}U''' \phi) + \Ocal(\eps^2),
    \end{equation*}
    and since $\partial_x^{j+1}(U^nU''') = -c\partial_x^{j+1}U$, we get
    \begin{equation*}
        \partial_x^{j+1}\bigl((U+\eps\phi)^n(U''' + \eps \phi''')\bigr) = - c\partial_x^{j+1}(U+\eps \phi) + \eps \partial_x^{j+1}w + \Ocal(\eps^2),
    \end{equation*}
    where $w=U^n\phi''' + (nU^{n-1}U''' +c)\phi$. By \Cref{lem:homogeneity}, we then get
    \begin{equation*}
        \sum_{j=0}^{m}\Psi_j[U + \eps\phi] \partial_x^{j+1}\bigl((U+\eps\phi)^n(U''' + \eps \phi''')\bigr) = -c\bigl(\Psi[U+\eps \phi]\bigr)' + \eps  \sum_{j=0}^{m}\Psi_j[U + \eps\phi] \partial_x^{j+1}w + \Ocal(\eps^2).
    \end{equation*}
    This implies that
    \begin{equation*}
    \begin{split}
        & \int_J \sum_{j=0}^{m}\bigl(\Psi_j[U + \eps\phi] \partial_x^{j+1}\bigl((U+\eps\phi)^n(U''' + \eps \phi''')\bigr) - \Psi_j[U]\partial_x^{j+1}(U^nU''') \bigr) \dd x \\
        & = \int_J - c(\Psi[U+\eps \phi])' + c (\Psi[U])' + \eps \sum_{j=0}^{m}\Psi_j[U + \eps\phi] \partial_x^{j+1}w \dd x + \Ocal(\eps^2) \\
        & = \eps \int_J \sum_{j=0}^{m}\Psi_j[U + \eps\phi] \partial_x^{j+1}w \dd x + \Ocal(\eps^2),
    \end{split}
    \end{equation*}
    since the integral over $-c(\Psi[U+\eps \phi])' + c (\Psi[U])'$ vanishes as the function has vanishing boundary data. We divide by $\eps$ and let $\eps \to 0$. Since $\Psi_j[U + \eps\phi] \to \Psi_j[U]$ uniformly on $J$, we obtain
    \begin{equation*}
        \int_I D\Scal[U]\bigl(U^n\phi''' + (nU^{n-1}U''' + c)\phi\bigr)' \dd x = \int_J \sum_{j=0}^{m}\Psi_j[U] \partial_x^{j+1}w \dd x = 0.
    \end{equation*}
    Finally, the distribution $\zeta = (D\Scal[U])' U^n$ satisfies
    \begin{equation*}
        \int_I \zeta \bigl(\phi''' + (nU^{n-1}U''' +c)U^{-n}\phi\bigr) \dd x = 0 \quad \text{for all } \phi \in C^{\infty}_c(I),
    \end{equation*}
    which is \Cref{eq:zeta-ODE} in the sense of distributions. Since the equation gains three derivatives, by bootstrapping $\zeta$ is smooth.
\end{proof}

\subsection{Proof of \Cref{it:necessary-condition-alpha-1}}\label{sec:proof-necessary-1}

Consider the parabolic profile $q(x) = 1-x^2$ on $I=(-1,1)$. Then $q$ is a steady state of \Cref{eq:thin-film-equation} in $I$.

\begin{proof}[Proof of \Cref{it:necessary-condition-alpha-1}]
    Let $n \leq 3$. We argue by contradiction and assume $\alpha > 2m + 3 - n$. Since $n \leq 3$, this implies $\alpha > 2m$.

    \noindent\textbf{Step 1:} We construct the approximation. Let $0 < \eps < \tfrac{1}{4}$ and take $\chi \in C^{\infty}(\R)$ a cut-off function with $0\leq \chi \leq 1$, $\chi \equiv 0$ on $(-\infty,1]$ and $\chi \equiv 1$ on $[2,\infty)$ and set $\chi_{\eps}(x) = \chi\bigl(\frac{1-|x|}{\eps}\bigr)$. We may then define
    \begin{equation*}
        u_{\eps}(x) = \eps + \chi_{\eps}(x)(q(x) - \eps) \quad \text{for } x\in [-1,1] \quad \text{and} \quad u_{\eps} \equiv \eps \quad \text{for } x\in [1,2]
    \end{equation*}
    and extend $u_{\eps}$ to a $3$-periodic function, see \Cref{fig:parabolic-approx}. Then $u_{\eps}$ is smooth, positive and even and $u_{\eps} = q$ for $|x|\leq 1 - 2\eps$ and $u_{\eps} = \eps$ for $1-\eps \leq |x|\leq 1$ and on $[1,2]$.

    \begin{figure}[H]
        \centering
        \includegraphics[width=0.8\linewidth]{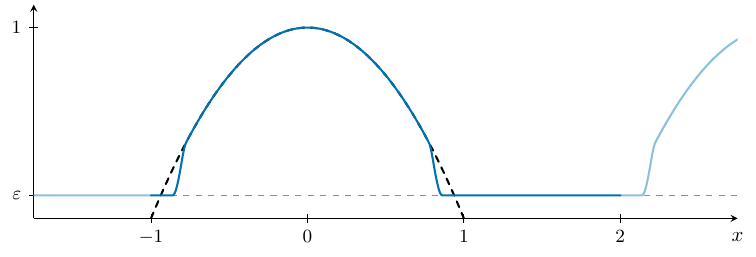}
        \caption{Plot of the function $u_{\eps}$.}
        \label{fig:parabolic-approx}
    \end{figure}

    The entire entropy production of $u_{\eps}$ is in the two strips $1-2\eps \leq |x|\leq 1-\eps$ and there we may write
    \begin{equation*}
        u_{\eps}(x) = \eps v_{\eps}\bigg(\frac{1-|x|}{\eps}\bigg) \quad\text{with}\quad  v_{\eps}(y) = 1+ \chi(y)(2y - \eps y^2 -1),
    \end{equation*}
    where $v_{\eps}$ is bounded in $C^k([1,2])$ for every $k$ uniformly in $\eps$, and $v_{\eps}(y) \geq 1$ for every $y\in[1,2]$. Then, \Cref{lem:homogeneity} implies in the two strips
    \begin{equation*}
    \begin{split}
        \Psi[u_{\eps}] & = \eps^{\alpha-2m} \Psi[v_{\eps}] = \Ocal(\eps^{\alpha-2m}),\qquad |\Psi_j[u_{\eps}]| = \eps^{\alpha-1+j-2m}|\Psi_j[v_{\eps}]| = \Ocal(\eps^{\alpha-1+j-2m}),\\ 
        |\partial_x^{j+1}\bigl(u_{\eps}^n u_{\eps}'''\bigr)| & = \eps^{n-3-j}|\partial_y^{j+1}(v_{\eps}^n v_{\eps}''')| = \Ocal(\eps^{n-3-j}),
    \end{split}
    \end{equation*}
    as $\eps \to 0$. Since $\bigl(u_{\eps}^nu_{\eps}'''\bigr)'= 0$ outside the strips, we have
    \begin{equation*}
        |\Pcal[u_{\eps}]| \leq \int_{1-2\eps \leq |x|\leq 1-\eps} \sum_{j=0}^m |\Psi_j[u_{\eps}]||\partial_x^{j+1}\bigl(u_{\eps}^nu_{\eps}'''\bigr)| \dd x = \Ocal(\eps^{\alpha + n - 2m -3}) \to 0
    \end{equation*}
    since $\alpha > 2m + 3 -n$ by assumption. Furthermore, since $\Psi$ vanishes on constants,
    \begin{equation*}
        \Scal[u_{\eps}] = \int_{|x|\leq 1-2\eps} \Psi[q] \dd x + \Ocal(\eps^{\alpha-2m+1}).
    \end{equation*}
    In the same way, since $q(x) = \eps w_{\eps}\bigl(\tfrac{1-|x|}{\eps}\bigr)$ with $w_{\eps}(y) = 2y-\eps y^2$, $y\in [1,2]$, \Cref{lem:homogeneity} implies $|\Psi[q](x)| \leq C(1-|x|)^{\alpha-2m}$.    Since $\alpha > 2m$, $\Psi[q]$ is integrable and we also get
    \begin{equation*}
        \int_{-1}^{1} \Psi[q] \dd x = \lim_{\eps \to 0} \Scal[u_{\eps}] \geq \kappa \int_{-1}^{1} q^{\alpha-2m}|q'|^{2m} \dd x > 0.
    \end{equation*}

    \noindent\textbf{Step 2:} We now show that $D\Scal[q]$ is constant. By step 1, \Cref{prop:approximation} applies with $U=q$, $c=0$, and $I=(-1,1)$. Since $q''' = 0$, we have $\zeta''' = 0$ for $\zeta = q^n(D\Scal[q])'$. Thus, $\zeta$ is a polynomial of degree at most two. Since $q$ is even, $D\Scal[q]$ is even by \Cref{lem:normalisation}. So $\zeta$ must be an odd function, so $\zeta(x) = 2c_1(n-1)x$, which implies after integration that
    \begin{equation*}
        D\Scal[q] = c_0 + c_1q^{1-n}.
    \end{equation*}
    To determine $c_1$, we compare both sides close to $x=1$, where $q^{1-n}$ is large. Since $q(1-\eps y) = \eps(2y-\eps y^2) = \eps w_{\eps}(y)$, we have for any $\phi \in C^{\infty}_c((1,2))$ with $\phi \geq 0$ and $\phi\neq 0$ by \Cref{lem:homogeneity}
    \begin{equation*}
        \int_1^2 D\Scal[q](1-\eps y) \phi(y) \dd y = \eps^{\alpha-2m-1} \int_{1}^{2} D\Scal[w_{\eps}] \phi \dd y = \eps^{\alpha-2m-1} \int_1^2 \sum_{j=0}^m \Psi_j[w_{\eps}] \partial_y^j \phi \dd y.
    \end{equation*}
    On the other hand, the left hand side equals
    \begin{equation*}
        \int_1^2 D\Scal[q](1-\eps y) \phi(y) \dd y = c_0 \int_1^2\phi \dd y + c_1 \eps^{1-n} \int_1^2 w_{\eps}^{1-n} \phi \dd y.
    \end{equation*}
    We now multiply both sides by $\eps^{n-1}$ and since $\Psi_j[w_{\eps}]$ are uniformly bounded, we obtain
    \begin{equation*}
        c_1 \int_1^2 w_{\eps}^{1-n} \phi \dd y = \Ocal(\eps^{\alpha+n-2m-2}) + \Ocal(\eps^{n-1}). 
    \end{equation*}
    Since both exponents are positive and $\int_1^2 w_{\eps}^{1-n} \phi \dd y \to \int_1^2 (2y)^{1-n}\phi \dd y \neq 0$, we get $c_1 = 0$.
    
    \noindent\textbf{Step 3:} We have found that $D\Scal[q] = c_0$. By the definition of $D\Scal[q]$ this implies
    \begin{equation*}
        c_0 \int_{-1}^{1} \phi \dd x = \int_{-1}^1 D\Scal[q]\phi \dd x = \int_{-1}^{1} \sum_{j=0}^{m} \Psi_j[q]\partial_x^j \phi \dd x \quad \text{for all }\phi \in C^{\infty}_c((-1,1)).
    \end{equation*}
    We would like to use $\phi = q$ and $\phi = xq'$, but since these are not compactly supported, we need to approximate them and let $\phi = \chi_{\eps}q$ and $\phi = \chi_{\eps} xq'$ first. By \Cref{lem:homogeneity}, we then obtain the identities
    \begin{equation*}
        c_0 \int_{-1}^{1} \chi_{\eps}q \dd x = \int_{-1}^{1} \sum_{j=0}^{m} \Psi_j[q]\partial_x^j(\chi_{\eps}q) \dd x = \alpha \int_{-1}^{1} \chi_{\eps} \Psi[q] \dd x + \int_{-1}^1 \sum_{j=1}^{m} \sum_{k=1}^{j} \binom{j}{k} \Psi_j[q] \partial_x^k\chi_{\eps} \partial_x^{j-k}q \dd x
    \end{equation*}
    and
    \begin{equation*}
        c_0 \int_{-1}^{1} \chi_{\eps} xq' \dd x = \int_{-1}^{1} \bigl((2m-1) \chi_{\eps} - x\chi_{\eps}'\bigr)\Psi[q] \dd x + \int_{-1}^1 \sum_{j=1}^{m} \sum_{k=1}^{j} \binom{j}{k} \Psi_j[q] \partial_x^k\chi_{\eps} \partial_x^{j-k}(xq') \dd x.
    \end{equation*}
    Since all derivatives of $\chi_{\eps}$ are supported in the strips $1-2\eps \leq |x|\leq 1-\eps$ of total length $2\eps$ and $\partial_x^k\chi_{\eps} = \Ocal(\eps^{-k})$, we obtain from $\Psi[q] = \Ocal(\eps^{\alpha-2m})$, $\Psi_j[q] = \Ocal(\eps^{\alpha-1+j-2m})$, $\partial_x^jq=\Ocal(\eps^{1-j})$ and $\partial_x^j(xq') = \Ocal(\eps^{-j})$ in the strips that all integrals containing derivatives of $\chi_{\eps}$ vanish for $\eps \to 0$. The remaining integrals converge since $\Psi[q]$ is integrable. In total, this gives
    \begin{equation*}
        c_0 \int_{-1}^{1} q\dd x = \alpha \int_{-1}^{1} \Psi[q] \dd x \quad \text{and} \quad c_0 \int_{-1}^{1} xq' \dd x = (2m-1)\int_{-1}^{1} \Psi[q] \dd x.
    \end{equation*}
    Since $\int_{-1}^{1} xq' \dd x = - \int_{-1}^{1} q \dd x$, we therefore obtain
    \begin{equation*}
        (\alpha + 2m - 1) \int_{-1}^{1} \Psi[q] \dd x = 0,
    \end{equation*}
    and since $\alpha + 2m - 1 \neq 0$, this implies $\int_{-1}^{1} \Psi[q] \dd x  = 0$, which contradicts Step 1.
\end{proof}

\subsection{Proof of \Cref{it:necessary-condition-alpha-2}}\label{sec:proof-necessary-2}

In the heuristics, we used the travelling-wave profile $U=A\eta_+^r$, $r=\tfrac{3}{n}$. However, we cannot apply \Cref{prop:approximation} directly, since a positive approximation produces too much entropy at the contact point $\eta = 0$. Instead, we look for a travelling wave $h(t,x) = H(\eta)$, $\eta = x+t$ that has the same behaviour at $\eta \to \infty$, but which is strictly positive as $\eta \to -\infty$. We construct such a travelling wave which solves the ODE
\begin{equation*}
\begin{split}
    (H^nH''')' + H' = 0 \quad \text{with}\quad H(0) = 2, \quad \lim_{\eta \to -\infty} H(\eta) = 1, \quad \lim_{\eta\to + \infty} H''(\eta) = 0
\end{split}
\end{equation*}
in \Cref{app:travelling-wave}. 
\begin{figure}[H]
    \centering
    \includegraphics[width=0.6\linewidth]{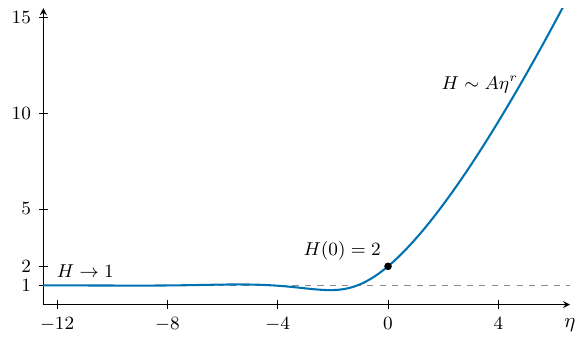}
    \caption{The travelling wave $H$ of \Cref{prop:existence-travelling-wave} for $n=\tfrac{5}{2}$. Note that $H$ is not monotone for $\eta <0$.}
    \label{fig:travelling-wave}
\end{figure}

\noindent In \Cref{prop:existence-travelling-wave}, we obtain that
\begin{equation*}
    H(\eta) \sim A\eta^r, \quad H'(\eta) \sim r A\eta^{r-1}, \quad \partial_{\eta}^jH(\eta) = \Ocal(\eta^{r-j}) \text{ for } j \geq 2, \quad \text{as } \eta \to+\infty,
\end{equation*}
where $r := \tfrac{3}{n}$ and $A^{-n} = r(r-1)(2-r)$. For $\eta \to -\infty$, we have for any $\gamma \in \bigl(0,\tfrac{1}{2}\bigr)$ and every $j\geq 0$
\begin{equation*}
    \partial_{\eta}^j(H-1)(\eta) = \Ocal(e^{\gamma\eta}).
\end{equation*}
Integrating the ODE once and using the limit at $-\infty$, we obtain $H^nH''' = 1-H$. The travelling wave $H$ is shown in \Cref{fig:travelling-wave}.

\begin{lemma}\label{lem:decay-bound-entropy-production}
    For any $\gamma \in \bigl(0,\tfrac{1}{2}\bigr)$ and for $\eta < 0$ it holds
    \begin{equation*}
        |\Psi[H](\eta)| + \sum_{j=0}^{m} |\Psi_j[H](\eta)| \leq C e^{\gamma \eta}.
    \end{equation*}
\end{lemma}

\begin{proof}
    By definition of $\Psi[u]$, it holds
    \begin{equation}\label{eq:Psi-j}
        \Psi_0[u] = u^{\alpha-1} \bigl(\alpha F(\xi) - \sum_{j=1}^{m} \xi_j \partial_jF(\xi) \bigr) \quad \text{and} \quad \Psi_j[u] = u^{\alpha-1} \partial_j F(\xi), \quad 1\leq j\leq m,
    \end{equation}
    where $\xi_j = \tfrac{\partial^j_x u}{u}$. Inserting $H$ and with $H\to 1$ as $\eta \to -\infty$, we get $\xi_j[H] = \tfrac{\partial_{\eta}^jH}{H} = \Ocal(e^{\gamma \eta})$  for $j=1,\ldots,m$. To obtain the decay, we use that $F(\lambda \xi_1,\ldots,\lambda^m \xi_m) = \lambda^{2m} F(\xi)$ implies by differentiation with respect to $\xi_j$ that $\partial_j F$ is homogeneous with weight $2m-j$. Using this with $\lambda = e^{\gamma\eta/m}$ and $\tilde{\xi} = (\xi_1/\lambda,\ldots,\xi_m/\lambda^m)$ implies
    \begin{equation*}
        F(\xi[H]) = \lambda^{2m}F(\tilde{\xi}), \quad \partial_jF(\xi[H]) = \lambda^{2m-j}\partial_j F(\tilde{\xi}), \quad \xi_j[H] \partial_j F(\xi[H]) = \lambda^{2m} \tilde{\xi}_j \partial_j F(\tilde{\xi}).
    \end{equation*}
    Since $\tilde{\xi}_j = \Ocal(e^{\gamma\eta(1-j/m)})$, $F(\tilde{\xi})$ and $\partial_j F(\tilde{\xi})$ are uniformly bounded for $\eta < 0$ and \Cref{eq:Psi-j} yields
    \begin{equation*}
    \begin{split}
        |\Psi[H]| + |\Psi_0[H]| & \leq C \lambda^{2m} = C e^{2\gamma \eta}, \\
        |\Psi_j[H]| & \leq C\lambda^{2m-j} \leq Ce^{\gamma \eta}
    \end{split}
    \end{equation*}
    for $1\leq j \leq m$. This proves the claim.
\end{proof}

\begin{lemma}\label{lem:approximation-travelling-wave}
    Let $r\alpha < 2m$ and $\gamma \in \bigl(0,\tfrac{1}{2}\bigr)$. For all sufficiently large $R$, there is a smooth positive $8R$-periodic function $u_R$ which is even about $\eta =2R$ and satisfies $u_R = H$ on $[-R,R]$. Finally, it holds
    \begin{equation*}
        \lim_{R\to \infty}\Pcal[u_R] = 0
    \end{equation*}
    and
    \begin{equation*}
        \Big|\Scal[u_R] - 2 \int_{-R}^R \Psi[H] \dd \eta \Big| \leq C R^{r\alpha - 2m + 1} + CRe^{-\gamma R} \quad \text{and}\quad \Jcal[u_R] \geq 2 \int_{-R}^{R} H^{\alpha-2m}|H'|^{2m} \dd \eta.
    \end{equation*}
\end{lemma}

\begin{figure}[H]
    \centering
    \includegraphics[width=0.9\linewidth]{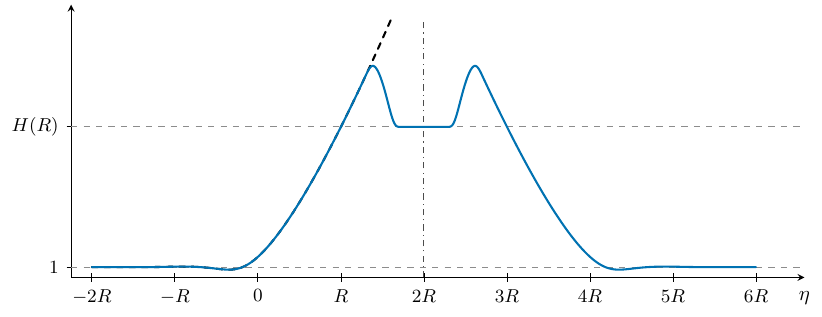}
    \caption{The approximation $u_R$ over one period.}
    \label{fig:approx-trav-wave}
\end{figure}

\begin{proof}
    \textbf{Step 1:} Let $\chi \in C^{\infty}(\R)$ with $0\leq \chi \leq 1$, $\chi \equiv 1$ on $(-\infty,\tfrac{5}{4}]$, and $\chi \equiv 0$ on $(\tfrac{7}{4}, \infty)$. Let $R >0$ sufficiently large. We define
    \begin{equation}\label{eq:def-uR}
        u_R(\eta) := \begin{cases}
            H(R) + \chi\bigl(\tfrac{\eta}{R}\bigr)\bigl(H(\eta)-H(R)\bigr), & 0 \leq \eta \leq 2R, \\
            1 + \chi\bigl(-\tfrac{\eta}{R}\bigr)\bigl(H(\eta)-1\bigr), & -2R \leq \eta \leq 0,
        \end{cases}
    \end{equation}
    see \Cref{fig:approx-trav-wave}. Then $u_R \equiv H$ on $[-\tfrac{5}{4}R,\tfrac{5}{4}R]$, $u_R\equiv H(R)$ on $[\tfrac{7}{4}R,2R]$, and $u_R \equiv 1$ on $[-2R,-\tfrac{7}{4}R]$. We reflect $u_R$ evenly to the interval $[2R,6R]$ and then extend periodically with period $8R$. Then $u_R$ is smooth and periodic, and since $H$ is strictly positive, so is $u_R$.

    We first estimate $u_R$ in $[R,2R]$: for this, we write
    \begin{equation*}
        u_R(\eta) = R^r v_R\bigl(\tfrac{\eta}{R}\bigr), \quad \text{with}\quad v_R(y) = R^{-r}H(R) +\chi(y)\bigl(R^{-r}H(Ry) - R^{-r}H(R)\bigr), \quad y \in [1,2].
    \end{equation*}
    In particular, for any $j\geq 0$, we have
    \begin{equation*}
        |\partial_{y}^j\bigl(R^{-r}H(Ry)\bigr)| = R^{j-r} |(\partial_{\eta}^jH)(Ry)| \leq C R^{j-r}(Ry)^{r-j} \leq C,
    \end{equation*}
    so that $v_R$ is bounded in $C^k([1,2])$ for every $k$ and uniformly in $R$. Moreover, $v_R > C_0^{-1} > 0$ for some $C_0>0$ by the asymptotic behaviour of $H$. Hence, $\Psi[v_R]$, $\Psi_j[v_R]$ and $\partial_y^{j+1}(v_R^nv_R''')$ are all uniformly bounded in $R$. By \Cref{lem:homogeneity}, we thus obtain on $[R,2R]$
    \begin{equation*}
        \Psi[u_R] = \Ocal(R^{r\alpha-2m}), \quad \Psi_j[u_R] = \Ocal(R^{r(\alpha-1) - 2m + j}), \quad \partial_{\eta}^{j+1} \bigl(u_R^nu_R'''\bigr) = \Ocal(R^{r-1-j}).
    \end{equation*}

    Next, we estimate $u_R$ in $[-2R,-R]$. There, $u_R -1 = \chi\bigl( - \tfrac{\eta}{R} \bigr) (H-1)$. Since the derivatives of $\chi\bigl( - \tfrac{\eta}{R} \bigr)$ are bounded, we obtain that $|\partial_{\eta}^{j}(u_R^nu_R''')| \leq C e{-\gamma R}$ for all $0 \leq j \leq m+1$ since $u_R> c_0 > 0$. The same argument as in \Cref{lem:decay-bound-entropy-production} then implies that uniformly on $[-2R,-R]$
    \begin{equation*}
        |\Psi[u_R]| + \sum_{j=0}^{m} |\Psi_j[u_R]\partial_{\eta}^{j+1}(u_R^nu_R''')| \leq C e^{-\gamma R}.
    \end{equation*}

    \noindent\textbf{Step 2:} We can now give an estimate for the entropy production of $u_R$. Since $u_R$ is even about $2R$, we have
    \begin{equation*}
    \begin{split}
        \Pcal[u_R] & = 2 \Big( \int_{-2R}^{-R} \sum_{j=0}^{m} \Psi_j[u_R]\partial_{\eta}^{j+1}(u_R^nu_R''') \dd \eta + \int_{-R}^{R} \sum_{j=0}^{m} \Psi_j[u_R]\partial_{\eta}^{j+1}(u_R^nu_R''') \dd \eta \\
        & \quad +  \int_{R}^{2R} \sum_{j=0}^{m} \Psi_j[u_R]\partial_{\eta}^{j+1}(u_R^nu_R''') \dd \eta  \Big) =: 2(P_1 + P_2 + P_3).
    \end{split}
    \end{equation*}
    By the bounds of step 1, we obtain
    \begin{equation*}
        |P_1| \leq CR e^{-\gamma R} \quad \text{and}\quad |P_3| \leq CR \sum_{j=0}^{m} R^{r(\alpha-1) - 2m +j} R^{r-1-j} = CR^{r\alpha -2m}.
    \end{equation*}
    On $[-R,R]$, it is $u_R = H$. Since $\partial_{\eta}^{j+1}(H^nH''') = - \partial_{\eta}^{j+1} H$, we get
    \begin{equation*}
        \sum_{j=0}^{m} \Psi_j[H]\partial_{\eta}^{j+1}(H^nH''') = - \sum_{j=0}^{m} \Psi_j[H]\partial_{\eta}^{j+1} H = -(\Psi[H])',
    \end{equation*}
    and hence
    \begin{equation*}
        |P_2| = \Big|\int_{-R}^{R}(\Psi[H])' \dd \eta\Big| \leq |\Psi[H](-R)| + |\Psi[H](R)| \leq CRe^{-\gamma R} + CR^{r\alpha-2m}.
    \end{equation*}
    Combining these and since $r\alpha < 2m$, we have $\Pcal[u_R] \to 0$ as $R\to \infty$.
    
    \noindent\textbf{Step 3:} Finally, we have
    \begin{equation*}
        \Big|\Scal[u_R] - 2 \int_{-R}^R \Psi[H] \dd \eta \Big| \leq 2\Big|\int_{-2R}^{-R} \Psi[u_R] \dd \eta + \int_{R}^{2R} \Psi[u_R] \dd \eta\Big| \leq CRe^{-\gamma R} + CR^{r\alpha-2m+1}.
    \end{equation*}
    Likewise,
    \begin{equation*}
    \begin{split}
        \Jcal[u_R] &= 2 \int_{-2R}^{-R} u_R^{\alpha-2m}|u_R'|^{2m} \dd \eta + 2 \int_{-R}^{R} H^{\alpha-2m}|H'|^{2m} \dd \eta + 2\int_{R}^{2R} u_R^{\alpha-2m}|u_R'|^{2m} \dd \eta \\
        &\geq 2 \int_{-R}^{R} H^{\alpha-2m}|H'|^{2m} \dd \eta.
    \end{split}
    \end{equation*}
    This concludes the proof.
\end{proof}

\begin{corollary}\label{cor:ODE-travelling-wave}
    Let $r\alpha < 2m$. Then $\zeta = H^n(D\Scal[H])'$ is a smooth function on $\R$ and
    \begin{equation}\label{eq:zeta-ODE-travelling-wave}
        \zeta''' = \bigl(n - (n-1) H\bigr) H^{-n-1} \zeta.
    \end{equation}
\end{corollary}

\begin{proof}
    We may apply \Cref{prop:approximation} with $I=\R$, $U=H$, $c=1$ and $u_k$ from \Cref{lem:approximation-travelling-wave} for $R=k$ and let $I_k = [-k,k]$ for $k$ sufficiently large. Since $H^nH''' = 1-H$, we obtain
    \begin{equation*}
        (nH^{n-1}H''' + 1)H^{-n} = \bigl(n-(n-1)H\bigr)H^{-n-1}.
    \end{equation*}
    Hence, $\zeta$ solves \Cref{eq:zeta-ODE-travelling-wave}.
\end{proof}

By the asymptotics of the travelling-wave profile, the coefficient in \Cref{eq:zeta-ODE-travelling-wave} satisfies
\begin{equation}\label{eq:limit-right-hand-side-zeta-ODE}
    \eta^3\bigl(n - (n-1) H\bigr) H^{-n-1} \longrightarrow -(n-1)A^{-n} = -(3-r)(r-1)(2-r) \quad \text{as } \eta \to \infty.
\end{equation}
We have already discussed that the ODE with this asymptotic coefficient forces $\zeta = 0$. To make this rigorous, we rescale $\zeta$ at the large scale $R$ and prove that the solutions of the rescaled equation converge to a solution of \Cref{eq:asymptotic-ODE-travelling-wave}.

\begin{lemma}\label{lem:DS-H-zero}
    Let $r\alpha \leq 2m-1$. Then $D\Scal[H] = 0$.
\end{lemma}

\begin{proof}
    By \Cref{cor:ODE-travelling-wave}, $\zeta = H^n(D\Scal[H])'$ is smooth and solves \Cref{eq:zeta-ODE-travelling-wave}. We define
    \begin{equation*}
        N(s) = |\zeta(s)| + s|\zeta'(s)| + s^2|\zeta''(s)|.
    \end{equation*}

    \noindent\textbf{Step 1:} For $R\geq 1$, let $v_R(y) = R^{-r}H(Ry)$, $y\in \bigl(\tfrac{1}{2},2\bigr)$. Then $v_R$ is bounded in $C^k\bigl(\bigl(\tfrac{1}{2},2\bigr)\bigr)$ and bounded below by a positive constant, both uniformly in $R$. We then obtain from \Cref{lem:homogeneity} that for every $y\in \bigl(\tfrac{1}{2},2\bigr)$
    \begin{equation*}
        D\Scal[H](Ry) = R^{r(\alpha-1) -2m} D\Scal[v_R](y) \quad \text{and} \quad \zeta(Ry) = R^{r(\alpha-1) - 2m +2} v_R^n(D\Scal[v_R])'(y).
    \end{equation*}
    In particular, for every $\phi \in C^{\infty}_c\bigl(\bigl(\tfrac{1}{2},2\bigr)\bigr)$, the integrals
    \begin{equation}\label{eq:unif-bounded-int-trav-wave}
    \begin{split}
        \int D\Scal[v_R] \phi \dd y & = \int \sum_{j=0}^{m} \Psi_j[v_R] \partial_y^j\phi \dd y, \\
        \int v_R^n(D\Scal[v_R])' \phi \dd y & = - \int \sum_{j=0}^{m} \Psi_j[v_R] \partial_y^{j+1} (v_R^n\phi) \dd y
    \end{split}
    \end{equation}
    are uniformly bounded in $R$.

    \noindent\textbf{Step 2:} We now rescale $\zeta$. Choose $R_k \to \infty$ with $N(R_k) > 0$ and let $Z_k(y) := \zeta(R_ky)/N(R_k)$. Then \Cref{eq:zeta-ODE-travelling-wave} rescales to
    \begin{equation*}
        Z_k''' = a_k Z_k, \quad a_k(y) := R_k^3\bigl(n-(n-1)H(R_ky)\bigr) H(R_ky)^{-n-1}, \quad \text{and} \quad |Z_k(1)| + |Z_k'(1)| + |Z_k''(1)| = 1.
    \end{equation*}
    By \Cref{eq:limit-right-hand-side-zeta-ODE}, it holds $a_k(y) \to -(3-r)(r-1)(2-r)y^{-3}$ uniformly on compact subsets of $(0,\infty)$. Then, after passing to a subsequence, $Z_k$ converges in $C^2$ on compact subsets of $(0,\infty)$ to a solution $Z$ to \Cref{eq:asymptotic-ODE-travelling-wave} with $|Z(1)| + |Z'(1)| + |Z''(1)| = 1$.

    \noindent\textbf{Step 3:} We now prove $\zeta = 0$ via contradiction. Suppose that $\zeta \neq 0$. Then $N(s) >0$ for all $s\geq 1$ since solutions to \Cref{eq:zeta-ODE-travelling-wave} are unique. Recall that \Cref{eq:asymptotic-ODE-travelling-wave} has a basis of solutions of the form $\eta^{3-r}$ and $\eta^{\lambda_{\pm}}$ (or $\eta^{3-r}$, $\eta^{3-r}\log \eta$ and $\eta^{\lambda_-}$). This explains why we now distinguish the following two cases: first, if $s^{r-1}N(s)$ is unbounded, we choose $R_k\to \infty$ such that $R_k^{r-1} N(R_k) \to \infty$. Then
    \begin{equation*}
        Z_k = \frac{R_k^{r\alpha - 2m +1}}{R_k^{r-1}N(R_k)} v_{R_k}^n(D\Scal[v_{R_k}])',
    \end{equation*}
    and $\tfrac{R_k^{r\alpha - 2m +1}}{R_k^{r-1}N(R_k)} \to 0$ as $k\to \infty$ since $r\alpha -2m+1 \leq 0$ by assumption. Then \Cref{eq:unif-bounded-int-trav-wave} implies that
    \begin{equation*}
        \int Z_k \phi \dd y \longrightarrow 0 \quad \text{for every }\phi \in C^{\infty}_c\bigl(\bigl(\tfrac{1}{2},2\bigr)\bigr).
    \end{equation*}
    This implies $Z=0$ on $\bigl(\tfrac{1}{2},2\bigr)$ and thus $Z\equiv 0$, which is a contradiction.

    If, on the other hand, $s^{r-1}N(s)$ is bounded, then
    \begin{equation*}
        M(R) := \sup_{s\geq R} s^{r-1}N(s)
    \end{equation*}
    is positive, non-increasing and bounded. Then we choose $R_k \geq k$ with $R_k^{r-1}N(R_k) \geq \tfrac{1}{2}M(k) \geq \tfrac{1}{2}M(R_k)$. By the definition of $Z_k$ this implies, for $y\geq 1$,
    \begin{equation*}
        |Z_k(y)| \leq \frac{N(R_ky)}{N(R_k)} \leq \frac{(R_ky)^{1-r}M(R_ky)}{N(R_k)} \leq y^{1-r} \frac{M(R_k)}{R_k^{r-1}N(R_k)} \leq 2y^{1-r}.
    \end{equation*}
    Hence, $|Z|\leq 2y^{1-r}$ for all $y \geq 1$, but this is impossible since $Z$ is a nontrivial linear combination of $y^{3-r}$ and $y^{\lambda_{\pm}}$ or of $y^{3-r}$, $y^{3-r}\log y$ and $y^{\lambda_-}$ and all exponents are larger than $1-r$.

    Together, this implies that $(D\Scal[H])' = H^{-n} \zeta = 0$ and $D\Scal[H] = c_*$ is constant. For $\phi \in C^{\infty}_c\bigl(\bigl(\tfrac{1}{2},2\bigr)\bigr)$ with $\int \phi \dd y = 1$, this implies
    \begin{equation*}
        c_* = \int D\Scal[H](Ry) \phi \dd y = R^{r(\alpha-1) - 2m} \int D\Scal[v_R] \phi \dd y \longrightarrow 0 \quad \text{as } R\to \infty,
    \end{equation*}
    since $r(\alpha-1) - 2m < 0$. Hence $c_* = 0$.
\end{proof}

We can now obtain the necessary contradiction to prove \Cref{it:necessary-condition-alpha-2}.

\begin{proof}[Proof of \Cref{it:necessary-condition-alpha-2}]
    We argue by contradiction and assume that $\alpha \leq (2m-1)\tfrac{n}{3}$, that is $r\alpha \leq 2m-1$. Then $D\Scal[H] = 0$ on $\R$ by \Cref{lem:DS-H-zero} and hence
    \begin{equation*}
        \int_{\R} \sum_{j=0}^{m} \Psi_j[H]\partial_{\eta}^j \phi \dd \eta = 0 \quad \text{for every }\phi \in C^{\infty}_c(\R).
    \end{equation*}
    We would like to insert $\phi = H$. So, we let $\chi \in C^{\infty}_c((-2,2))$ with $\chi \equiv 1$ on $[-1,1]$ and set $\chi_R(\eta) = \chi(\eta/R)$. Then $\chi_R H \in C^{\infty}_c(\R)$ and hence using \Cref{lem:homogeneity}
    \begin{equation}\label{eq:cutoff-Psi-H}
        0 = \alpha \int_{\R} \chi_R \Psi[H] \dd \eta + \int_{\R} \sum_{j=1}^{m} \sum_{k=1}^{j} \binom{j}{k} \Psi_j[H]\partial_{\eta}^k \chi_R \partial_{\eta}^{j-k} H \dd \eta.
    \end{equation}
    Then the second integral is supported in $R\leq |\eta|\leq 2R$ and $\partial_{\eta}^k\chi_R = \Ocal(R^{-k})$.

    On $[R,2R]$  we have $\partial_{\eta}^{j-k} H = \Ocal(R^{r-j+k})$. Moreover, as in the proof of \Cref{lem:approximation-travelling-wave}, we obtain $\Psi[H] = \Ocal(R^{r\alpha-2m})$ and $\Psi_j[H] = \Ocal(R^{r(\alpha-1) - 2m +j})$. Combining this, the integrand is $\Ocal(R^{r\alpha-2m})$ and the second integral over $[R,2R]$ is bounded by $R^{r\alpha-2m+1}$.

    On $[-2R,-R]$, we use \Cref{lem:decay-bound-entropy-production} to obtain that the integral there is bounded by $CRe^{-\gamma R}$.

    By the same bounds for $\Psi[H]$ we obtain
    \begin{equation*}
        \Big|\int_{-R}^{R} \Psi[H] \dd \eta - \int_{R}\chi_R \Psi[H] \dd \eta\Big| \leq CR^{r\alpha-2m+1} + CRe^{-\gamma R}.
    \end{equation*}
    Then \Cref{eq:cutoff-Psi-H} implies that
    \begin{equation*}
        \Big|\int_{-R}^{R}\Psi[H] \dd \eta\Big| \leq CR^{r\alpha-2m+1} + CRe^{-\gamma R}.
    \end{equation*}

    Let now $u_R$ be the function of the proof of \Cref{lem:approximation-travelling-wave}. Then by \Cref{lem:approximation-travelling-wave},
    \begin{equation*}
        \begin{split}
            2\kappa \int_{-R}^{R} H^{\alpha-2m} |H'|^{2m} \dd \eta & \leq \kappa \Jcal[u_R] \leq \Scal[u_R] \leq 2 \Big|\int_{-R}^{R}\Psi[H] \dd \eta\Big| + CR^{r\alpha-2m+1} + CRe^{-\gamma R} \\
            & \leq CR^{r\alpha-2m+1} + CRe^{-\gamma R}.
        \end{split}
    \end{equation*}
    If $r\alpha < 2m-1$, the right-hand side tends to zero, but the left-hand side is strictly positive and non-decreasing, so we have a contradiction. If $r\alpha = 2m-1$, the right-hand side is bounded. However,
    \begin{equation*}
        H^{\alpha-2m}|H'|^{2m} \sim A^{\alpha-2m} (rA)^{2m} \eta^{r(\alpha-2m) + (r-1)2m} = A^{\alpha} r^{2m} \eta^{r\alpha-2m} = A^{\alpha} r^{2m} \eta^{-1} 
    \end{equation*}
    as $\eta \to \infty$ so that the left-hand side is unbounded for $R\to \infty$. This completes the contradiction.
\end{proof}

\subsection{Proof of \Cref{it:necessary-condition-alpha-3}}\label{sec:proof-necessary-3}

To obtain the bounds for generic $F$, recall that heuristically we found that small travelling-wave perturbations of the flat film could be used to obtain the result. Since $H \to 1$ for $\eta \to - \infty$, we can use the travelling wave of \Cref{sec:proof-necessary-2}.

\begin{proof}[Proof of \Cref{it:necessary-condition-alpha-3}]
    We again argue by contradiction. Assume $F$ is generic and $\alpha < \tfrac{2mn}{3}$, that is $r\alpha < 2m$. Then, by \Cref{cor:ODE-travelling-wave}, $\zeta = H^n(D\Scal[H])'$ is a smooth solution to \Cref{eq:zeta-ODE-travelling-wave}.

    \noindent\textbf{Step 1:} We rescale the tail end of the travelling wave. For this, let $\eta_k \to -\infty$ and $\eps_k := |(H-1,H',H'')(\eta_k)|>0$ with $\eps_k \to 0$ as $k\to \infty$. We define $v_k$ via
    \begin{equation*}
        h_k(\eta) = H(\eta_k + \eta) = 1 + \eps_k v_k.
    \end{equation*}
    Then $v_k$ satisfies
    \begin{equation*}
        v_k''' = -h_k^{-n} v_k \quad \text{and} \quad |(v_k,v_k',v_k'')(0)| = 1.
    \end{equation*}
    Since $h_k \to 1$ and $\partial_{\eta}^j h_k \to 0$ uniformly on compact subsets of $\R$ for all $j\geq 1$, after passing to a subsequence $v_k \to v$ uniformly on compact subsets together with all derivatives and $v$ is a solution to
    \begin{equation}\label{eq:ODE-for-v-at-infty}
        v''' = -v \quad \text{with} \quad |(v,v',v'')(0)| = 1.
    \end{equation}

    \noindent\textbf{Step 2:} We now show that, uniformly on compact subsets of $\R$, we have
    \begin{equation}\label{eq:claim-proof-thm42-c}
        \eps_k^{-1} \Psi_j[h_k] \longrightarrow 0, \quad 0\leq j < m, \quad \text{and} \quad \eps_k^{-1} \Psi_m[h_k] \longrightarrow 2\beta \partial_{\eta}^m v.
    \end{equation}
    Since $\xi_j[h_k] = \tfrac{\partial_{\eta}^jh_k}{h_k} = \eps_k \frac{\partial_{\eta}^jv_k}{h_k}$, $\xi[h_k]$ is of order $\eps_k$. We define $\tilde{\xi}_k$ by
    \begin{equation*}
        \tilde{\xi}_{k,j} := \eps_k^{1-\frac{j}{m}} \frac{\partial_{\eta}^jv_k}{h_k} \quad \text{so that} \quad \xi_j[h_k] = \eps_k^{\frac{j}{m}} \tilde{\xi}_{k,j}.
    \end{equation*}
    Note that $\tilde{\xi_k} \to (0,\ldots,0,\partial_{\eta}^mv)$ uniformly on compact subsets of $\R$. Since $F$ is homogeneous with weight $2m$ and $\partial_j F$ is homogeneous with weight $2m-j$, we obtain
    \begin{equation*}
        F(\xi[h_k]) = \eps_k^2 F(\tilde{\xi}_k), \quad \partial_j F(\xi[h_k]) = \eps_k^{2-\frac{j}{m}} \partial_j F(\tilde{\xi}_k), \quad \xi_j[h_k]\partial_j F(\xi[h_k]) = \eps_k^2 \tilde{\xi}_{k,j} \partial_j F(\tilde{\xi}_k).
    \end{equation*}
    Using this in \Cref{eq:Psi-j} implies
    \begin{equation*}
        \Psi_0[h_k] = \Ocal(\eps_k^2),\quad \Psi_j[h_k] = \eps_k^{2-\frac{j}{m}} h_k^{\alpha-1} \partial_j F(\tilde{\xi}_k) = \Ocal(\eps_k^{2-\frac{j}{m}}), \quad 1 \leq j \leq m.
    \end{equation*}
    This proves the first part of \Cref{eq:claim-proof-thm42-c}. For $j=m$, we have
    \begin{equation*}
        \eps_k^{-1} \Psi_m[h_k] = h_k^{\alpha-1} \partial_m F(\tilde{\xi}_k) \longrightarrow \partial_m F(0,\ldots,0,\partial_{\eta}^mv)
    \end{equation*}
    on compact subsets of $\R$. Since $F$ is generic, we have $\partial_mF(0,\ldots,0,\xi_m) = 2\beta \xi_m$, which proves the second part.

    \noindent\textbf{Step 3:} By definition of $\zeta$, we have $\zeta(\eta_k + \cdot ) = h_k^n(D\Scal[h_k])'$. We set $\zeta_k := \eps_k^{-1} \zeta(\eta_k + \cdot)$. Then for any $\phi \in C^{\infty}_c(\R)$, we have
    \begin{equation*}
    \begin{split}
        \int_{\R} \zeta_k \phi \dd \eta & = - \eps_k^{-1} \int_{\R} D\Scal[h_k] (h_k^n\phi)' \dd \eta = - \int_{\R} \sum_{j=0}^{m} \eps_k^{-1} \Psi_j[h_k] \partial_{\eta}^{j+1}(h_k^n\phi) \dd \eta \\
        & \longrightarrow - \int_{\R} 2\beta \partial_{\eta}^m v \partial_{\eta}^{m+1} \phi \dd \eta = \int_{\R} 2\beta(-1)^m \partial_{\eta}^{2m+1} v \phi \dd \eta.
    \end{split}
    \end{equation*}
    On the other hand, we have $\zeta_k''' = b_k \zeta_k$ with $b_k = \bigl(n-(n-1)h_k\bigr)h_k^{-n-1} \to 1$ together with all its derivatives on compact subsets. Then, for any $\phi \in C^{\infty}_c(\R)$
    \begin{equation*}
        - \int_{\R} 2\beta(-1)^m \partial_{\eta}^{2m+1} v \phi''' \dd \eta = - \lim_{k\to \infty} \int_{\R} \zeta_k \phi''' \dd \eta = \lim_{k\to \infty} \int_{\R} \zeta_k b_k \phi \dd \eta = \int_{\R}2\beta(-1)^m \partial_{\eta}^{2m+1} v \phi \dd \eta.
    \end{equation*}
    In particular, $w = 2\beta(-1)^m \partial_{\eta}^{2m+1} v$ satisfies $w''' = w$, but that cannot be since by \Cref{eq:ODE-for-v-at-infty} $w$ also satisfies $w''' = -w$. This proves $w=0$ and, since $\beta \neq 0$, $v$ is a polynomial, which is also not possible, since $v''' = -v$ then implies $v=0$. This contradicts that $v$ solves \Cref{eq:ODE-for-v-at-infty}. This completes the proof.
\end{proof}

\subsection{Necessary conditions for $n=3$}

\begin{proposition}
    Let $n=3$ and let $\Scal_{\alpha,F}$ satisfy \Cref{admissible-entropy-1,admissible-entropy-2}. Then $\alpha \leq 2m$. If $F$ is generic, then $\alpha = 2m$.
\end{proposition}

\begin{proof}
    \textbf{Step 1:} The proof of \Cref{it:necessary-condition-alpha-1} has already covered $n=3$.

    \noindent\textbf{Step 2:} Assume for contradiction that $\alpha < 2m$. We have to prove that also for $n=3$ the approximation result \Cref{lem:approximation-travelling-wave} works. Recall from \Cref{prop:existence-travelling-wave} that the travelling wave for $n=3$ satisfies
    \begin{equation*}
        H(\eta) \geq c \eta \quad \text{and} \quad |\partial_{\eta}^jH(\eta)| \leq C_j \eta^{1-j} (1+ \log\eta)^{a_j}
    \end{equation*}
    for $\eta \geq 2$ and $j\geq 0$, where $a_j \geq 0$ and $c,C_j >0$. We define $u_R$ by \Cref{eq:def-uR}. We only have to check that $P_3$ and $\Psi[H](R)$ are small.

    To estimate $u_R$ on $[R,2R]$, we again write $u_R(\eta) = R v_R(\eta/R)$. Then
    \begin{equation*}
        |\partial_y^{j}\bigl(R^{-1}H(Ry)\bigr)| = |R^{j-1} (\partial_{\eta}^jH)(Ry)| \leq C_j R^{j-1}(Ry)^{1-j} (1+\log(Ry))^{a_j} \leq C (1+\log R)^{a_j}, \quad y\in [1,2].
    \end{equation*}
    We set $\lambda = (1 + \log R)^{a_*}$, $a_* = \max\{a_0,\ldots,a_{m+4}\}$. This implies that
    \begin{equation*}
        c \leq v_R \leq C \lambda \quad \text{and}\quad |\partial_y^j v_R|\leq C \lambda \quad \text{for }1 \leq j \leq m+4
    \end{equation*}
    and $y\in [1,2]$. This implies that $|\xi_j[v_R]| \leq C \lambda \leq C\lambda^j$, which implies $|F(\xi[v_R])| \leq C\lambda^{2m}$ and $|\partial_jF(\xi[v_R])| \leq C\lambda^{2m-j}$ and $|\xi_j[v_R] \partial_j F(\xi[v_R])| \leq C\lambda^{2m}$. In particular, we find
    \begin{equation*}
        |\Psi[v_R]| + \sum_{j=0}^{m}|\Psi_j[v_R]| \leq C \lambda^{\alpha+2m}.
    \end{equation*}
    Since $n=3$, we furthermore obtain
    \begin{equation*}
        \big|\partial_y^{j+1}\bigl(v_R^3 v_R'''\bigr)\big| \leq C\lambda^4, \quad 0 \leq j \leq m.
    \end{equation*}
    Then \Cref{lem:homogeneity} implies that
    \begin{equation*}
        |\Psi[u_R]| \leq C R^{\alpha-2m} \lambda^{\alpha+2m} \quad \text{and} \quad \big|\Psi_j[u_R]\partial_{\eta}^{j+1}\bigl(u_R^3 u_R'''\bigr)\big| \leq C R^{\alpha-1-2m}\lambda^{\alpha+2m+4}.
    \end{equation*}
    Like in the proof of \Cref{lem:approximation-travelling-wave} this then implies that
    \begin{equation*}
    \begin{split}
        |P_3| & \leq CR^{\alpha-2m} \lambda^{\alpha+2m+4},\\
        |\Psi[H](R)| & = |\Psi[u_R](R)| \leq C R^{\alpha-2m}\lambda^{\alpha+2m}.
    \end{split}
    \end{equation*}
    In total, this implies that
    \begin{equation*}
        |\Pcal[u_R]| \leq CRe^{-\gamma R} + C R^{\alpha-2m}(1 + \log R)^{a_*(\alpha + 2m + 4)},
    \end{equation*}
    which tends to zero as $R\to \infty$ since $\alpha < 2m$.

    Then we may apply \Cref{cor:ODE-travelling-wave} for $n=3$. The rest of the proof of \Cref{it:necessary-condition-alpha-3} then applies without change and gives the same contradiction. Hence $\alpha \geq 2m$ which implies $\alpha = 2m$.
\end{proof}

\section*{Declarations}

\paragraph{Data availability statement} The verification code and all data required to reproduce the computer-assisted proofs are provided in \cite{PositivityCode}. The verification scripts require Python 3.10 or later and its standard library \cite{python}; the angular verifier additionally requires NumPy \cite{harris2020-09Nature}. The optional package gmpy2 \cite{gmpy2} accelerates the computations. All verification steps use exact rational arithmetic and require no optimisation solver.

The computations were performed on an Apple M3 Max computer with 36 GB of RAM running macOS 27.2.1, using Python 3.12.5 and gmpy2 2.3.2. The polynomial verification took approximately 20 minutes 20 seconds, and the angular verification took approximately 3 hours 3 minutes using eight worker processes. These are elapsed wall-clock times measured with the macOS time utility. The reported maximum resident set sizes were approximately 1.90 GB and 0.54 GB, respectively. For the parallel angular verification, this statistic does not measure the aggregate peak memory usage across all worker processes.

\paragraph{Use of generative AI} Generative AI tools (Claude Fable 5.2, Claude Opus 5.5, ChatGPT Astra 6) were used to find candidate entropies, which were then verified using rigorous numerics. In addition, these tools were used during the preparation of this manuscript, specifically for brainstorming ideas, generating code, additional literature review, and draft editing. All mathematical results and final formulations are the authors' own work.

\appendix

\crefalias{section}{appsec}

\section{Existence of a positive travelling wave}\label{app:travelling-wave}

We now prove the existence of the positive travelling wave used in \Cref{sec:necessary-conditions}. Let $\tfrac{3}{2} < n \leq 3$. We construct a solution $H\colon \R \to (0,\infty)$ of the boundary-value problem
\begin{equation}\label{eq:tw-ODE-appendix}
\begin{split}
    H^n(\eta) H'''(\eta) & = 1 - H(\eta) & \quad & \eta \in \R, \\
    H(\eta) & \to 1 & & \text{as } \eta \to -\infty, \\
    H(\eta) \to \infty \quad \text{and} \quad H''(\eta) & \to 0 && \text{as }\eta \to \infty.
\end{split}
\end{equation}

This is the travelling-wave equation for $H' + (H^nH''')'=0$ for $h(t,x) = H(\eta)$, $\eta=x+t$ integrated once, where the constant of integration is fixed by the condition at $-\infty$. Note that the condition $H''(\eta) \to 0$ at $+\infty$ enforces subquadratic growth and selects, for $n<3$, the growth of the wave $H_0(\eta) = A \eta_+^r$, where $r:=\tfrac{3}{n}$ and $A^{-n} = r(r-1)(2-r)$, see \cite{gnann2025-10JournalofFunctionalAnalysis}. Note that the travelling-wave equation \Cref{eq:tw-ODE-appendix} is invariant under translations. For convenience, we normalise to $H(0)=2$. We write $\Phi(H) = (1-H)H^{-n}$. Then the equation reads $H''' = \Phi(H)$.

\begin{proposition}\label{prop:existence-travelling-wave}
    Let $\tfrac{3}{2} < n \leq 3$. Then \Cref{eq:tw-ODE-appendix} has a solution $H\in C^{\infty}(\R)$ with the following properties:
    \begin{thmenum}
        \item\thmitemlabel{it:existence-travelling-wave-1} $H(0)=2$ and $H'(\eta) > 0$ for all $\eta \geq 0$;
        \item\thmitemlabel{it:existence-travelling-wave-2} for every $\gamma \in \bigl(0,\tfrac{1}{2}\bigr)$ and every $j \geq 0$, $\partial_{\eta}^j(H-1)(\eta) = \Ocal(e^{\gamma \eta})$ as $\eta \to -\infty$;
        \item\thmitemlabel{it:existence-travelling-wave-3} if $n< 3$, then $H(\eta) \sim A\eta^r$, $H'(\eta) \sim rA\eta^{r-1}$ and $\partial_{\eta}^j H(\eta) = \Ocal(\eta^{r-j})$ for $j\geq 2$, as $\eta \to +\infty$;
        \item\thmitemlabel{it:existence-travelling-wave-4} if $n=3$, there are $c>0$, $C_j >0$, and $a_j \geq 0$ such that $H(\eta) \geq c\eta$ and $|\partial_{\eta}^jH(\eta)| \leq C_j \eta^{1-j}\bigl(1 + \log\eta\bigr)^{a_j}$ for $\eta\geq 2$ and $j\geq 0$.
    \end{thmenum}
\end{proposition}

Note that this travelling wave appears in the formal analysis of \cite{king2001-06EuropeanJournalofAppliedMathematics} as the inner problem for a film spreading over a thin pre-wetting layer. King and Bowen only compute the solution numerically. For $n=3$, $y(x) = H(-x)$ solves the Landau--Levich equation $y''' = y^{-2} - y^{-3}$. The solution with $y \to 1$ as $x \to \infty$ and vanishing curvature as $x\to - \infty$ was computed numerically in \cite{tuck1990-09SIAMRev}, where it arises as the inner solution at the front of a film draining over a prewetted wall. Its existence was proved in \cite{troy1993-01SIAMJMathAnal}, together with the asymptotic behaviour $H(\eta)\sim \eta(3\log \eta)^{1/3}$ as $\eta \to \infty$, which is sharper than \Cref{prop:existence-travelling-wave}. Related travelling-wave problems are analysed formally in \cite{boatto1993-12PhysRevE} and rigorously in \cite{bernis1996-03SIAMJMathAnal,beretta1996-09JournalofDifferentialEquations}.

\begin{figure}[H]
    \centering
    \includegraphics[width=0.7\linewidth]{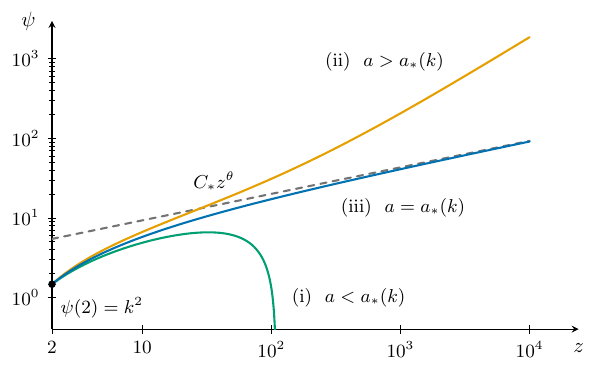}
    \caption{Solutions of \Cref{eq:transformed-tw-equation} for fixed $k$ and three different values of $a$ in a doubly logarithmic scale. We obtain a global solution with subquadratic growth precisely for $a=a_*(k)$.}
    \label{fig:shooting}
\end{figure}

To construct these profiles, we follow the classical strategy for travelling-wave solutions to the thin-film equation \cite{chiricotto2011CommunicationsinAppliedandIndustrialMathematics,giacomelli2016-07Nonlinearity,gnann2022-06Nonlinearity} and use a shooting argument. After our choice $H(0) = 2$ we can still choose $H'(0) = k$ and $H''(0) =a$. We will first show that for every choice of $k > 0$ there is exactly one $a = a_*(k)$ which gives us a solution on $[0,\infty)$ with sub-quadratic behaviour $H''(\eta) \to 0$ as $\eta \to \infty$. This shooting step is illustrated in \Cref{fig:shooting}. After analysing its asymptotic behaviour at $\eta \to +\infty$, we then choose $k > 0$ such that the solution converges to the flat film as $\eta \to - \infty$.

As in \cite{gnann2022-06Nonlinearity}, on an interval where $H'>0$, we may use the height $z = H(\eta)$ as our independent variable and write the equation for
\begin{equation*}
    \psi(z) := \Big(\frac{dH}{d\eta}\Big)^2.
\end{equation*}
Since $\tfrac{d\psi}{dz} = 2 H''$, the travelling-wave equation $H''' = \Phi(H)$ becomes
\begin{equation}\label{eq:transformed-tw-equation}
    \frac{d^2\psi}{dz^2} = \frac{2\Phi(z)}{\sqrt{\psi}}, \quad \psi(2) = k^2, \qquad \psi'(2) = 2a.
\end{equation}
Since $\Phi(z) < 0$ for $z > 1$, positive solutions to \Cref{eq:transformed-tw-equation} are strictly concave on $[2,\infty)$.

\begin{lemma}
    For every $k>0$ there is a unique $a=a_*(k)> 0$ such that a solution of \Cref{eq:transformed-tw-equation} exists on $[2,\infty)$ and satisfies $\psi'>0$ and $\psi'(z) \to 0$ as $z\to \infty$. Furthermore, $k \mapsto a_*(k)$ is continuous and bounded on $(0,\infty)$ with $\inf_{0<k\leq 1} a_*(k) > 0$.
\end{lemma}

\begin{proof}
    \textbf{Step 1:} For $z \geq 2$, we define
    \begin{equation*}
        I(z) = \int_{z}^{\infty} |\Phi(z')| (z'-z)^{-\frac{1}{2}} \dd z'.
    \end{equation*}
    Since $|\Phi(z)| \leq z^{1-n}$ for $z > 1$ and $n>\tfrac{3}{2}$, $I(z) \leq C z^{3/2-n}< \infty$. Let $\psi$ be a solution to \Cref{eq:transformed-tw-equation} on $[2,z_0]$ for some $z_0 \geq 2$ and assume $\psi(z) > 0$ on $[2,z_0]$ and $\psi'(z_0) \geq 2 \kappa$ with $\kappa^{3/2} > 2I(z_0)$. Then $\psi$ can be extended to a global solution with $\psi'(z) > \kappa$ for all $z\geq z_0$. Indeed, since $\psi(z_0) > 0$ it can be extended locally and as long as $\psi'(z) > \kappa$ on $[z_0,z_1]$ for some $z_1 > z_0$, we have $\psi(z) \geq \kappa(z-z_0)$ and therefore
    \begin{equation*}
        \psi'(z_1) = \psi'(z_0) - 2 \int_{z_0}^{z_1} |\Phi(z')| \psi(z')^{-\tfrac{1}{2}} \dd z' \geq 2\kappa - 2\kappa^{-\tfrac{1}{2}}I(z_0) > \kappa.
    \end{equation*}
    Hence, it can be extended to a global solution.

    \textbf{Step 2:} Next, we show that for fixed $k> 0$ and $a \geq 0$, the local solution $\psi$ with interval of existence $[2,z_0)$ satisfies exactly one of the following three cases:
    \begin{enumerate}[label = (\roman*)]
        \item\label{it:tw-case-1} there is $z\in [2,z_0)$ such that $\psi'(z) < 0$;
        \item\label{it:tw-case-2} $z_0 = + \infty$, $\psi'(z) > 0$ for all $z\geq 2$ and $\lim_{z\to \infty}\psi'(z) >0$;
        \item\label{it:tw-case-3} $z_0 = + \infty$, $\psi'(z) > 0$ for all $z\geq 2$ and $\lim_{z\to \infty}\psi'(z) = 0$.
    \end{enumerate}
    Suppose, we are not in case \Cref{it:tw-case-1}, then $\psi'(z) \geq 0$ for all $z\in [2,z_0)$ and hence $k^2 \leq \psi(z) \leq k^2 + 2a(z-2)$ and the solution is global. Furthermore, $\psi'$ is strictly decreasing as $\psi$ is concave and therefore $\psi'(z) > 0$ for all $z\geq 2$ and $\lim_{z\to \infty}\psi'(z)$ exists. So, we are in case \Cref{it:tw-case-2} or \Cref{it:tw-case-3}.

    Now fix $k>0$. Then the set of $a\geq 0$ for which the corresponding solution $\psi$ is in case \Cref{it:tw-case-1} is open by continuous dependence on the initial data. Since $\Phi(2) < 0$ implies $\psi''(2) <0$, $a=0$ is in case \Cref{it:tw-case-1}. 
    
    The set of $a \geq 0$ for which $\psi$ is in case \Cref{it:tw-case-2} is also open. Indeed, if $\lim_{z\to \infty}\psi'(z) = 2 \ell >0$, we may choose $z_0$ with $(\ell/2)^{3/2} > 2I(z_0)$ and $\psi'(z_0)  \geq 2\ell$ follows. In particular, we may choose a neighbourhood of $a$ for which the solutions satisfy $\psi(z) >0$ and $\psi'(z) \geq \ell$ for $z\in [2,z_0]$ and by step 1 it can be extended to a global solution with $\psi'(z) \geq \ell/2 > 0$ for all $z\geq z_0$. Moreover, by step 1 with $z_0 = 2$ and $\kappa = a$, we are in case \Cref{it:tw-case-2} whenever
    \begin{equation}\label{eq:upper-bound-a-k}
        a > (2I(2))^{\tfrac{2}{3}}
    \end{equation}
    for every $k>0$. Since both case \Cref{it:tw-case-1} and \Cref{it:tw-case-2} are open conditions, there must be $a_*\in (0,(2I(2))^{2/3}]$ for which case \Cref{it:tw-case-3} holds.

    \textbf{Step 3:} We need to prove that $a_*$ is unique. For this and for fixed $k>0$, let $\psi_1$ and $\psi_2$ be two solutions in \Cref{it:tw-case-3} with $\psi_1(2) = \psi_2(2) = k^2$ and $\psi_1'(2) = 2a_1 < 2a_2 = \psi_2'(2)$. In particular, $\rho = \psi_2-\psi_1$ satisfies $\rho(2) = 0$, $\rho'(2) > 0$ and
    \begin{equation*}
        \rho'' = 2 |\Phi(z)|\bigl(\psi_1^{-\frac{1}{2}} - \psi_2^{-\frac{1}{2}}\bigr) > 0
    \end{equation*}
    as long as $\rho > 0$. In particular, $\rho'(z) \geq 2(a_2-a_1)$, which contradicts $\rho'(z) \to 0$ as $z\to \infty$. We can thus denote $a_*(k) = a_*$.

    \textbf{Step 4:} Continuity follows immediately since cases \Cref{it:tw-case-1} and \Cref{it:tw-case-2} are open conditions, so if for $k_j \to k$, $\bar{a} := \lim_{j\to \infty} a_*(k_j)$ would not belong to case \Cref{it:tw-case-3}, then $a_*(k_j)$ would belong to case \Cref{it:tw-case-1} or \Cref{it:tw-case-2} for all $j$ sufficiently large, which is a contradiction. Then $\bar{a} = a_*(k)$ and $a_*$ is continuous.

    The upper bound follows immediately from \Cref{eq:upper-bound-a-k}. For the lower bound, we integrate the equation to obtain
    \begin{equation}\label{eq:psi-prime-integrated}
        \psi'(z) = 2 \int_{z}^{\infty} |\Phi(z')| \psi(z')^{-\frac{1}{2}} \dd z'.
    \end{equation}
    Combining this at $z=2$ with the estimate $\psi(z')\leq \psi(3) \leq \psi(2) + \psi'(2) = k^2  + 2a_*(k)$ for $z'\in [2,3]$, which follows since $\psi$ is increasing and concave, we obtain
    \begin{equation*}
        a_*(k) = \int_2^{\infty} |\Phi(z')|\psi(z')^{-\frac{1}{2}} \dd z' \geq \int_2^{3} |\Phi(z')|\psi(z')^{-\frac{1}{2}} \dd z' \geq \frac{1}{\sqrt{k^2 + 2a_*(k)}}\int_2^{3} |\Phi(z')|\dd z'.
    \end{equation*}
    In particular, for $k\leq 1$, this gives
    \begin{equation*}
        a_*(k) \sqrt{1 + 2a_*(k)} \geq \int_2^{3} |\Phi(z')|\dd z' > 0,
    \end{equation*}
    which implies that $\inf_{0<k\leq 1} a_*(k) > 0$.
\end{proof}

Given $k >0$, let $\psi$ be the solution of \Cref{eq:transformed-tw-equation} with $a = a_*(k)$. Since $\psi$ grows at most linearly, we obtain
\begin{equation*}
    \eta(z) = \int_{2}^{z}\psi(z')^{-\frac{1}{2}} \dd z'
\end{equation*}
maps $[2,\infty)$ onto $[0,\infty)$ and its inverse function $H$ satisfies $H' = \sqrt{\psi(H)} >0$, $H'' = \tfrac{1}{2}\psi'(H)$ and $H''' = \Phi(H)$ on $[0,\infty)$ with $H(0) = 2$, $H'(0) = k$ and $H''(0) = a_*(k)$. In particular, $H(\eta) \to \infty$ and $H''(\eta) = \tfrac{1}{2}\psi'(H(\eta)) \to 0$ as $\eta \to \infty$.

\begin{lemma}\label{lem:tw-asympt}
    Let $\tfrac{3}{2} < n < 3$, $\theta = 2 - \tfrac{2}{r} = 2 - \tfrac{2n}{3} \in (0,1)$ and $C_*  = \bigl(\tfrac{2}{\theta(1-\theta)}\bigr)^{2/3}$. Then
    \begin{equation*}
        \psi(z) \sim C_*z^{\theta} \quad \text{and} \quad \psi'(z) = \Ocal(z^{\theta-1}), \quad \text{as }z \to +\infty.
    \end{equation*}
    In particular, $H$ satisfies \Cref{it:existence-travelling-wave-3}.
\end{lemma}

\begin{proof}
    Since $\psi$ is concave, we know
    \begin{equation*}
        \psi'(z) \leq \frac{\psi(z) - \psi(2)}{z-2} \leq \frac{\psi(z)}{z-2}.
    \end{equation*}
    In particular, since $\psi$ is increasing, we obtain for $z' \in [z,2z]$ and $z\geq 4$ that
    \begin{equation*}
        \psi(z') \leq \psi(2z) \leq \psi(z) + z\psi'(z) \leq \psi(z)\Big(1 + \frac{z}{z-2}\Big) \leq 3 \psi(z).
    \end{equation*}
    Then \Cref{eq:psi-prime-integrated} and $|\Phi(z')|\geq \tfrac{1}{2}(z')^{1-n}$ for $z' \geq 2$ implies that for $z\geq 4$
    \begin{equation*}
        \psi'(z) \geq 2 \int_{z}^{2z} |\Phi(z')|\psi(z')^{-\frac{1}{2}}\dd z' \geq \frac{2}{\sqrt{3\psi(z)}} \int_{z}^{2z}|\Phi(z')| \dd z' \geq \frac{cz^{2-n}}{\sqrt{\psi(z)}}.
    \end{equation*}
    So, we have obtained the differential inequality
    \begin{equation*}
        \bigl(\psi^{\frac{3}{2}}\bigr)' \geq c z^{2-n},
    \end{equation*}
    which we may integrate for $n< 3$ from $4$ to $z$ and obtain $\psi^{3/2}(z) \geq cz^{3-n}$. Since $\theta = \frac{2}{3}(3-n)$, we get $\psi(z) \geq cz^{\theta}$ for $z\geq 4$.

    The upper bound now follows immediately from \Cref{eq:psi-prime-integrated}, which implies
    \begin{equation*}
        \psi'(z) \leq C \int_{z}^{\infty} (z')^{1-n-\frac{\theta}{2}} \dd z' \leq C z^{2-n-\frac{\theta}{2}} = C z^{\theta -1},
    \end{equation*}
    since $2-n-\tfrac{\theta}{2} = \theta -1 < 0$. Integrating this once more, gives $\psi(z)\leq C z^{\theta}$.

    To identify the leading coefficient, let
    \begin{equation*}
        \underline{c} := \liminf_{z\to\infty} z^{-\theta}\psi(z) \quad \text{and} \quad \overline{c} := \limsup_{z\to\infty} z^{-\theta}\psi(z).
    \end{equation*}
    Then $0 < c \leq \underline{c} \leq \overline{c} \leq C < \infty$, and we have to show that $\underline{c} = \overline{c} = C_*$. Let now $\eps>0$ sufficiently small. Then there is $z_\eps \geq 4$ such that
    \begin{equation*}
        (\underline{c}-\eps)z^{\theta} \leq \psi(z) \leq (\overline{c}+\eps)z^{\theta} \quad \text{for } z\geq z_\eps.
    \end{equation*}
    We first insert the upper bound into \Cref{eq:psi-prime-integrated}. Since $|\Phi(z')| = \bigl(1-\tfrac{1}{z'}\bigr)(z')^{1-n} \geq \bigl(1-\tfrac{1}{z}\bigr)(z')^{1-n}$ for $z'\geq z$, we obtain
    \begin{equation*}
        \psi'(z) \geq \frac{2}{\sqrt{\overline{c}+\eps}}\Bigl(1-\frac{1}{z}\Bigr)\int_z^{\infty}(z')^{\theta-2} \dd z' = \frac{2}{(1-\theta)\sqrt{\overline{c}+\eps}}\Bigl(1-\frac{1}{z}\Bigr)z^{\theta-1} \quad \text{for } z\geq z_\eps.
    \end{equation*}
    Integrating from $z_\eps$ to $z$, dividing by $z^{\theta}$ and letting $z\to\infty$, we find
    \begin{equation*}
        \underline{c} \geq \frac{2}{\theta(1-\theta)\sqrt{\overline{c}+\eps}} = \frac{C_*^{3/2}}{\sqrt{\overline{c}+\eps}}
    \end{equation*}
    with $C_*  = \bigl(\tfrac{2}{\theta(1-\theta)}\bigr)^{2/3}$. Next, we insert the lower bound and $|\Phi(z')| \leq (z')^{1-n}$ into \Cref{eq:psi-prime-integrated}. In the same way, this gives
    \begin{equation*}
        \psi'(z) \leq \frac{2}{(1-\theta)\sqrt{\underline{c}-\eps}} z^{\theta-1} \quad \text{for } z\geq z_\eps
    \end{equation*}
    and hence
    \begin{equation*}
        \overline{c} \leq \frac{C_*^{3/2}}{\sqrt{\underline{c}-\eps}}.
    \end{equation*}
    With $\eps\to 0$, we arrive at the two inequalities
    \begin{equation*}
        \underline{c} \geq C_*^{3/2}\overline{c}^{-\frac{1}{2}} \quad \text{and} \quad \overline{c} \leq C_*^{3/2}\underline{c}^{-\frac{1}{2}}
    \end{equation*}
    and inserting the second inequality into the first gives $\underline{c} \geq C_*^{3/4}\underline{c}^{1/4}$, that is, $\underline{c} \geq C_*$. Then the second inequality gives $\overline{c} \leq C_*$. Since $\underline{c}\leq \overline{c}$, we conclude $\underline{c} = \overline{c} = C_*$, which proves that $\psi(z) \sim C_*z^{\theta}$ as $z\to\infty$.

    Finally, we have to translate the result to the function $H$: since $\tfrac{d\eta}{dz} = \psi^{-1/2} \sim C_*^{-1/2}z^{-\theta/2}$ and $1 - \tfrac{\theta}{2} = \tfrac{1}{r}$, we have $\eta \sim r C_*^{-1/2} z^{1/r}$, that is,
    \begin{equation*}
        H(\eta) \sim \Bigl(\frac{C_*^{1/2}\eta}{r}\Bigr)^{r} = A \eta^r \quad \text{as } \eta\to\infty,
    \end{equation*}
    since $\bigl(C_*^{1/2}/r\bigr)^{-rn} = r^3 C_*^{-3/2} = \tfrac{1}{2}r^3\theta(1-\theta) = r(r-1)(2-r)$. Furthermore,
    \begin{equation*}
        H'(\eta) = \sqrt{\psi(H(\eta))} \sim C_*^{1/2}\bigl(A\eta^r\bigr)^{\theta/2} = rA\eta^{r-1} \quad \text{and} \quad H'' = \tfrac{1}{2}\psi'(H) = \Ocal\bigl(\eta^{r(\theta-1)}\bigr) = \Ocal(\eta^{r-2}).
    \end{equation*}
    For the derivatives of order $j\geq 3$, we differentiate $H''' = \Phi(H)$ and use $\Phi^{(i)}(z) = \Ocal(z^{1-n-i})$ as $z\to\infty$. A term of $\partial_{\eta}^{j-3}\Phi(H)$ with $i$ derivatives on $\Phi$ contains $i$ derivatives of $H$ of total order $j-3$, and is therefore $\Ocal\bigl(\eta^{r(1-n-i) + ri - (j-3)}\bigr) = \Ocal(\eta^{r-j})$ by induction.
\end{proof}

\begin{lemma}\label{lem:tw-asympt-n-3}
    Let $n=3$. Then $H$ satisfies \Cref{it:existence-travelling-wave-4}.
\end{lemma}

\begin{proof}
    Since $\psi$ is increasing, $\psi(z) \geq k^2$ for all $z\geq 2$. Furthermore, $|\Phi(z)|\leq z^{-2}$ for $z\geq 1$. Inserting this into \Cref{eq:psi-prime-integrated} gives
    \begin{equation*}
        0 < \psi'(z) \leq \frac{2}{k}\int_z^{\infty}(z')^{-2} \dd z' = \frac{2}{kz}
    \end{equation*}
    and hence
    \begin{equation*}
     k^2 \leq \psi(z) \leq k^2 + \frac{2}{k}\log\frac{z}{2} \quad \text{for } z\geq 2.
    \end{equation*}
     Since $H' = \sqrt{\psi(H)} \geq k$, we have $H(\eta) \geq 2 + k\eta$, which is the lower bound in \Cref{it:existence-travelling-wave-4}. For the upper bound, we note that $\psi(z) \leq k^2 + 2a_*(k)(z-2)$ by concavity, which gives $H'\leq C\sqrt{H}$ and hence $H(\eta) \leq C(1+\eta)^2$ and $\log H(\eta) \leq C(1+\log \eta)$. We now obtain for $\eta\geq 2$,
    \begin{equation*}
        H'(\eta) = \sqrt{\psi(H(\eta))} \leq C(1+\log\eta)^{\frac{1}{2}}, \qquad H = 2 + \int_0^{\eta}H' \dd s \leq C\eta(1+\log\eta)^{\frac{1}{2}}
    \end{equation*}
    and
    \begin{equation*}
        0 < H'' = \tfrac{1}{2}\psi'(H) \leq \frac{1}{kH} \leq \frac{1}{k^2\eta}.
    \end{equation*}
    The bounds for the higher derivatives now follow from $\Phi^{(i)}(z) = \Ocal(z^{-2-i})$, $H''' = \Phi(H)$ and induction.
\end{proof}

We now want to continue the solution $H$ to $\eta < 0$. For convenience, we call $u(\eta) = H(-\eta)$ and solve
\begin{equation}\label{eq:tw-equation-negative}
    u''' = - \Phi(u) = (u-1)u^{-n}, \qquad u(0) = 2,\ u'(0) = -k,\ u''(0) = a_*(k).
\end{equation}
Then $u$ is defined and positive on a maximal interval $[0,\eta_k)$ for $\eta_k\in (0,\infty]$. Note that the flat film $u\equiv 1$ is an equilibrium of \Cref{eq:tw-equation-negative}. The right-hand side is positive for $u> 1$ and negative for $0<u<1$. We now consider the two open sets
\begin{equation*}
\begin{split}
    \Omega_+ & = \{(u,u',u'')\in \R^3 \, : \, u > 1,\ u' > 0,\ u'' > 0\}, \\
    \Omega_- & = \{(u,u',u'')\in \R^3 \, : \, 0 < u < 1,\ u' < 0,\ u'' < 0\}.
\end{split}
\end{equation*}
These are forward-invariant open sets for \Cref{eq:tw-equation-negative} since $u'''(\eta) > 0$ as long as $(u(\eta),u'(\eta),u''(\eta))\in \Omega_+$ and $u'''(\eta)<0$ as long as $(u(\eta),u'(\eta),u''(\eta))\in \Omega_-$. Let now $K_{\pm}$ be the set of $k>0$ for which there is $\eta\in [0,\eta_k)$ with $(u(\eta),u'(\eta),u''(\eta)) \in \Omega_{\pm}$.

\begin{lemma}\label{lem:K-open-disjoint}
    Let $\tfrac{3}{2} < n \leq 3$. The sets $K_+$ and $K_-$ are open and disjoint.
\end{lemma}

\begin{proof}
    Since $\Omega_+\cap \Omega_- = \emptyset$ and both are forward invariant, $K_+$ and $K_-$ are disjoint. Let now $k \in K_+$ and $\eta \in [0,\eta_k)$ such that $(u(\eta),u'(\eta),u''(\eta))\in \Omega_+$. Since the solution is smooth and depends continuously on the initial data $(2,-k,a_*(k))$ and $a_*$ is continuous in $k$, for $\tilde{k}$ in a neighbourhood of $k$, the solution exists, is positive and lies in a neighbourhood of $(u(\eta),u'(\eta),u''(\eta))\in \Omega_+$. Since $\Omega_+$ is open, we have $\tilde{k}\in K_+$ for $\tilde{k}$ in a neighbourhood of $k$. The proof for $K_-$ is the same.
\end{proof}

\begin{lemma}\label{lem:K-non-empty}
    Let $\tfrac{3}{2}< n \leq 3$. Then there is $k_0>0$ with $(0,k_0) \subset K_+$ and there is $k_1>0$ with $(k_1,\infty) \subset K_-$.
\end{lemma}

\begin{proof}
    Let $M= \sup_{u>0} (u-1)u^{-n}<\infty$. Let first $k\leq 1$ and $a_1 = \inf_{0<k\leq 1} a_*(k) > 0$. As long as $u>1$, we have $0 \leq u''' \leq M$ and hence $u''(\eta) \geq a_*(k) \geq a_1$, so that
    \begin{equation*}
        u'(\eta) \geq - k + a_1 \eta,
    \end{equation*}
    which implies that
    \begin{equation*}
        u(\eta) \geq 2 - k\eta + \frac{1}{2} a_1 \eta^2 \geq 2 - \frac{k^2}{2a_1} > 1
    \end{equation*}
    provided $k^2 < 2a_1$. Then $u'''$ is bounded as long as the solution exists, so that $\eta_k = + \infty$ and $u'(\eta_0) = 0$ for some $\eta_0 \leq \tfrac{k}{a_1}$. Since $u''(\eta_0) >0$, we have $(u(\eta),u'(\eta),u''(\eta))\in \Omega_+$ for $\eta > \eta_0$.

    To prove the statement for $K_-$, let $a_2 = \sup_{k>0}a_*(k)<\infty$. For $0\leq \eta < \min\{4/k,\eta_k\}$, $u''' \leq M$ implies that $u''(\eta) \leq a_2 + M\eta$ and
    \begin{equation*}
        u'(\eta) \leq -k + a_2 \eta + \frac{1}{2}M\eta^2 \leq -k + \frac{4a_2}{k} + \frac{8M}{k^2} \leq -\frac{k}{2}
    \end{equation*}
    for all $k$ sufficiently large. Then $u(\eta) \leq 2 - \tfrac{k}{2} \eta$ and $\eta_k \leq \tfrac{4}{k}$. Since $u$ is decreasing, $u(\eta)\to 0$ as $\eta \to \eta_k$ as otherwise the solution could be continued beyond $\eta_k$. Let $\eta_0 >0$ satisfy $u(\eta_0) = 1$. Suppose $(u(\eta),u'(\eta),u''(\eta))\notin \Omega_-$ for all $\eta_0 < \eta <\eta_k$. Then $u''(\eta) > 0$ and $u'''(\eta)<0$ on $(\eta_0,\eta_k)$. In particular, $u''$ and $u'$ are bounded on $(\eta_0,\eta_k)$, which implies $u(\eta) \leq C(\eta_k - \eta)$ and
    \begin{equation*}
        u''(\eta) = u''(\eta_0) - \int_{\eta_0}^{\eta} (1-u(s))u^{-n}(s) \dd s \longrightarrow - \infty \quad \text{as } \eta \to \eta_k,
    \end{equation*}
    since $n\geq 1$. This contradicts $u''\geq 0$ on $(\eta_0,\eta_k)$.
\end{proof}

By \Cref{lem:K-open-disjoint,lem:K-non-empty}, the sets $K_+$ and $K_-$ are nonempty, open and disjoint. Hence there is
\begin{equation*}
    k_* \in (0,\infty) \setminus (K_+ \cup K_-)
\end{equation*}
and the corresponding solution $u$ with $u'(0) = -k_*$ enters neither $\Omega_+$ nor $\Omega_-$. We show now that it converges to the flat film. To do this, we define
\begin{equation*}
    G(z) = -\int_1^{z}\Phi(z') \dd z',\qquad E[u] = G(u)-u'u''.
\end{equation*}
Then $E$ is a Lyapunov function for the flow, i.e.
\begin{equation*}
    \frac{d}{d\eta} E[u(\eta)] = -(u''(\eta))^2 \leq 0.
\end{equation*}

\begin{lemma}\label{lem:tw-long-time}
    Let $\tfrac{3}{2}< n \leq 3$ and $k_* \in (0,\infty) \setminus (K_+ \cup K_-)$. Let $u$ be the corresponding solution to \Cref{eq:tw-equation-negative}. Then $\eta_{k_*} = +\infty$ and
    \begin{equation*}
        (u(\eta),u'(\eta),u''(\eta)) \longrightarrow (1,0,0) \quad \text{as } \eta \to \infty.
    \end{equation*}
\end{lemma}

\begin{proof}
    Note that $G$ is decreasing on $(0,1)$ and increasing on $(1,\infty)$ with $G(1) = 0$, $\lim_{z\to 0}G(z) = +\infty$ and $\lim_{z\to \infty} G(z)$ finite if and only if $n>2$.

    Since $\psi$ is strictly increasing with $\psi(2) = k_*^2$, we get from \Cref{eq:psi-prime-integrated}
    \begin{equation*}
        2a_*(k_*) = \psi'(2) = 2 \int_2^{\infty} |\Phi(z')| \psi(z')^{-\frac{1}{2}} \dd z' < \frac{2}{k_*} \bigl(\lim_{z\to \infty} G(z) - G(2)\bigr),
    \end{equation*}
    which implies that $E[u(0)] = k_* a_*(k_*) + G(2) < \lim_{z\to \infty} G(z)$.

    We can use this to prove that $u$ remains strictly positive and bounded. Indeed, there must be $0 < z_- < 1 < u(0) = 2 < z_+$ with $G(z_-) > E[u(0)]$ and $G(z_+) > E[u(0)]$. We claim that
    \begin{equation*}
        z_- < u(\eta) < z_+ \quad \text{for all } \eta \in [0,\eta_{k_*}).
    \end{equation*}
    Indeed, suppose there is a first $\eta_0\in [0,\eta_{k_*})$ such that $u(\eta_0) = z_{\pm}$, then
    \begin{equation*}
        u'(\eta_0) u''(\eta_0) = G(u(\eta_0)) -  E[u(\eta_0)] \geq G(u(\eta_0)) -  E[u(0)] > 0.
    \end{equation*}
    If $u(\eta_0) = z_+$, this implies $u'(\eta_0) > 0$ and hence $u''(\eta_0)> 0$. But since $z_+ > 1$, then $(u(\eta_0),u'(\eta_0),u''(\eta_0)) \in \Omega_+$, which is a contradiction to the choice of $k_*$. The same contradiction rules out $u(\eta_0) = z_-$.

    Since $u$ is bounded from above and strictly positive on its interval of existence, we can extend $u$ to a global solution on $[0,\infty)$. Since $u$ and $u'''$ are bounded on $[0,\infty)$, Taylor's theorem implies that $u'$ and $u''$ are bounded on $[0,\infty)$.

    Finally, we show convergence. The orbit $\{(u(\eta),u'(\eta),u''(\eta)) \in \R^3 \,:\, \eta \geq 0\}$ is contained in a compact set $K\subset (0,\infty)\times \R^2$. Hence, its $\omega$-limit set is nonempty, compact and invariant. Furthermore, $\lim_{\eta\to \infty} E[u(\eta)] = E[u_{\infty}]$ for some $u_{\infty}$ in the $\omega$-limit set. For any orbit $\tilde{u}$ a solution of \Cref{eq:tw-equation-negative} which is contained in the $\omega$-limit set, we have $E[\tilde{u}]$ is constant, which implies $\tilde{u}'' = 0$ and so $-\Phi(\tilde{u}) = \tilde{u}''' = 0$. Hence $\tilde{u} \equiv 1$, which proves the claim.
\end{proof}

\begin{proof}[Proof of \Cref{prop:existence-travelling-wave}]
    Let $k_* \in (0,\infty) \setminus (K_+\cup K_-)$ and let $H$ be the solution to \Cref{eq:tw-ODE-appendix} on $[0,\infty)$ with $H'(0) = k_*$ and $H''(0) = a_*(k_*)$, which is extended by $H(\eta) = u(-\eta)$ for $\eta < 0$. Then $H$ is a smooth and positive solution of \Cref{eq:tw-ODE-appendix} with $H(0)=2$ since $(H(\eta),H'(\eta),H''(\eta))\to (1,0,0)$ as $\eta \to -\infty$ by \Cref{lem:tw-long-time}. Since $H' = \sqrt{\psi(H)} \geq k_* >0$ on $[0,\infty)$, we have \iref{it:existence-travelling-wave-1}. Furthermore, we have proved \iref{it:existence-travelling-wave-3} and \iref{it:existence-travelling-wave-4} in \Cref{lem:tw-asympt,lem:tw-asympt-n-3}.

    Finally, since $\Phi'(1) = -1$, the linearisation of \Cref{eq:tw-ODE-appendix} at the equilibrium $(1,0,0)$ is given by $\phi''' = - \phi$, which has the characteristic exponents $-1$ and $\tfrac{1}{2} \pm \tfrac{\sqrt{3}}{2} i$. Since $H$ lies on the unstable manifold of $(1,0,0)$, which belongs to the exponents $\tfrac{1}{2} \pm \tfrac{\sqrt{3}}{2} i$ with real part $\tfrac{1}{2}$, we get \iref{it:existence-travelling-wave-2}.
\end{proof}

\section{Explicit coefficients}\label{app:dont-read-this-appendix}

We now provide the explicit coefficients used for the $m = 3$ example in the polynomial \cref{sec:entropy-polynomial}. In addition, we provide the coefficients used for the entropy candidate in the angular \cref{sec:entropy-wild}. 

\subsection{Polynomial example for $m = 3$}\label{app:m3-example}

We now provide the explicit corrector $S$ and matrix $B$ to verify the second identity in \eqref{eq:SOS-polynomial} for the order-three example in \cref{sec:entropy-polynomial}. Let $s=5(n-5/2)$ and $\alpha=5+s/2$. Order the weight-nine monomials $M_j=\prod_{i=1}^6\xi_i^{p_i}$ lexicographically by increasing $(p_6,\ldots,p_1)$, from $M_1=\xi_1^9$ to $M_{26}=\xi_3\xi_6$. We use
\[
 S(s,\xi)=\sum_{j=1}^{26} c_j(s)M_j(\xi),\qquad
 v_5=(\xi_1^5,\xi_1^3\xi_2,\xi_1\xi_2^2,\xi_1^2\xi_3,
      \xi_2\xi_3,\xi_1\xi_4,\xi_5)^T.
\]
For $G_{n,\alpha,F}+\delta_{\alpha+n}S=v_5^T B(s)v_5$, the table lists
$c_j$ and the upper triangle of the symmetric matrix $B$.
Each row represents $d^{-1}\sum_{k=0}^4 q_k s^k$. Blank entries are zero.

\begin{center}
\scriptsize
\setlength{\arraycolsep}{6.5pt}
\renewcommand{\arraystretch}{0.97}
$\begin{array}{lrrrrrr}
 & d & q_0 & q_1 & q_2 & q_3 & q_4 \\ \hline
c_{1} & 17496000000 & -3587415437 & -693873864 & -1886611176 & 827910720 &  \\
c_{2} & 36000000 & 22235279 & 2847600 & 24768000 & 2629116 &  \\
c_{3} & 1000000 & -71900 & 1000000 & -122929 &  &  \\
c_{4} & 500000 & 67531 &  &  &  &  \\
c_{5} & 1 & 0 &  &  &  &  \\
\noalign{\vskip 1.5pt}
c_{6} & 648000000 & -1124982457 & 1423332000 & -1501740000 & 351816696 &  \\
c_{7} & 500000 & -27226875 & -6804398 & 4370625 & -30125 &  \\
c_{8} & 200000 & -13972097 & -415998 & -851000 &  &  \\
c_{9} & 200000 & 3111541 & 165000 & 116800 &  &  \\
c_{10} & 750000 & 4062500 & 8865625 & 2122500 & 55851 &  \\
c_{11} & 30000000 & -365670000 & -81031915 & -7062209 &  &  \\
c_{12} & 3000000 & -20624000 & -791113 &  &  &  \\
\noalign{\vskip 1.5pt}
c_{13} & 108000000 & -2214870877 & 81628452 & -98934444 & 22248000 &  \\
c_{14} & 60000 & -5406470 & -484369 & 157050 & -7500 &  \\
c_{15} & 200000 & -3111541 & -165000 & -116800 &  &  \\
c_{16} & 125000 & 682323 & 1047250 & 105000 &  &  \\
c_{17} & 1000000 & -7376000 & -1708887 &  &  &  \\
c_{18} & 1000000 & 7376000 & 1708887 &  &  &  \\
\noalign{\vskip 1.5pt}
c_{19} & 60 & -1105 & -17 &  &  &  \\
c_{20} & 40 & -1035 & -9 &  &  &  \\
c_{21} & 4 & 9 &  &  &  &  \\
c_{22} & 5 & -45 & -1 &  &  &  \\
c_{23} & 1 & 2 &  &  &  &  \\
\noalign{\vskip 1.5pt}
c_{24} & 6 & -17 &  &  &  &  \\
c_{25} & 4 & -9 &  &  &  &  \\
c_{26} & 1 & -2 &  &  &  &  \\
\hline
B_{11} & 174960000000 & 53811231555 & -14703800099 & 23442050592 & -25624939032 & 5795375040 \\
B_{12} & 19440000000 & -20938839850 & 348672411 & -12238539480 & 8465774940 & 496902924 \\
B_{13} & 180000000 & -22288550 & -89696700 & 74433195 & -6734997 &  \\
B_{14} & 12960000000 & 33004937935 & 11245550801 & 10364544000 & -7692335640 & 2492092872 \\
B_{15} & 720000000 & -1995079465 & 1270145160 & -992581272 & 601222320 & -13887000 \\
B_{16} & 6480000000 & 1139898250 & 10264051923 & -3636952488 & 976380156 & 467208000 \\
B_{17} & 216000000 & -43170877 & 81628452 & -46914444 & 22248000 &  \\
\noalign{\vskip 1.5pt}
B_{22} & 36000000 & 163268173 & 72000000 & 166590000 & 18000000 &  \\
B_{23} & 10000000 & -784535 & 25472717 & -3073225 &  &  \\
B_{24} & 86400000 & -418323607 & -86400000 & -20432304 & 345600000 &  \\
B_{25} & 4000000 & 60252947 & 5875003 & 40523014 & -2927732 &  \\
B_{26} & 216000000 & 1038025615 & -295620408 & 1152762840 & 276642000 & -9450000 \\
B_{27} & 40000 & 75760 & -14123 & 60000 & -2500 &  \\
\noalign{\vskip 1.5pt}
B_{33} & 500000 & 202593 &  &  &  &  \\
B_{34} & 1000000 & -3750000 & -1400000 & 5000000 & -823817 &  \\
B_{35} & 4000000 & -9913005 & 38835827 & -11237000 & 817600 &  \\
B_{36} & 4000000 & -14771905 & 18047333 & 4112000 & -1567600 &  \\
B_{37} & 400000 & -286541 & 600000 & -116800 &  &  \\
\noalign{\vskip 1.5pt}
B_{44} & 2500000 & 107225000 & 104743635 & 64631250 & 5472300 & 138319 \\
B_{45} & 600000000 & 3410259000 & 15398698975 & 111099280 & 46385737 &  \\
B_{46} & 5000000 & 152232610 & 177407147 & 46980250 & 1689840 &  \\
B_{47} & 250000 & 1182323 & 1487875 & 147500 &  &  \\
\noalign{\vskip 1.5pt}
B_{55} & 30000000 & 1878273450 & 150718085 & 52697791 &  &  \\
B_{56} & 12000000 & 437890548 & 130054085 & -1170209 &  &  \\
B_{57} & 2000000 & 20374000 & 491113 &  &  &  \\
\noalign{\vskip 1.5pt}
B_{66} & 10000000 & 386505840 & 212311915 & 20362209 &  &  \\
B_{67} & 1000000 & 8376000 & 2308887 &  &  &  \\
\noalign{\vskip 1.5pt}
B_{77} & 1 & 2 &  &  &  &  \\
\hline
\end{array}$
\end{center}

\subsection{Coefficients of the angular entropy}\label{app:angular-coefficients}

Finally, we provide the coefficients for the polynomial $p$ in the angular entropy ansatz \eqref{eq:ansatz-angular-entropy}. For every $n\in[1874/625,7/2]$, we use the same angular density
\[
    f_{\boldsymbol{\theta}}(\eta_4)
    = \eta_4^2
    + \frac{100029612563}{12000000000}
      \left(\theta_2-\frac12\theta_1^2\right)^4
    + \theta_3^2 p(\boldsymbol{\theta}),
    \qquad
    p(\boldsymbol{\theta})
    = \sum_{i+j+k\leq 5} c_{i,j,k}\,
      \theta_1^i\theta_2^j\theta_3^k.
\]
The table lists the nonzero coefficients of $p$ multiplied by $10^9$.

\begin{center}
\small
$\begin{array}{cr@{\qquad\qquad}cr}
    (i,j,k) & 10^9 c_{i,j,k} & (i,j,k) & 10^9 c_{i,j,k} \\
    \hline
    (0,0,0) &    141279942 & (1,0,3) &    461257029 \\
    (0,0,2) &    389242195 & (1,1,1) &    -82373074 \\
    (0,0,4) &   -576709129 & (1,2,1) &   2304684465 \\
    (0,1,0) &  -5538985613 & (1,3,1) &   -575107606 \\
    (0,1,2) &  -1396360491 & (2,0,0) & -10320480010 \\
    (0,1,4) &    781799595 & (2,0,2) &    693196297 \\
    (0,2,0) &  -3122529137 & (2,1,0) &   5649914966 \\
    (0,2,2) &   1478926749 & (2,2,0) &   1273163501 \\
    (0,3,0) &    515221056 & (2,3,0) &   -898133491 \\
    (0,3,2) &   -635184875 & (3,0,1) &   1934646656 \\
    (0,4,0) &    991912093 & (3,1,1) &  -2325146794 \\
    (0,5,0) &    709463799 & (4,0,0) &   -421325773 \\
    (1,0,1) &  -4209825617 & (4,1,0) &  -2834322858 \\
    \hline
\end{array}$
\end{center}

\emergencystretch=3em
\printbibliography

\authordetails

\end{document}